%% file: discrete_FPI_paper.tex
\documentclass[a4paper,10pt]{article}
\usepackage[utf8]{inputenc}
\usepackage[T1]{fontenc}
\usepackage[english]{babel}

\usepackage[svgnames]{xcolor}
\usepackage[margin=1.3in]{geometry}

\usepackage{graphicx}
\usepackage{wrapfig}

\usepackage{enumitem}

\usepackage{csquotes}
\usepackage{refcount}

\usepackage[style=alphabetic, backend=biber, backref=true]{biblatex}
\usepackage[colorlinks=true,linkcolor=FireBrick,citecolor=blue,urlcolor=red]{hyperref}

\usepackage{amsmath,amsthm,amsfonts,amssymb}
\usepackage{mathrsfs}
\usepackage{stmaryrd}
\usepackage{MnSymbol}
\usepackage{bbold}

\usepackage{tikz-cd}

\usepackage{multirow}

\usepackage{macros}

\newcommand{\rev}{\mathrm{rev}}

\title{Flow Poincar\'{e} inequalities for non-reversible Markov chains and application to persistent Metropolis chains}
\author{Bastien Dubail \\ School of Mathematics, University of Bristol}
\date{}

\begin{document}

\maketitle

\begin{abstract}
    Inspired by the flow Poincar\'{e} framework of \cite{eberleConvergenceNonreversibleMarkov2025}, we develop flow Poincar\'{e} inequalities for discrete-time non-reversible Markov chains. Flow Poincar\'{e} inequalities yield exponential $L^2$-convergence in settings where classical Poincar\'{e} inequalities for the multiplicative reversibilization can miss the effect of transport mechanisms and therefore give trivial or suboptimal bounds. For chains that combine deterministic transport with partial stochastic refreshment and are lifts of reversible chains, we establish an explicit flow Poincaré inequality in terms of the refreshment coercivity, the spectral gap of the projected chain, and certain "defect operators" directly related to the interaction between transport and refreshment.

    We then demonstrate the use of flow Poincar\'{e} inequalities by applying this result to non-reversible versions of Metropolis-Hastings chains, for two types of target measures. For bounded Lipschitz potentials on the torus, a sufficiently small proposal scale and an appropriate choice of refreshment parameters yield a quadratic improvement in the proposal scale, with a constant that depends on the dimension and the Lipschitz constant of the potential. For a flat potential, this constant becomes uniformly bounded, so we obtain genuine quadratic acceleration.  For strongly convex smooth potentials on $\bR^d$, our bound shows a similar quadratic improvement in the proposal scale, relative to the target measure, while the dependence on the condition number and dimension remains. Thus our bound shows genuine acceleration for local moves, but becomes only of constant order under standard optimal scaling. 
\end{abstract}




\tableofcontents

\input{intro.tex}
\input{main_results.tex}

\input{flat_potential.tex}

\input{persistent_MH_convex.tex}
\input{proof_FPI.tex}
\input{divergence_lemma}

\paragraph{Acknowledgements}
I am grateful to Anthony Lee and Christophe Andrieu for their feedback and for many helpful discussions as this work developed. I also thank Mengxi Gao and Andi Wang for the early conversations that helped set this project in motion.

\paragraph{Funding}
This research was supported by the Engineering and Physical Sciences Research Council (Prob\textunderscore AI, EP/Y028783/1).

\paragraph{Declaration of the use of generative AI and AI-assisted technologies.}
During the preparation of this work, the author used OpenAI’s ChatGPT and Microsoft Copilot for editorial and mathematical assistance. These tools helped the author substantially simplify the proof of the general flow Poincaré inequality and refine the curvature bounds for convex potentials. In particular, their suggestion to derive estimates with $H$ on the right-hand side led to a sharper dependence on the dimension $d$ in the final bound for the convex case.

The author reviewed and edited the manuscript and takes full responsibility for its content.

\printbibliography

\end{document}

%% file: intro.tex
\section{Introduction}

Poincar\'{e} inequalities are classical tools for proving quantitative bounds on the convergence to equilibrium of Markov chains. Mostly used for reversible dynamics, they immediately give $L^2$ exponential convergence and identify the sharp rate of convergence with the spectral gap. On the other hand, non-reversible dynamics are notoriously more difficult to analyse, although non reversibility has long been used to improve the performance of MCMC algorithms \cite{duaneHybridMonteCarlo1987,chenLiftingMarkovChains1999,diaconisAnalysisNonreversibleMarkov2000,nealImprovingAsymptoticVariance2004,nealMCMCUsingHamiltonian2011}. 

Various reversibilization tricks, most notably the use of the \emph{multiplicative reversibilization} \cite{fillEigenvalueBoundsConvergence1991a}, can be used to extend the use of Poincar\'{e} inequalities to the non reversible case. However these arguments often come with limitations. First, these reversibilized dynamics may be way more difficult to study than the original chain in concrete examples. More importantly, the reversibilization procedure may discard the very phenomenon responsible for faster mixing, resulting in non-optimal or even trivial bounds. This issue can in general be attributed to a failure of exploiting the deterministic part of the dynamics. 





Recently, new approaches to hypocoercivity based on space-time Poincar\'{e} inequalities have led to sharp convergence bounds for several classes of Markov processes in the continuous-time case \cite{luExplicitL2convergenceRate2022,caoExplicitL2ConvergenceRate2023,eberleNonreversibleLiftsReversible2026,eberleRelaxationTimesNonreversible2026,eberleSpacetimeDivergenceLemmas2026}. After successive refinements the work of Eberle et al. \cite{eberleConvergenceNonreversibleMarkov2025} turned these ideas into a framework of \emph{flow Poincar\'{e} inequalities}, giving a principled, systematic method for proving $L^2$ exponential convergence of non-reversible Markov processes. Inspired by these works, we develop in this paper a framework of flow Poincar\'{e} inequalities for discrete-time Markov chains.

\subsection{Flow Poincar\'{e} inequalities for discrete-time Markov chains} Our main result, Theorem \ref{thm:FPI}, establishes a general flow Poincar\'{e} inequality for non-reversible Markov chains that are lifts of a reversible one, in the sense of \cite{chenLiftingMarkovChains1999}. Similar results have recently been proved by Eberle and L\"{o}rler in \cite{eberleRelaxationTimesNonreversible2026} for continuous-time Markov chains, using a simpler approach based on the singular value gap of a two point chain. Our work takes the more technical route via space-time Poincar\'{e} inequalities. This has the benefit of giving quantitative exponential bounds directly relating partial coercivity properties of the chain with that of the underlying reversible process given by the lift structure. This result appears similar in spirit to spectral gap inequalities obtained via Markov chain decompositions, see \cite{madrasMarkovChainDecomposition2002,qinSpectralGapDecomposition2026} and the references therein. We thus see our result as a stepping stone towards a general technique of studying non reversible Markov chains via a coarse-graining procedure. 

\medskip

From a technical perspective, the space-time Poincar\'{e} approach relies on the identification and solution of an appropriate Poisson-like equation in space-time domain, generally referred to as the "divergence lemma". Thus a main technical contribution of this work is to establish such a divergence lemma adapted to the discrete setting. One additional difficulty caused by discreteness is the absence of a "second-order lift" property, which has been identified as key to apply the space-time Poincar\'{e} strategy and prove quadratic acceleration \cite{eberleNonreversibleLiftsReversible2026,eberleSpacetimeDivergenceLemmas2026,eberleConvergenceNonreversibleMarkov2025,eberleRelaxationTimesNonreversible2026,brigatiHypocoercivityMeetsLifts2026}. In our setting, we show that a similar property directly follows from the consideration of what we call the \emph{defect operator}. Letting $\pi: \cS \rightarrow \cX$ be a measurable map and $P$ the transition kernel of a Markov chain on $\cS$, the restriction of $P$ to $\pi$-measurable functions naturally induces two operators $\bar{P}$ and $D$, given by:
\begin{equation*}
    P (f \circ \pi) = (\bar{P} f) \circ \pi + D f
\end{equation*}
$\bar{P}$ is the transition kernel of a Markov chain on $\cX$ of which $P$ is a lift; the remainder $D$ is what we call the defect operator. When $P$ is an isometry encoding a deterministic dynamics, we show that $D$ is akin to a second-order lift of $I-\bar{P}^{\ast} \bar{P}$, see Lemma \ref{lem:defect_second_order_lift}. This crucial observation is what allows us to identify the ad hoc divergence equation.

\subsection{Persistent Metropolis chains}

As a second contribution, we illustrate the potential of flow Poincar\'{e} inequalities by proving quantitative convergence bounds for a non-reversible variant of Metropolis chains where persistence is added to the proposals. Let $\rho$ be a target density on either $\bR^d$ or $\bT^d := \bR^d / \bZ^d$, $\nu$ be a symmetric proposal law and $p \in [0,1]$. Let $\alpha(x,v) := \frac{\rho(x+v)}{\rho(x)} \wedge 1$ denote the acceptance probability. Starting from $(X_t,V_t)$ one iteration of the \emph{persistent Metropolis chain} proceeds as follows:
\begin{enumerate}
    \item Let $W_{t+1}$ be defined by:
    \begin{equation*}
        \left\{ \begin{array}{l l}
             W_{t+1} \sim \nu(\cdot) & \text{with probability $p$,} \\
            W_{t+1} := V_t & \text{with probability $1-p$.} 
        \end{array} \right.
    \end{equation*}
    \item Set
    \begin{equation*}
        (X_{t+1},V_{t+1}) = \left\{ \begin{array}{l l}
            (X_t + W_{t+1}, W_{t+1}) & \text{with probability $\alpha(X_t,W_{t+1})$} \\
            (X_t, - W_{t+1}) & \text{with probability $1- \alpha(X_t,W_{t+1})$} 
        \end{array} \right.
    \end{equation*}
\end{enumerate}
With $p =1$, we recover the classical random walk Metropolis. For $p < 1$, persistence is added to the velocity and the chain becomes non-reversible. In this case step 2 of our model has a similar mechanism as the \emph{guided walk Metropolis} of Gustafson \cite{gustafsonGuidedWalkMetropolis1998} and the \emph{zig-zag walk} of Monmarch\'{e} \cite{monmarcheKineticWalksSampling2020}. We note that these two chains do not include a refreshment of the velocity as in step 1.

\medskip


To analyse persistent Metropolis chains, we first derive a more specific, more concrete version of a flow Poincar\'{e} inequality in Theorem \ref{thm:FPI_anisotropic}, tailored to the case where the reversible part of the chain involves refreshment of one or two auxiliary variables. This covers many cases of practical interest, including our persistent Markov chains. We then specify to isotropic Gaussian proposals with variance $\sigma^2$, for two possible cases for the target measure. 

In Theorem \ref{thm:persistent_metropolis_lipschitz}, we study the case of a bounded, Lipschitz potential on the torus $\bT^d$. For fixed dimension and  Lipschitz constant $L$, the reversible relaxation time is of order $\sigma^{-2}$, while our bound for the persistence chain is of order $(1+ L \sqrt{d}) \sigma^{-1}$. We thus obtain a quadratic improvement on the $\sigma$ dependence. Under the flat potential condition $L \sqrt{d} \lesssim 1$, the constant prefactor becomes uniforlmy bounded, yielding genuine quadratic speed-up over the reversible case. This covers in particular the case where the potential is identically $0$ and there is no acceptance-rejection mechanism. We thus obtain a continuous analogue of quadratic speed-up established for the persistent random walks on discrete tori in \cite{diaconisAnalysisNonreversibleMarkov2000} and \cite{eberleRelaxationTimesNonreversible2026}.

In Theorem \ref{thm:persistent_metropolis_convex}, we assume that the target measure is instead given by a convex, smooth potential in $\bR^d$. Comparing our result with the spectral gap bound established by Andrieu et al. in \cite{andrieuExplicitConvergenceBounds2024}, our bound shows an improvement due to non reversibility, but does not establish a universal diffusive-to-ballistic speedup. Assuming the potential to be $C^2$, strongly convex and $L$-smooth, Theorem 1 of \cite{andrieuExplicitConvergenceBounds2024} shows that the inverse spectral gap $\bgamma^{-1}$ of the random walk Metropolis is of order 
\begin{equation}\label{eq:gap_rw_metropolis}
    \frac{d}{\varsigma^2} \lesssim \bgamma^{-1} \lesssim \frac{K d}{\varsigma^2}
\end{equation}
where $K$ is the condition number, $\varsigma^2 = L \sigma^2 d$, and the symbol $\lesssim$ hides universal constant factors. Our result on the other hand proves an upper bound on a flow Poincar\'{e} constant for the persistent Metropolis chain:
\begin{equation}\label{eq:C_FPI_persistent_convex}
    \cC \lesssim \frac{K d}{\varsigma}
\end{equation}
provided $\varsigma^2$ is small enough. The Flow Poincar\'{e} framework then gives $\cC^{-1}$ as an $L^2$ exponential rate. Up to the implicit universal constant factor, Corollary \ref{cor:poincare_MH} thus establishes a speed-up of the persistent Metropolis chain by a factor $\varsigma$. In practice however, the theory of Roberts, Gelman and Gilks \cite{robertsWeakConvergenceOptimal1997} on the optimal scaling of proposals for the random walk Metropolis suggests taking $\varsigma \asymp 1$. In that case, the improvement over the random walk Metropolis only becomes of constant order. We do not establish a matching lower bound, so it may be that further improvements could be obtained on the dimension and condition number. We note however that limited acceleration has been reported by Roberts and Rosenthal \cite{robertsQuantifyingSpeedUpNonReversibility2025} for tempering, as well as for the guided walk Metropolis \cite{gustafsonGuidedWalkMetropolis1998}. Our upper bound could be consistent with these observations. 

We may propose the following interpretation of this result. Consider the case of an isotropic target Gaussian with covariance $R^2 I$, i.e. $\bfU(x) = \norm{x}^2 / 2 R^2$. Assumption \eqref{eq:assumption_smooth_convex_potential} is satisfied with $L = R^{-2}$, and the condition number is $K=1$. Thus $\varsigma^2 \asymp R^{-2} \sigma^2 d$. As $\bE \sbra{\norm{V}^2} = \sigma^2 d$, the quantity $\varsigma^{-1}= \frac{R}{\sqrt{\sigma^2 d}}$ appears as the ratio between the standard deviation $R$ and the size of a typical jump, which we could thus interpret as the effective diameter $\diam$ of the chain. The bound \eqref{eq:gap_rw_metropolis} then reads as $\bgamma^{-1} \asymp d (\diam)^2$, while \eqref{eq:C_FPI_persistent_convex} gives $\cC \lesssim d \diam$. Our bound can thus be interpreted in this case as proving quadratic acceleration, but only on the diameter dependence. In particular, acceleration can still be substantial for local moves, i.e. if $\sigma \sqrt{d} \ll R$.

\subsection{Related works}\label{subsec:related_works}

\paragraph{Acceleration via non reversibility and lifts.} The use of non-reversibility to accelerate Markov chains is a classical theme in the literature. Early examples include the overrelaxation method of Adler \cite{adlerOverrelaxationMethodMonte1981} and the hybrid Monte Carlo algorithm of Duane et al. \cite{duaneHybridMonteCarlo1987}, nowadays known as Hamiltonian Monte Carlo \cite{nealMCMCUsingHamiltonian2011,betancourtConceptualIntroductionHamiltonian2018}. The interest for non-reversible samplers was gradually recognized in subsequent works \cite{horowitzGeneralizedGuidedMonte1991, hwangAcceleratingGaussianDiffusions1993, nealSuppressingRandomWalks1998, gustafsonGuidedWalkMetropolis1998, nealImprovingAsymptoticVariance2004, diaconisThingsWeveLearned2013,diaconisSpectralAnalysisSecondorder2014,apersLiftingMarkovChains2017}. In \cite{diaconisAnalysisNonreversibleMarkov2000} Diaconis, Holmes and Neal studied a simple model of a random walk with momentum inspired by Hamiltonian Monte Carlo and proved a quadratic speed-up. Motivated by this work Chen, Lov\'{a}sz and Pak \cite{chenLiftingMarkovChains1999} formalized the concept of lifts. They established that for finite reversible Markov chains the speed-up was at most quadratic, and showed the existence of lift achieving these speed-ups. Other benefits of non-reversibility have since been established for convergence rates and asymptotic variance \cite{hwangAcceleratingDiffusions2005, chenAcceleratingReversibleMarkov2013, lelievreOptimalNonreversibleLinear2013, michelGeneralizedEventchainMonte2014, guillinOptimalLinearDrift2016, eberleCouplingsQuantitativeContraction2019}. On the other hand, examples of much milder acceleration are also known, as reported for the guided walk Metropolis by Gustafson \cite{gustafsonGuidedWalkMetropolis1998} or for tempering algorithms by Roberts and Rosenthal \cite{robertsQuantifyingSpeedUpNonReversibility2025}. Understanding when non-reversibility leads to a genuine acceleration therefore calls for systematic tools that capture the mechanisms responsible for convergence.

\paragraph{Analysis of non reversible Markov chains and hypocoercivity.} Hypocoercivity refers to dynamics that converge exponentially fast to their equilibrium despite not satisfying a Poincar\'{e} inequality, see \cite{villaniHypocoercivity2009}. Early approaches to hypocoercivity typically relied on the use of modified $L^2$ norms, see for instance \cite{dolbeaultHypocoercivityLinearKinetic2015}. Our work builds instead on an alternative approach due to Albritton et al. \cite{albrittonVariationalMethodsKineticFokker2024}, based on classical $L^2$ estimates via space-time Poincar\'{e} inequalities. 

Space-time Poincar\'{e} inequalities have been used by Cao, Lu and Wang \cite{caoExplicitL2ConvergenceRate2023} to obtain sharp $L^2$ bounds for the underdamped Langevin dynamics, and for more general piecewise deterministic Markov processes by Lu and Wang \cite{luExplicitL2convergenceRate2022}. This approach was simplified in a series of work of Eberle and L\"{o}rler \cite{eberleNonreversibleLiftsReversible2026,eberleSpacetimeDivergenceLemmas2026}, identifying the second-order lift property as key to apply the space-time Poincar\'{e} approach, see also \cite{brigatiHypocoercivityMeetsLifts2026}. The concept of flow Poincar\'{e} inequalities has then been introduced by Eberle et al. in \cite{eberleConvergenceNonreversibleMarkov2025}, which is the main inspiration for this work. 

Closely related is another recent paper by Eberle and L\"{o}rler \cite{eberleRelaxationTimesNonreversible2026}, which like this work also addresses the issue of not having a second-order lift property, for instance for continuous-time Markov chains. Their analysis does not rely on flow Poincar\'{e} inequalities but on the singular value gap of a two-point chain. Singular value gap have been previously introduced by Chatterjee \cite{chatterjeeSpectralGapNonreversible2025} who proved they give upper bound on the mixing of ergodic averages. Generalizations of these results have recently been obtained by Xu \cite{xuSingularvalueGapNonreversible2026}.



\paragraph{Speed-up of Markov chains with deterministic dynamical systems.} Flow Poincar\'{e} inequalities offer improved convergence bounds by exploiting the interaction between stochastic dissipation and deterministic transports. This connects our work to the problem of speeding-up Markov chains via deterministic dynamics, which has recently gained new interest \cite{chatterjeeSpeedingMarkovChains2020}. The resulting dynamics may not be lifts and are therefore not subject to the quadratic comparison bounds of \cite{chenLiftingMarkovChains1999,eberleNonreversibleLiftsReversible2026}, offering the possibility of beyond-quadratic acceleration.

Exponential speed-up was for instance established in the historical example of the Chung-Diaconis-Graham process \cite{chungRandomWalksArising1987}. Similar exponential speed-ups have also been proved for random instances of finite Markov chains \cite{chatterjeeSpeedingMarkovChains2020}, where it often coincides with the occurrence of the cutoff phenomenon, see for instance \cite{ben-hamouCutoffPermutedMarkov2023, salezModernAspectsMarkov2025}. On the other hand, explicit, non random examples of exponential speed-up with deterministic dynamics are very scarce, most often restricted to random walks on groups or algebraic structures, see for example \cite{heMarkovChainsFinite2022, heMixingTimeFractional2022}. A related sequence of works by Gerencs\'{e}r and Hendricks \cite{gerencserImprovedMixingRates2019,gerencserAnalysisNonreversibleMarkov2023,gerencserImprovedMixingRates2026} takes the persistent random walk of \cite{diaconisAnalysisNonreversibleMarkov2000} as a starting point, and studies acceleration obtained by adding a limited number of edges to a directed cycle. Together, these examples suggest that lifting, persistence and non local-deterministic updates are all manifestations of a common transport mechanism. Developing an analytic framework broad enough to treat these examples uniformly is one motivation for the coarse-graining perspective taken here. 

\paragraph{Markov decompositions and coarse-graining.} As we explain with more details in Remark \ref{rk:lift_vs_projection}, our main result can be seen as a non-reversible analogue of a spectral gap decomposition result \cite{madrasMarkovChainDecomposition2002,jerrumElementaryBoundsPoincare2004a, andrieuUniformErgodicityIterated2018, geSimulatedTemperingLangevin2020, qinSpectralGapBounds2025}. Such decomposition results partition (in a loose sense) the state space into blocks, and compare the global spectral gap with that of the induced chains within each block and an induced chain between blocks. The recent paper by Qin \cite{qinSpectralGapDecomposition2026} unifies different constructions under a unifying concept. 

\paragraph{Bakry-\'{E}mery curvature.} Our analysis of persistent Metropolis chains in the convex case makes use of curvature consideration, mainly in the sense of the Bakry-\'{E}mery theory \cite{bakryDiffusionsHypercontractives1985,bakryAnalysisGeometryMarkov2014}. This theory relates the convergence of Markov processes to curvature via Gamma calculus, carr\'{e}-du-champ operators and Bochner identities, and can be used to prove Poincar\'{e} or log-Sobolev inequalities. We do not apply any kind of curvature-dimension criteria here, but instead use Gamma calculus to establish Bochner-type identities. Such arguments are well-known for diffusions but less common for discrete-time chains. Such Bochner identities for discrete chains can be found in works of Boudou et al. \cite{boudouSpectralGapEstimates2006} and Caputo, Dai Pra and Posta \cite{caputoConvexEntropyDecay2009}. Other applications of Bakry-\'{E}mery theory to hypocoercivity include works by Baudoin et al. in \cite{baudoinBakryEmeryMeet2017} and Baudoin, Gordina and Herzog \cite{baudoinGammaCalculusVillani2021}.

\subsection{Organisation of the paper}
Section \ref{sec:main_results} gives the precise statements of our main results. Section \ref{sec:proof_persistent_lipschitz} gives general lemmas about persistent Metropolis chains and contains the proof of Theorem \ref{thm:persistent_metropolis_lipschitz} for the Lipschitz case. Section \ref{sec:proof_persistent_convex} contains the proof of Theorem \ref{thm:persistent_metropolis_convex} for the convex case. Section \ref{sec:proof_FPI} contains the proof of Theorem \ref{thm:FPI} and Theorem \ref{thm:FPI_anisotropic}, postponing only the proof of the divergence lemma to Section \ref{sec:divergence_lemma}. Sections \ref{sec:proof_persistent_lipschitz}-\ref{sec:proof_persistent_convex} and \ref{sec:proof_FPI}-\ref{sec:divergence_lemma} are independent of each other and can be read in any order.

\paragraph{Notation.}
When indexing discrete time, we write $[s,t]:=\{s,s+1,\ldots,t\}$
for integers $s\le t$. For real numbers $a,b$, we write
$a\wedge b:=\min\{a,b\}$, $a\vee b:=\max\{a,b\}$, and $a_+:=a\vee 0$.
For nonnegative $a,b$, we write $a\lesssim b$ if $a\le Cb$ for a universal constant $C>0$. We write $a\asymp b$ if both $a\lesssim b$ and $b\lesssim a$.

We leave the underlying probability space implicit and denote its
probability measure by $\bP$. We write $\mathbb{1}_A$ for the indicator
of $A$ and $X\stackrel{\mathrm{d}}{=}Y$ for equality in distribution.
The subscript in $\bE_X\sbra{\cdot}$ or $\Var_X\sbra{\cdot}$ indicates
that the expectation or variance is taken with respect to the law of $X$.
We omit the subscript when the law is clear.

For a probability measure $\mu$, we denote the inner product and norm
on $L^2(\mu)$ by $\langle\cdot,\cdot\rangle_\mu$ and $\|\cdot\|_\mu$.
We write $L^2_0(\mu)$ for the subspace of functions with $\mu$-mean zero
and $\|A\|_{2,2}$ for the induced operator norm on the $L^2$ space
under consideration. We write $I$ for the identity operator and $A^*$
for the adjoint of $A$, leaving the underlying space implicit.
For self-adjoint operators on the same space, $A\preceq B$ means that
$B-A$ is positive semidefinite (p.s.d.).

On $\mathbb{R}^d$, we denote the Euclidean inner product and norm by
$\langle\cdot,\cdot\rangle$ and $\|\cdot\|$. We write $\grad f$ for
the gradient of $f$. When $f$ depends on several variables, $\grad_v f$
denotes its gradient with respect to $v$, with the other variables held fixed.

%% file: main_results.tex
\section{Main results}\label{sec:main_results}

\subsection{Poincar\'{e} inequality and the problem of discrete hypocoercivity}

Let $P$ be the transition kernel of a discrete-time Markov chain on a state space $\cS$, assumed to be Polish, with invariant measure $\mu$. As is customary, we identify $P$ with the Markov linear operator acting on $L^p(\cS, \mu), p \in [1,\infty]$ by
\begin{equation*}
    \forall f \in L^p(\cS, \mu): \qquad P f(x) = \int P(x, dy) f(y).
\end{equation*}
The Hilbert space $L^2(\cS, \mu)$ is equipped with the inner product $\bracket{\cdot, \cdot}_{\mu}$ defined by
\begin{equation*}
    \forall f,g \in L^2(\cS, \mu): \qquad \bracket{f,g}_{\mu} := \int f(x) g(x) \, d \mu.
\end{equation*}
We write the corresponding norm $\norm{\cdot}_{\mu}$, $\norm{\cdot}_{2,2}$ for the corresponding operator norm, and $A^{\ast}$ for the adjoint of an operator $A$. We will use these notations for all Markov chains introduced in this paper, specifying the underlying space or measure if necessary. 
It is a classical fact that $P$ defines a reversible Markov chain if and only if $P$ is self-adjoint as an operator w.r.t. this inner product. This fact makes reversibility a very desirable property to have, allowing to relate convergence to equilibrium of the Markov chain with spectral properties of $P$. In this paper, we investigate how to obtain quantitative $L^2$ convergence rates in non-reversible settings. 

Let $L_0^2(\cS, \mu)$ denote the subspace of $L^2(\cS, \mu)$ orthogonal to constant functions. Introducing the \emph{Dirichlet form}:
\begin{equation*}
    \forall f,g \in L^2(\cS, \mu): \cE_{P}(f,g) := \bracket{(I-P)f,g}_{\mu},
\end{equation*}
we say that $P$ satisfies a Poincar\'{e} inequality with constant $\cC \geq 1$ if for all $f \in L_0^2(\cS, \mu)$ we have the inequality:
\begin{equation}\label{eq:standard_PI}
    \norm{f}_{\mu}^2 \leq \cC \, \cE_{P^{\ast} P}(f,f).
\end{equation}
Note that the right-hand side features the Dirichlet form of the \emph{multiplicative reversibilization} $P^{\ast} P$. Writing the Dirichlet form explicitly as an inner product, \eqref{eq:standard_PI} can indeed be seen to be equivalent to the strict $L^2$ contraction property
\begin{equation*}
    \norm{Pf}_{\mu}^2 \leq (1 - \cC^{-1}) \norm{f}_{\mu}^2,
\end{equation*}
immediately resulting in exponential decay of the semi-group with rate $\cC^{-1}$ on $L_0^2(\mu)$:
\begin{equation}\label{eq:exponential_decay}
    \norm{P^t}_{2,2} \leq e^{-t / 2 \cC}.
\end{equation}
For a warm start, i.e. if the law $\nu_0$ of the chain at time $0$ satisfies $\norm{\frac{d \nu_0}{d \mu}}_{\mu}^2 < \infty$, it is standard to deduce mixing time bounds from such exponential decay, see for instance \cite{montenegroMathematicalAspectsMixing2005}. Therefore this paper will focus on obtaining such exponential decay rates in $L^2$. 

In the reversible setting, $P^{\ast} P = P^2$ and the spectral theorem shows that the exponential rate given by Poincar\'{e}'s inequality with the optimal constant $\cC$ is sharp: we have an equality $\norm{P^t}_{2,2} = (1-\gamma)^{t/2}$ where $\gamma = \cC^{-1}$ is the spectral gap of $P^2$.
The situation can be drastically different in non reversible settings. This can be illustrated on a persistent random walk, similar to the one studied by Diaconis, Holmes and Neal in \cite{diaconisAnalysisNonreversibleMarkov2000}. The state space is $\cS = \bZ / n \bZ \times \{-1, 0 , 1\}$, and the transition matrix is given by:
\begin{equation*}
    Pf(x,v) = (1-p)f(x+v,v) + \frac{p}{3} \sum_{w \in \{-1,0,1\}} f(x+v,w).
\end{equation*}
for some $p \in (0,1)$. Informally, this Markov chain can be described by saying that the position $x$ evolves deterministically as a function of the velocity $v$, which in turn is resampled uniformly at random with probability $p$. This kind of degeneracy, where randomness acts directly only on one part of the state, is typical of non-reversible dynamics and generally prevents a Poincar\'{e} inequality from holding. In this example, one checks that $P^{\ast} P f = f$ acts trivially on functions that are independent of the velocity. Therefore no Poincar\'{e} inequality as in \eqref{eq:standard_PI} holds, despite the chain being exponentially converging. 

\medskip 
Fundamentally, we can trace back this issue to the fact that the multiplicative reversibilization $P^{\ast} P$ tends to discard the deterministic part of the dynamics. In this example $P$ factorizes as $P = P_{\mathrm{tr}} P_{\mathrm{rev}}$, where $P_{\mathrm{tr}}$ is an isometry, i.e. satisfies $P_{\mathrm{tr}}^{\ast} P_{\mathrm{tr}} = I$, and $P_{\mathrm{rev}}$ is self-adjoint. Here $P_{\mathrm{tr}}$, $P_{\mathrm{rev}}$ are both Markov operators, encoding respectively the deterministic and reversible parts of the dynamics, the indices $\mathrm{tr}$ standing for "transport" and $\mathrm{rev}$ for "reversible". By the isometry and self-adjointness properties, $P^{\ast} P = P_{\mathrm{rev}}^2$, so the Dirichlet form $\cE_{P^{\ast} P}(\cdot, \cdot)$ is agnostic of the transport part. We view this as the discrete-time analogue of \emph{hypocoercivity} \cite{villaniHypocoercivity2009} in continuous-time dynamics, where the Dirichlet form is agnostic of the anti-symmetric part of the generator.


\subsection{Flow Poincar\'{e} inequalities and projections of Markov chains}

When no Poincar\'{e} inequality holds for $P^{\ast} P$, another simple trick used sometimes is to consider a Poincar\'{e} inequality for a higher power of $P$. In the above examples, we see that even considering the square $P^2$ suffices to take the effect of $P_{\mathrm{tr}}$ into account. This trick can be found for instance in \cite{chatterjeeSpeedingMarkovChains2020} or in the \emph{pseudo-spectral gap} of Paulin \cite{paulin2015concentration}. In concrete examples however, computations become rapidly intractable, limiting the applicability of this trick, even for small powers. Nevertheless, space-time and flow Poincar\'{e} can be seen as based on the same idea: exploiting the cumulated effect of partial dissipation along the time evolution. The following definition is directly inspired by \cite{eberleConvergenceNonreversibleMarkov2025}.

\begin{definition}
    We say that $P$ satisfies a flow Poincar\'{e} inequality with constant $\cC \geq 1$ and duration $T \geq 1$ if for all $f \in L_0^2(\mu)$
            \begin{equation}\label{eq:flow_PI}
                \sum_{t=0}^{T-1} \norm{P^{t} f}_{\mu}^2 \leq \cC \, \sum_{t=0}^{T-1} \cE_{P^{\ast} P}(P^{t} f, P^{t} f).
            \end{equation}
\end{definition}
Introducing the norm
    \begin{equation*}
        \norm{f}^2_{\mu, [0,T-1]} := \sum_{t=0}^{T-1} \norm{P^{t} f}_{\mu}^{2}
    \end{equation*}
    the flow Poincar\'{e} inequality is seen to be equivalent to the contraction property
    \begin{equation*}
    \norm{Pf}_{\mu, [0,T-1]}^{2} \leq (1 - \cC^{-1}) \norm{f}_{\mu, [0,T-1]}^{2}.
    \end{equation*}
    Therefore a flow Poincar\'{e} inequality implies the following $T$-delayed exponential decay in $L^2$. For all $t \geq T$ bound
    \begin{align*}
        \norm{P^{t} f}_{\mu}^2 &\leq \frac{1}{T} \sum_{s = t-T + 1}^{t} \norm{P^{s} f}_{\mu}^2 = T^{-1} \norm{P^{t-T+1}f}_{[0,T-1]}^2 \\
        &\leq T^{-1} e^{- (t-T+1) / \cC} \norm{f}_{\mu, [0,T-1]}^2 \\
        &\leq  e^{- (t-T+1) / \cC} \norm{f}_{\mu}^2.
    \end{align*}
Our main result will actually establish a flow Poincar\'{e} inequality taking a slightly different form, namely
\begin{equation}\label{eq:shifted_FPI}
    \sum_{t=1}^{T} \norm{P^{t} f}_{\mu}^2 \leq \cC \, \sum_{t=0}^{T-1} \cE_{P^{\ast} P}(P^{t} f, P^{t} f).
\end{equation}
It can be rewritten as 
\begin{equation}
    \norm{P f}_{\mu, [0,T-1]}^2 \leq \cC \left( \norm{f}_{\mu, [0,T-1]}^2 - \norm{P f}_{\mu, [0,T-1]}^2 \right)
\end{equation}
which simplifies to 
\begin{equation*}
    \norm{P f}_{\mu, [0,T-1]}^2 \leq \left(1 - \frac{1}{1+\cC} \right) \norm{f}_{\mu, [0,T-1]}^2.
\end{equation*}
Hence exponential decay follows, with only a slightly weaker rate $(1+\cC)^{-1}$ compared to \eqref{eq:flow_PI}. 

\bigskip 

Our main result will exploit the structure of a \emph{lift} or \emph{projection}, a concept initially introduced in \cite{chenLiftingMarkovChains1999}. The example of the persistent random walk given above is an example of a lift, where an auxiliary variable is added to the state. As in \cite{chenLiftingMarkovChains1999}, we choose to give a more intrinsic definition of a lift, namely as the inverse operation to a projection, also called lumping or coarse-graining, of the Markov chain.

\begin{definition}\label{def:projection_markov}
    Let $(S_t)_{t \geq 0}$ be a Markov chain on $\cS$ and let $\pi: \cS \rightarrow \cX$ be a measurable surjective map. Consider the Markov chain $(X_t)_{t \geq 0}$ on $\cX$ with transition probabilities determined by:
    \begin{equation}\label{eq:projected_chain}
    \bP \cond{X_1 \in \cdot}{X_0} = \bP \cond{\pi(S_1) \in \cdot}{\pi(S_0) = X_0, S_0 \sim \mu}
    \end{equation}
    We call this chain the \emph{projection} of $(S_t)_{t \geq 0}$ under $\pi$, which is conversely called a \emph{lift} of $(X_t)_{t \geq 0}$. This terminology is extended to Markov operators, i.e. if $S$ and $X$ have transition kernels $P$ and $\bar{P}$, we say that $P$ is a lift of $\bar{P}$ and $\bar{P}$ a projection of $P$.
\end{definition}
It is well-known that the process $\pi(S_t)$ is not in general a Markov chain. The projection consists thus essentially in the best Markovian approximation of this process\footnote{this can be made rigorous in a precise sense}, where the information lost by the mapping $\pi$ is re-generated under the invariant measure at every step. Finally note that the invariant measure of the projection is the push-forward measure 
\begin{equation*}
    \bmu := \pi_{\ast} \mu.
\end{equation*}

\subsection{Main result: a flow Poincar\'{e} inequality for lifts of reversible Markov chains}

Suppose that $P$ can be factorized as
\begin{equation}
    P = P_{\rev} P_{\mathrm{tr}}
\end{equation}
where $P_{\rev}$ is self-adjoint and $P_{\mathrm{tr}}$ is an isometry, i.e. $P_{\mathrm{tr}}^{\ast} P_{\mathrm{tr}} = I$. Let $\pi: \cS \rightarrow \cX$ be a measurable map, let $\bar{P}$ be the projection of $P_{\mathrm{tr}}$ under $\pi$, in the sense of Definition \ref{def:projection_markov}. Let $\Pi$ denote the orthogonal projection of $L^2(\cS,\mu)$ onto the subspace of $\pi$-measurable functions. Let $D_{+}: L^2(\cX, \bmu) \rightarrow L^2(\cS, \mu)$ be the linear operator defined by: for all $f \in L^2(\cX, \bmu)$
\begin{equation}\label{eq:def_defect}
        D_{+} f := (I-\Pi)P_{\mathrm{tr}} (f \circ \pi).
\end{equation}
Equivalently
\begin{equation}\label{eq:decomposition_Ptr_defect}
    P_{\mathrm{tr}} (f \circ \pi) = (\bar{P} f) \circ \pi + D_{+} f
\end{equation}
hence $D_{+}$ tracks the contribution of $\pi$-measurable functions that leaves the space of $\pi$-measurable functions after application of $P_{\mathrm{tr}}$. We call $D_{+}$ a \emph{defect operator}. Finally we introduce one more defect operator, the \emph{symmetric defect} operator $D_{\rms}: L^2(\cX, \bmu) \rightarrow L^2(\cS, \mu)$ given by:
\begin{equation*}
    D_{\rms}f :=  \frac{1}{2} (I-\Pi)(P_{\mathrm{tr}} + P_{\mathrm{tr}}^{\ast})(f \circ \pi).
\end{equation*}

We can now present the main result of this paper. We give our most general theorem, after which we will give a more specific, more concrete result in Section \ref{subsec:2_refreshments}. We make the following structural assumptions. 

\begin{assumption}[Partial coercivity of $P_{\mathrm{rev}}$]\label{hyp:Prev_PI}
    $P_{\rev} \Pi = \Pi$ and $P_{\rev}$ satisfies a partial Poincar\'{e} inequality in the following sense: there exists $\gamma_{\rev} > 0$ such that
    \begin{equation}\label{eq:Prev_PI}
        \forall F \in L^2(\cS, \mu): \quad \norm{F - \Pi F}_{\mu}^2 \leq \gamma_{\rev}^{-1} \ \cE_{P_{\rev}^2}(F,F).
    \end{equation}
\end{assumption}

\begin{assumption}[Reversibility and Poincar\'{e} inequality for $\bar{P}$]\label{hyp:barP_sym_PI}
    $\bar{P}$ is self-adjoint and satisfies a Poincar\'e inequality: there exists $\bgamma > 0$ such that
    \begin{equation}
        \forall f \in L_0^2(\cX, \bmu): \quad \norm{f}_{\bmu}^2 \leq \bgamma^{-1} \ \cE_{\bar{P}^2}(f,f).
    \end{equation}
\end{assumption}

\begin{assumption}[General defect bound]\label{hyp:bracket_Lv_Ltr}
    There exists $K_{+} > 0$ such that for all $F \in L^2(\cS, \mu), g \in L^2(\cX, \bmu)$:
    \begin{equation}
        \abs{\bracket{(I-P_{\rev}) F, D_{+}g }_{\mu}} \leq K_{+} \cE_{P_{\rev}^2}(F,F)^{1/2} \norm{(I-\bar{P}^2) g}_{\bmu}.
    \end{equation}
\end{assumption}

\begin{assumption}[Symmetric defect bound]\label{hyp:stability_Str}
    There exists $K_{\rms} \geq 0$ such that for all $F \in L^2(\cS, \mu), g \in L^2(\cX, \bmu)$
    \begin{equation*}
        \abs{\bracket{(I - \Pi) F, D_{\rms} g}_{\mu}} \leq K_{\rms} \cE_{P_{\rev}^2}(F,F)^{1/2} \norm{(I-\bar{P}^2) g}_{\bmu}.
    \end{equation*}
\end{assumption}

\begin{theorem}\label{thm:FPI}
    Consider the setup described above, and suppose Assumptions 1 - 4 above hold. There exists a universal constant $C > 0$ such that for all $F \in L_0^{2}(\cS, \mu)$, for all $T \geq 2$, we have
\begin{equation}
\label{eq:main_FPI}
\begin{split}
    \sum_{t=1}^{T} \norm{P^t F}_{\mu}^2 \leq \cC_{\mathrm{FPI}} \sum_{t=0}^{T-1} \cE_{P^{\ast} P}(P^t F, P^t F).
\end{split}
\end{equation}
with
\begin{equation}
    \cC_{\mathrm{FPI}} \leq C \left( 1 + \frac{1}{\bar{\gamma} T^2} \right) \left(K_{+}^2 + K_{\rms}^2 + \gamma_{\rev}^{-1} \right).
\end{equation}
\end{theorem}

Theorem \ref{thm:FPI} establishes a flow Poincar\'{e} inequality for discrete-time Markov chains in a general setting, and is directly inspired by the flow Poincar\'{e} inequality developed for continuous-time Markov processes of \cite{eberleConvergenceNonreversibleMarkov2025}. In general, checking Assumptions 3 and 4 is a matter of applying Cauchy-Schwarz inequality and bounding $\norm{D_{+} g}_{\bmu}$, $\norm{D_{\rms} g}_{\bmu}$, but the form above is more general. In particular, from Assumption 1 and Lemma \ref{lem:defect_second_order_lift}, it is always possible to bound (see Theorem \ref{thm:FPI_anisotropic} and Remark \ref{rk:trivial_bound}) $K_{\rms}^2, K_+^2 \lesssim \gamma_{\rev}^{-1} \bgamma^{-1}$ yielding a bound 
\begin{equation}\label{eq:FPI_trivial_bound}
    \cC_{\mathrm{FPI}} \leq C \left( 1 + \frac{1}{\bar{\gamma} T^2} \right) \gamma_{\rev}^{-1} \bgamma^{-1}.
\end{equation}
Thus Theorem \ref{thm:FPI} directly relates the exponential decay rates of the semi-group to that of the reversible part and the underlying reversible Markov chain. This bound \eqref{eq:FPI_trivial_bound} is far from being competitive however, generally missing the faster exponential decay of the non-reversible dynamics. For that purpose we will thus give a more specific result, Theorem \ref{thm:FPI_anisotropic}, which is tailored to the case where $P_{\rev}$ involves partial refreshment of the state.

\begin{remark}[Markov chain decompositions]\label{rk:lift_vs_projection}
    Non-reversible chains built as lifts of a reversible one, as considered in \cite{chenLiftingMarkovChains1999,diaconisAnalysisNonreversibleMarkov2000,eberleNonreversibleLiftsReversible2026,eberleConvergenceNonreversibleMarkov2025}, form a large class of interesting examples. We believe the flow Poincar\'{e} framework has the potential to extend to even more general non reversible dynamics. The inequality \eqref{eq:FPI_trivial_bound} is very reminiscent of the line of work on Markov chain decompositions, see \cite{madrasMarkovChainDecomposition2002,qinSpectralGapDecomposition2026} and the references therein. Such decomposition results typically partition the state space of a reversible Markov chain into blocks, in order to relate the global mixing properties (e.g. the spectral gap) of the chain to that of the within-block induced Markov chains and an inter-block Markov chain. Our setting provides a similar structure, with $P_{\rev}$ playing the role of the within-block chains, and $\bar{P}$ that of the inter-block chain. We thus see Theorem \ref{thm:FPI} as a potential step towards an extension of this theory to arbitrary chains. We note however that at the moment the setting is quite constrained, particularly by the requirement that the projected chain $\bar{P}$ is reversible. A large part of our proof does not require reversibility, but we do exploit it for its most crucial and technical aspect, the divergence lemma (Lemma \ref{lem:divergence}). 
\end{remark}

\begin{remark}[About the factorization $P= P_{\mathrm{rev}} P_{\mathrm{tr}}$]
    It would be easy to deduce a similar result for the analogous factorization $P_{\mathrm{tr}} P_{\mathrm{rev}}$, but for our proof it is simpler to assume the former. Such a factorization can be obtained for instance via the polar decomposition of bounded linear operators (see for instance \cite[Chapter 12]{rudinFunctionalAnalysis1991}) when $\ker P = \{0\}$. Note that the factors may not need to be Markov operators. Our result does not require the factors to be Markov, however in applications they turn out to be. We do not know of an example with non Markov factors that would also fit our setup. 
\end{remark}

\begin{remark}[About periodicity]\label{rk:periodicity}
    Since Assumption \ref{hyp:barP_sym_PI} involves the Dirichlet form of $\bar{P}^2$, the optimal Poincar\'{e} constant $\bgamma$ is given by the spectral gap of $\bar{P}^2$, thereby taking into account periodicity and the possible presence of negative values in the spectrum. It coincides up to a multiplicative factor with the absolute spectral gap of $\bar{P}$. In the sequel we may thus sometimes refer to this absolute spectral gap as simply the spectral gap. 
    
    In practice it may be simpler however to work with $I-\bar{P}$ rather than $I - \bar{P}^2$. This can be done easily with a separate estimate of the negative spectral gap. If there exists $\eta > 0$ such that:
    \begin{equation}
    \mathrm{Spec}(\bar{P}) \subseteq [-1 + \eta,1]
    \end{equation}
    we then have the simple p.s.d. inequality
    \begin{equation}
        I - \bar{P} \preceq \eta^{-1} (I -\bar{P}^2).
    \end{equation}
    If $\eta$ is small, moving from $(I -\bar{P})$ to $I - \bar{P}^2$ can however be costly, reflecting that persistence may not necessarily help with periodicity. For instance, a standard lift of a periodic random walk on $\bZ_{2n}$ remains periodic.
\end{remark}

\subsection{Flow Poincar\'{e} inequality with two anisotropic refreshment rates}\label{subsec:2_refreshments}

We specify the previous framework to the case where $P_{\rev}$ is a partial refreshment operator, i.e. a convex combination of the projection $\Pi$ and the identity. For instance $\cS = \cX \times \cV$ is a product space and the auxiliary coordinate on $\cV$ is refreshed (resampled) at every step with a probability $p \in [0,1]$. Taking $p < 1$ introduces persistence of motion and irreversibility. We consider in fact a slightly more general setting, allowing the introduction of several auxiliary coordinates each having its corresponding refreshment probability. We will use this level of generality to study persistent Metropolis chains, where a "slice" coordinate $u$ is introduced in addition to the velocity $v$. So in this section we thus typically have in mind a case where $\cS = \cX \times \cV \times \cU$ and the projection is $\pi: \cS \rightarrow \cX$. This setting will be that of forthcoming applications and is sufficient to make Assumptions 1,2,3 easy to check. We do not need to explicitly enforce this structure however. 

\medskip 

Suppose that
\begin{equation*}
    \Pi = \Pi_{\rmu} \Pi_{\rmv}
\end{equation*}
where $\Pi_{\rmu}, \Pi_{\rmv}$ are two commuting orthogonal projections. In general, these two orthogonal projections will be given different refreshment rates. To capture the possible anisotropy between the refreshment rates, we therefore distinguish the roles of $\Pi_{\rmu}, \Pi_{\rmv}$. Commutation implies the orthogonal decomposition:
\begin{equation*}
    \Ran(I- \Pi) = \Ran(I - \Pi_{\rmu}) \otimes^{\perp} \Ran \left( \Pi_{\rmu}(I-\Pi_{\rmv}) \right).
\end{equation*}
We thus specify the notions of defect operators to accommodate this orthogonal decomposition. Namely for $g \in L^2(\cX, \bmu)$ we will consider in the sequel:
\begin{equation}\label{eq:notation_defect_uv}
    \begin{aligned}
    D_{+,\rmu} g &:= (I-\Pi_{\rmu}) P_{\mathrm{tr}} (g \circ \pi) &D_{\rms,\rmu} &:= \frac{1}{2} (I-\Pi_{\rmu}) \left(P_{\mathrm{tr}} + P_{\mathrm{tr}}^{\ast}\right) (g \circ \pi) \\
    D_{+,\rmv} g &:= \Pi_{\rmu} (I-\Pi_{\rmv}) P_{\mathrm{tr}} (g \circ \pi) &D_{\rms,\rmv} &:= \frac{1}{2} \Pi_{\rmu} (I-\Pi_{\rmv}) \left( P_{\mathrm{tr}} + P_{\mathrm{tr}}^{\ast} \right) (g \circ \pi).
    \end{aligned}
\end{equation}


\begin{theorem}\label{thm:FPI_anisotropic}
    Consider the setting of Theorem \ref{thm:FPI}. Suppose $\Pi = \Pi_{\rmu} \Pi_{\rmv}$ is the product of two commuting orthogonal projections, and $P_{\rev}$ takes the form:
    \begin{equation*}
    P_{\rev} := p_0 I + p_{\rmu} \Pi_{\rmu} + p_{\rmv} \Pi_{\rmv} + p_{\rmu \rmv} \Pi,
\end{equation*}
    where $(p_0, p_{\rmu}, p_{\rmv}, p_{\rmu \rmv})$ is a probability vector. Suppose there exist constants $\kappa_{+,\rmu}, \kappa_{+,\rmv}, \kappa_{\rms,\rmu}, \kappa_{\rms,\rmv} \geq 0$ such that for all $g \in L^2(\cX, \bmu)$:
    \begin{align*}
        \norm{D_{+,\rmu} g}_{\mu} &\leq \kappa_{+,\rmu} \norm{(I-\bar{P}^2)g}_{\bmu}, &\norm{D_{\rms,\rmu} g}_{\mu} &\leq \kappa_{\rms,\rmu} \norm{(I-\bar{P}^2)g}_{\bmu}, \\
        \norm{D_{+,\rmv} g}_{\mu} &\leq \kappa_{+,\rmv} \norm{(I-\bar{P}^2)g}_{\bmu}, &\norm{D_{\rms,\rmv} g}_{\mu} &\leq \kappa_{\rms,\rmv} \norm{(I-\bar{P}^2)g}_{\bmu}.
    \end{align*}
    Then there exists a universal constant $C >0 $ such that for all $T \geq 2$ the chain $P$ satisfies a flow Poincar\'{e} inequality with duration $T$ and constant $\cC_{\mathrm{FPI}}$ satisfying
    \begin{align*}
        \cC_{\mathrm{FPI}} &\leq C \left( 1 + \frac{1}{\bgamma T^2} \right) \left[ (1 + \kappa_{\rms,\rmu}^2) \tp_{\rmu}^{-1} + \kappa_{+,\rmu}^2 (1-p_0) + (1 + \kappa_{\rms,\rmv}^2) \tp_{\rmv}^{-1} + \kappa_{+,\rmv}^2 \tp_{\rmv} \right]
    \end{align*}
    where
    \begin{equation*}
        \tp_{\rmu} := p_{\rmu} + p_{\rmu \rmv}, \quad \tp_{\rmv} := p_{\rmv} + p_{\rmu \rmv}
    \end{equation*}
    are the total refreshment probabilities, assumed to be positive.
\end{theorem}

The result covers in particular the case of a single projection, i.e. when $P_{\rev} = (1-p)I + p \Pi$, by taking $\Pi_{\rmu} = \Pi_{\rmv} = \Pi$ and $p_{\rmu} = p_{\rmv} = 0$, $p_{\rmu \rmv} = p$. This yields the following:

\begin{corollary}\label{cor:1projection_case}
    Let $p \in (0,1]$ and suppose
    \begin{equation*}
        P_{\rev} = (1-p)I + p \Pi.
    \end{equation*}
    Suppose there exist constants $\kappa_+, \kappa_{\rms} \geq 0$ such that for all $g \in L^2(\cX, \bmu)$:
    \begin{equation*}
        \norm{D_{+} g}_{\mu} \leq \kappa_{+} \norm{(I-\bar{P}^2)g}_{\bmu}, \qquad \norm{D_{\rms} g}_{\bmu} \leq \kappa_{\rms} \norm{(I-\bar{P}^2)g}_{\bmu}.
    \end{equation*}
    Then there exists a universal constant $C >0 $ such that for all $T \geq 2$ the chain $P$ satisfies a flow Poincar\'{e} inequality with duration $T$ and constant $\cC_{\mathrm{FPI}}$ satisfying
    \begin{align*}
        \cC_{\mathrm{FPI}} &\leq C \left( 1 + \frac{1}{\bgamma T^2} \right) \left( (1+\kappa_{\rms}^2) p^{-1} + \kappa_{+}^2 p \right).
    \end{align*}
\end{corollary}

\begin{remark}[Trivial upper bound on defects]\label{rk:trivial_bound}
    One can always upper bound
    \begin{equation*}
        \norm{D_{\rms} g}_{\mu}^2 \leq \norm{D_+ g}_{\mu}^2 = \cE_{\bar{P}^2}(g,g) \leq \bgamma^{-1}\norm{(I-\bar{P}^2) g}_{\bmu}^2
    \end{equation*}
    where the first inequality comes from Lemma \ref{lem:D*D_decomposition}, the equality from Lemma \ref{lem:defect_second_order_lift} and the inequality is consequence of the Poincar\'{e} inequality for $\bar{P}$. Therefore all $\kappa_{+}^2, \kappa_{\rms}^2$ quantities above can be bounded by $\bgamma^{-1}$. This bound can be fine for $\kappa_+$ as it is in factor with $p$, however using the same bound for $\kappa_{\rms}$ fails to exploit the persistence of motion: the bound on $\gamma^{-1}$, e.g. in Corollary \ref{cor:1projection_case}, is optimized with $p = 1$ and gives $\gamma^{-1} \lesssim \bgamma^{-1}$ with the choice of $T \asymp \bgamma^{-1/2}$. In order to obtain improvement over the diffusive rate one thus needs to prove a bound on $\kappa_{\rms}^2$ strictly better than $\bgamma^{-1}$, ideally $\kappa_{\rms}^2 \lesssim 1$ to obtain a quadratic speed-up.
\end{remark}

\subsection{Flow Poincar\'{e} inequalities for persistent Metropolis chains}\label{sec:persistent_metropolis}

We now apply the FPI framework and specifically Theorem \ref{thm:FPI_anisotropic} to study non-reversible lifts of Metropolis Hastings chains. We start by presenting the general setup, then state a flow Poincar\'{e} inequality under two different assumptions on the target invariant measure: Theorem \ref{thm:persistent_metropolis_lipschitz} considers the case of a bounded, Lipschitz potential on the $d$-dimensional torus $\bT^d$, whereas Theorem \ref{thm:persistent_metropolis_convex} considers a log-concave measure on $\bR^d$ defined by a convex, smooth potential.

\subsubsection{General setup}

We consider the base state space $\cX$ to be either $\bR^d$ or $\bT^d := \left(\bR / \bZ \right)^d $ for an integer $d \geq 1$ and $\cV \subset \bR^d$. Let $\bmu, \nu$ be probability measures on $\cX, \cV$ respectively, which we suppose have full support. We suppose $\bmu$ admits a density $\rho$ w.r.t. the Lebesgue measure, and assume without loss of generality that it takes the form
\begin{equation*}
    \rho(x) \propto e^{-\bfU(x)}
\end{equation*}
for a potential function $\bfU: \cX \rightarrow \bR$. The random walk Metropolis chain is the Markov chain on $\cX$ given by the transition kernel:
\begin{equation}\label{eq:projected_random_metropolis}
        \bar{P}f(x) = \int \left[\alpha(x,v) f(x+v) + \left(1-\alpha(x,v) \right) f(x) \right] \, \nu(dv)
\end{equation}
where
\begin{equation*}
    \alpha(x,v) := 1 \wedge \frac{\rho(x+v)}{\rho(x)}.
\end{equation*}
We will suppose that $\nu$ is symmetric, i.e. $V \stackrel{d}{=} -V$ under $V \sim \nu$, which makes the chain reversible w.r.t. $\bmu$. For simplicity, we will also suppose that $\bar{P}$ is a non-negative operator, in order to easily relate $I -\bar{P}$ and $I-\bar{P}^2$, as explained in Remark \ref{rk:periodicity}. Lemma 3.1 of \cite{baxendaleRenewal2005} gives a sufficient condition for this condition, showing in particular that it holds for isotropic gaussian increments $\nu = \cN(0, \sigma^2 I)$.

A natural way to lift this chain to a non-reversible consists in incorporating persistence in the velocity, i.e. considering the Markov chain on $\cX \times \cV$ with transition kernel
\begin{equation}\label{eq:persistent_MH_no_slice}
    Q f(x,v) := (1-p) \left[ \alpha(x,v) f(x+v,v) + (1-\alpha(x,v)) f(x,-v) \right] + p  \bar{P}f(x)
\end{equation}
for a given $p \in [0,1]$. Here with a slight abuse of notation we also write $\bar{P}$ for the operator
\begin{equation*}
        \bar{P}f(x) = \int \left[\alpha(x,w) f(x+w,w) + \left(1-\alpha(x,w) \right) f(x,-w) \right] \, \nu(dw).
\end{equation*}
However this chain does not factorize naturally as the product of an orthogonal and reversible Markov operators.

To recover such factorization, we use the model of \cite{nealNonreversiblyUpdatingUniform2020} which augments the state with a second "slice" variable $u \in [0,1]$ encoding the acceptance-rejection step of a Metropolis update. The lifted space is therefore $\cS := \cX \times \cV \times [0,1]$, equipped with the probability measure
\begin{equation*}
    \mu := \bmu \otimes \nu \otimes du.
\end{equation*}
Define the following orthogonal projections on $\cX \times \cV \times [0,1]$:
\begin{align*}
    \Pi_{\rmu} f(x,v,u) &:= \int_0^{1} f(x,v,u') \, du' \\
    \Pi_{\rmv} f(x,v,u) &:= \int f(x,w,u) \, \nu(dw) \\
    \Pi f(x,v,u) &:= \Pi_{\rmu} \Pi_{\rmv} f(x,v,u) = \int_0^1 \int f(x,w,u') \, \nu(dw) \, du'.
\end{align*}
Let $(p_0, p_{\rmu}, p_{\rmv}, p_{\rmu \rmv})$ be a probability vector and consider the Markov chains on $\cX \times \cV \times [0,1]$ defined by the transition kernels:
\begin{equation*}
P_{\mathrm{tr}} f(x,v,u) =  \left\{ \begin{array}{l l }
    f(x+v,v, u \frac{\rho(x)}{\rho(x+v)}) & \text{if $u \leq \frac{\rho(x+v)}{\rho(x)}$} \\
    f(x,-v,u ) & \text{otherwise}
\end{array} \right.
\end{equation*}
and
\begin{equation*}
    P_{\rev} := p_0 I + p_{\rmu} \Pi_{\rmu} + p_{\rmv} \Pi_{\rmv} + p_{\rmu \rmv} \Pi.
\end{equation*}
Our Markov chain of interest has transition matrix $P := P_{\rev} P_{\mathrm{tr}}$. If $p_{\rmu} + p_{\rmu \rmv} = 1$, the slice variable is resampled at every step. Thus the Markov chain $P$ coincides in that case with its projection on $\cX \times \cV$, in the sense of Definition \ref{def:projection_markov}, which is exactly the chain $Q$ of \eqref{eq:persistent_MH_no_slice} with $p = p_{\rmv} + p_{\rmu \rmv}$. Thus the mixing properties of the chain $Q$ can be determined from $P$. We will call this chain a persistent Metropolis chain. 


\begin{remark}
    A non-reversible variant of the Metropolis-Hastings chain known as the guided walk Metropolis was proposed by Gustafson in \cite{gustafsonGuidedWalkMetropolis1998}. It is slightly different from our model: in the one-dimensional case described by Gustafson the state space is $\bR \times \{-1, 1\}$ and we can write its transition kernel as follows: for all $x \in \bR, p \in \{-1,1\}$, $f \in L^2(\bR \times \{-1,1\})$
    \begin{equation*}
        P f(x,p) = \int \left[ \alpha(x,p \abs{v}) f(x+ p \abs{v}, p) + (1-\alpha(x, p \abs{v})) f(x,-p)  \right] \, \nu(dv).
    \end{equation*} 
    Here $\nu = \cN(0, \sigma^2 I)$ and $\alpha(x,v)$ are in our model denoting isotropic gaussian proposals and Metropolis acceptance probability. Thus the guided walk metropolis adds persistence only via the sign of the increment, but the magnitude of the velocity is resampled at every step. Even closer to our model is the zig-zag walk of Monmarch\'{e} \cite{monmarcheKineticWalksSampling2020}, the updates of which coincide with ours in the one-dimensional case. The framework developed in this paper seems perfectly adapted to study these chains, with however one caveat: these two chains do not directly include a refreshment mechanism for the auxiliary variable, so it is not clear to what extent a property like Assumption \ref{hyp:Prev_PI} holds.
\end{remark}

\subsubsection{The case of a bounded, Lipschitz potential on $\bT^d$}

In our first case, we consider $\cX = \bT^d$, and assume a bounded Lipschitz potential, covering in particular the case of a (persistent) random walk for which the potential is zero. 
Specifically we suppose that $\bfU$ is Lipschitz-continuous with Lipschitz constant $L \geq 0$:
\begin{equation}\label{eq:beta_lipschitz}
        \forall x,y \in \cX: \quad \abs{\bfU(x) - \bfU(y)} \leq L \norm{x-y}
\end{equation}
    and
    \begin{equation*}
        \norm{\bfU}_{\infty} := \max_{x \in \cX} \bfU(x).
    \end{equation*}
supposing also without loss of generality that $\bfU \geq 0$. Letting $\unif$ denote the uniform measure on $\bT^d$, we can bound 
\begin{equation}\label{eq:comparison_mu_unif}
    e^{-\norm{\bfU}_{\infty}} \leq \abs{ \frac{d \bmu}{d \unif}} \leq e^{\norm{\bfU}_{\infty}}.
\end{equation}
Thus if $\norm{\bfU}_{\infty}$ is bounded the invariant measure is comparable to the uniform measure. 

\begin{theorem}\label{thm:persistent_metropolis_lipschitz}
    Consider the above setup and suppose $\nu = \cN(0, \sigma^2 I)$. There exist universal constants $C, c > 0$ such that under the above assumptions, if $L \sqrt{\sigma^2 d} \leq c$ then for all $T \geq 2$ the persistent Metropolis chain satisfies a flow Poincar\'{e} inequality with duration $T$ and constant $\cC_{\mathrm{FPI}}$ satisfying
    \begin{equation*}
        \cC_{\mathrm{FPI}} \leq C \left( 1 + \frac{1}{\bgamma T^2} \right) \left[ (1 + L \sqrt{\sigma^2 d} \bgamma^{-1}) (\tp_{\rmu} + \tp_{\rmu}^{-1}) + e^{2 \norm{\bfU}_{\infty}} (1+ L^2 \sigma^2 d \bgamma^{-1})  \tp_{\rmv}^{-1} + \bgamma^{-1} \tp_{\rmv} \right].
    \end{equation*}
    where $\bgamma$ is the absolute spectral gap of the random walk Metropolis chain \eqref{eq:projected_random_metropolis}, and $\tp_u := p_u + p_{uv}$, $\tp_v = p_v + p_{uv}$ are the total refreshment probabilities.
\end{theorem}

Specifying the choice of $T = 2 \vee \lceil \bgamma^{-1/2} \rceil$, and optimizing over $\tp_{\rmu}, \tp_{\rmv}$ with
\begin{equation}\label{eq:pu_pv_flat}
    \tp_{\rmu} =1, \quad \tp_{\rmv} = e^{\norm{\bfU}_{\infty}} \sqrt{\bgamma \left( 1+ L^2 \sigma^2 d \bgamma^{-1} \right)} \wedge 1
\end{equation}
we get:

\begin{corollary}\label{cor:poincare_MH_lipschitz}
    Take $T = 2 \vee \lceil \bgamma^{-1/2} \rceil$ and $\tp_{\rmu}, \tp_{\rmv}$ as in \eqref{eq:pu_pv_flat}. If $\tp_v < 1$ then:
    \begin{equation*}
        \cC_{\mathrm{FPI}} \lesssim \left[ (1 + L \sqrt{\sigma^2 d} \bgamma^{-1}) + e^{\norm{\bfU}_{\infty}} \sqrt{\bgamma^{-1} (1+ L^2 \sigma^2 d \bgamma^{-1})} \right].
    \end{equation*}
\end{corollary}

To complement this result, we use the following simple estimate of the gap $\bgamma^{-1}$.

\begin{proposition}\label{prop:gap_RW_metropolis_torus}
    The transition kernel $\bar{P}^2$ for the random walk Metropolis has spectral gap 
    \begin{equation*}
        e^{-\norm{\bfU}_{\infty}} \left(1 - e^{-4 \pi^2 \sigma^2} \right) \leq \bgamma \leq e^{\norm{\bfU}_{\infty}} \left(1 - e^{-4 \pi^2 \sigma^2}\right)
    \end{equation*}
\end{proposition}

For $\norm{\bfU}_{\infty} \asymp 1$, we thus have $\bgamma^{-1} \asymp \sigma^{-2}$, while our bound becomes 
\begin{equation*}
    \cC_{\mathrm{FPI}} \lesssim (1+L \sqrt{d}) \, \sigma^{-1}.
\end{equation*}
We thus obtain a quadratic improvement in the dependence on $\sigma$, but with an additional factor depending on the dimension and the Lipschitz constant. For a flat potential, where $L \sqrt{d} \lesssim 1$, this constant becomes uniformly bounded and we obtain genuine quadratic speed-up. This holds in particular if $\bfU \equiv 0$, giving a result similar to the bound proved for lifts of random walks on abelian groups in \cite{diaconisAnalysisNonreversibleMarkov2000,eberleRelaxationTimesNonreversible2026}. 


\begin{remark}[Doubly persistent chains]
    The $u$-coordinate is in this paper used mostly as a proof device, in order to fit the framework of Theorem \ref{thm:FPI}. It is natural to ask whether it is of interest to also put persistence on the $u$ variable. It was indeed observed empirically in the work of Neal \cite{nealNonreversiblyUpdatingUniform2020}, while accelerated mixing bounds using non-reversible uniform have recently been proved by Bou-Rabee \cite{bou-rabeePersistencePaysSquareroot2026} and Oberd\"{o}rster \cite{oberdorsterHighprobabilityUniformMixing2026}. Our framework allows the consideration of such chains, but our bounds do not reveal any gain obtained by adding persistence on $u$. Furthermore these bounds appear difficult to improve by Lemma \ref{lem:defect_norms} and Remark \ref{rk:U_defect}. If any improvement is to be made from $u$-persistence, we believe it will require a different application of the flow Poincar\'{e} framework.
\end{remark}

\subsubsection{The case of a convex, smooth potential in $\bR^d$}

In our second case, we consider $\cX = \bR^d$ and assume the invariant measure $\bmu$ is log-concave. More specifically, we make the assumption that the potential is $C^1$, convex and $L$-smooth:
\begin{equation}\label{eq:assumption_smooth_convex_potential}
    \forall x,h \in \bR^d: \quad 0 \leq \bfU(x+h) - \bfU(x) - \bracket{\grad \bfU(x), h} \leq \frac{L}{2} \norm{h}^2.
\end{equation}
Here we write $\grad$ for the standard gradient of a function. We will also restrict to isotropic gaussian proposals for the velocity distribution:  $\nu = \cN(0, \sigma^2 I)$.
In this subsection and the next, we write
\begin{equation}\label{eq:def_varsigma}
    \varsigma := \sqrt{L \sigma^2 d}.
\end{equation}

\begin{theorem}\label{thm:persistent_metropolis_convex}
    Consider the above setup and suppose $\nu = \cN(0, \sigma^2 I)$. There exist universal constants $C, c > 0$ such that under assumption \eqref{eq:assumption_smooth_convex_potential}, if $L \sigma^2 d \leq c$ then for all $T \geq 2$ the persistent Metropolis chain satisfies a flow Poincar\'{e} inequality with duration $T$ and constant
    \begin{equation*}
        \cC_{\mathrm{FPI}} \leq C \left(1+\frac{1}{\bgamma T^2}\right) \left[ \left( \sqrt{d \bgamma^{-1}} + \varsigma \bgamma^{-1} \right) \left(\tp_{\rmu}^{-1} + \tp_{\rmu} \right) + \left(d + \varsigma^2 \bgamma^{-1}\right)\tp_{\rmv} ^{-1} + \bgamma^{-1} \tp_{\rmv} \right]
    \end{equation*}
    where $\bgamma$ is the absolute spectral gap of the random walk Metropolis chain \eqref{eq:projected_random_metropolis}, and $\tp_u := p_u + p_{uv}$, $\tp_v = p_v + p_{uv}$ are the total refreshment probabilities.
\end{theorem}

We specify the choice of parameters. Pick $T = 2 \vee \lceil \bgamma^{-1/2} \rceil$. The bound is then optimized with the choice of
\begin{equation}\label{eq:tpu_tpv_MH_convex}
    \tp_{\rmu} := 1, \qquad \tp_{\rmv} := \sqrt{d \bgamma + \varsigma^2} \wedge 1
\end{equation}
corresponding to no persistence on the slice coordinate, but persistence on the velocity, which yields the following:

\begin{corollary}
    With the choice of $\tp_{\rmu}, \tp_{\rmv}$ as in \eqref{eq:tpu_tpv_MH_convex} we obtain if $\tp_v < 1$ that
    \begin{equation*}
         \cC_{\mathrm{FPI}} \lesssim \left( \sqrt{d \bgamma^{-1}} + \varsigma \bgamma^{-1}  \right).
    \end{equation*}
\end{corollary}

Let us compare more explicitly to the random walk Metropolis. Suppose now that $\bfU$ is $C^2$ and $m$-strongly convex, i.e. the lower bound of \eqref{eq:assumption_smooth_convex_potential} is strengthened to:
\begin{equation*}
    \forall x,h \in \bR^d: \quad \bfU(x+h) - \bfU(x) - \bracket{\grad \bfU(x), h} \geq m \frac{\norm{h}^2}{2}.
\end{equation*}
for some $m >0$. Let then $K := \frac{L}{m}> 0$ be the condition number. Under these assumptions, the spectral gap of the random walk Metropolis has been studied by Andrieu et al in \cite{andrieuExplicitConvergenceBounds2024}. Specifically Theorem 1 and Equation (4) of this reference establish:
    \begin{equation}
        \frac{d}{\varsigma^2} \lesssim \bgamma^{-1} \lesssim \frac{K d}{\varsigma^2}.
    \end{equation}
Plugging this bound in the above corollary, $\varsigma \bgamma^{-1}$ is the dominating term and so we obtain the bound advertised in \eqref{eq:C_FPI_persistent_convex}:

\begin{corollary}\label{cor:poincare_MH}
    In the above setting, provided $\varsigma^2$ is smaller than a certain universal constant we have:
    \begin{equation*}
        \cC_{\mathrm{FPI}} \lesssim \frac{K d}{\varsigma}.
    \end{equation*}
\end{corollary}

%% file: flat_potential.tex
\section{Generic bounds and proofs for bounded, Lipschitz potentials (Theorem \ref{thm:persistent_metropolis_lipschitz})}\label{sec:proof_persistent_lipschitz}

In this section we establish several lemmas that will be used for both the convex, smooth and bounded, Lipschitz case, then prove Theorem \ref{thm:persistent_metropolis_lipschitz}. We start by checking the isometry property of $P_{\mathrm{tr}}$. The rest of the proofs will rely on Theorem \ref{thm:FPI_anisotropic}, so all we need to do is get bounds on the defect operators $\norm{D_+ g}_{\bmu}^2, \norm{D_{\rms} g}_{\bmu}^2$.

\subsection{Orthogonality of $P_{\mathrm{tr}}$}

\begin{lemma}\label{lem:Ptr_slice}
    $P_{tr}$ is orthogonal, with adjoint
    \begin{equation*}
        P_{tr}^{\ast} f(x,v,u) =  \left\{ \begin{array}{l l }
        f(x-v,v, u \frac{\rho(x)}{\rho(x-v)}) & \text{if $u \leq \frac{\rho(x-v)}{\rho(x)}$} \\
        f(x,-v,u ) & \text{otherwise}
    \end{array} \right. .
    \end{equation*}
\end{lemma}

\begin{proof}
    For all $f,g \in L^2(\cS, \mu)$ compute
    \begin{align*}
        \bracket{P_{\mathrm{tr}} f, g}_{\mu} &= \int_{\cX \times \cV} \int_0^{\alpha(x,v)} f \left(x+v,v,u \frac{\rho(x)}{\rho(x+v)}\right) g(x,v,u) \, du \, \bmu(dx) \nu(dv) \\
        &\qquad + \int_{\cX \times \cV} \int_{\alpha(x,v)}^1 f(x,-v,u) g(x,v,u) \, du \, \bmu(dx) \nu(dv). 
    \end{align*}
    For the first integral, the change of variable $(y,u') = \left(x+v, u \frac{\rho(x)}{\rho(x+v)}\right)$ and the detailed balance equation $\rho(y-v) \alpha(y-v,v) = \rho(y) \alpha(y,-v)$ imply:
    \begin{align*}
        &\int_{\cX \times \cV} \int_0^{\alpha(x,v)} f \left(x+v,v,u \frac{\rho(x)}{\rho(x+v)}\right) g(x,v,u) \, du \, \bmu(dx) \nu(dv)  \\
        &\qquad = \int_{\cX \times \cV} \int_0^{\alpha(y-v,v) \frac{\rho(y-v)}{\rho(y)}} f(y,v,u') g \left(y-v,v,u' \frac{\rho(y)}{\rho(y-v)} \right) \, \frac{\rho(y)}{\rho(y-v)} \rho(y-v) \, du' \, dy \, \nu(dv) \\
        &= \int_{\cX \times \cV} \int_0^{\alpha(y,-v)} f(y,v,u') g \left(y-v,v,u' \frac{\rho(y)}{\rho(y-v)} \right) \, du' \, \bmu(dy) \, \nu(dv).
    \end{align*}
    For the second integral, the change of variable $v \mapsto -v$ gives by symmetry of $\nu$:
    \begin{align*}
        \int_{\cX \times \cV} \int_{\alpha(x,v)}^1 f(x,-v,u) g(x,v,u) \, du \, \bmu(dx) \nu(dv) &= \int_{\cX \times \cV} \int_{\alpha(x,-v)}^1 f(x,v,u) g(x,-v,u) \, du \, \bmu(dx) \nu(dv).
    \end{align*}
    Combining both integral we thus get the expression $P_{\mathrm{tr}}^{\ast}$ of the statement. It is easily checked that $P_{\mathrm{tr}}^{\ast}$ is the inverse of $P_{\mathrm{tr}}$.
\end{proof}

\subsection{General expressions of the defect operators}\label{subsec:general_bounds}

Given $g \in L^2(\cX, \bmu), x \in \cX, v \in \cV$ we will write
\begin{equation*}
        \nabla_v g(x) := g(x+v) - g(x).
\end{equation*}
and
\begin{equation*}
    \Delta_v g(x) := \frac{g(x+v) + g(x-v) - 2 g(x)}{2}.
\end{equation*}
Throughout the proofs, $(X,V,U)$ denotes a triplet of random variables on $\cS$ with distribution $\mu = \bmu \otimes \nu \otimes du$. Note that for all $g \in L^2(\cX, \bmu)$
    \begin{equation}\label{eq:dirichlet_form}
        \cE_{\bar{P}}(g,g) = \frac{1}{2} \bE_{X,V} \sbra{\alpha(X,V) \nabla_V g(X)^2}.
    \end{equation}

We start by providing explicit expressions for the defect operators \eqref{eq:notation_defect_uv}. 

\begin{lemma}\label{lem:defect_norms}
    For all $g \in L^2(\cX, \bmu)$, we have:
    \begin{enumerate}[label=(\roman*)]
        \item $\norm{D_{+,\rmu}g}_{\bmu}^2 = \bE_{X,V} \sbra{\alpha(X,V) (1-\alpha(X,V))\nabla_V g(X)^2}$
        \item $\norm{D_{\rms,\rmu} g}_{\bmu}^2 = \frac{1}{2} \norm{D_{+,\rmu} g}^2 + \frac{1}{2} \bE_{X,V} \sbra{ \left( \alpha(X,V) \wedge \alpha(X,-V) - \alpha(X,V) \alpha(X,-V) \right) \nabla_V g(X) \nabla_{-V} g(X)}$ 
        \item $\norm{D_{+,\rmv}g}_{\bmu}^2 = \bE_{X} \sbra{ \Var_V \cond{\alpha(X,V) \nabla_V g(X)}{X}}$
        \item $\norm{D_{\rms,\rmv}g}_{\bmu}^2 \leq 2 \bE_{X} \sbra{\Var_V \cond{\Delta_V g(X)}{X}} + 2 \bE_{X} \sbra{ \Var_V \cond{(1-\alpha(X,V)) \nabla_{V} g(X)}{X}}.$
        
        If $\bfU \equiv 0$, we actually have $\norm{D_{\rms,\rmv}g}_{\bmu}^2 = \bE_{X} \sbra{\Var_V \cond{\Delta_V g(X)}{X}}$.
    \end{enumerate}
\end{lemma}

\begin{remark}\label{rk:U_defect}
    Notice that the quantity $\alpha(x,v) \wedge \alpha(x,-v) - \alpha(x,v) \alpha(x,-v)$ appearing in $D_{\rms,\rmu}$ is always non-negative, and zero only if and only if $\alpha(x,v) = 1$ or $\alpha(x,-v) =1$. Thus it can only be non-zero if $\nabla_v \bfU(x) > 0$ and $\nabla_{-v} \bfU(x) > 0$, so we deduce that for $g = \bfU$ this term is always non-negative. As a consequence 
    \begin{equation*}
        \frac{1}{2}\norm{D_{+,\rmu} \bfU}_{\bmu}^2 \leq \norm{D_{\rms,\rmu} \bfU}_{\bmu}^2 \leq \norm{D_{+,\rmu} \bfU}_{\bmu}^2
    \end{equation*}
    which shows we cannot expect a better bound on $\norm{D_{\rms,\rmu} g}_{\bmu}^2$ than on $\norm{D_{+,\rmu} g}_{\bmu}^2$.
\end{remark}

\begin{proof}
    We can write
    \begin{equation*}
        P_{\mathrm{tr}} (g \circ \pi)(x,v,u) = g(x) + \II_{u \leq \alpha(x,v)} \nabla_v g(x).
    \end{equation*}
    Since $g(x)$ is independent of $u$ and $v$, it is mapped to $0$ under all defect operators considered here. Specifically:
    \begin{enumerate}[label=(\roman*)]
        \item we obtain:
    \begin{equation*}
        D_{+,\rmu} g(x,v,u) = \II_{u \leq \alpha(x,v)} \nabla_v g(x) - \alpha(x,v) \nabla_{v} g(x)
    \end{equation*}
    so
    \begin{align*}
        \norm{D_{+,\rmu}g}_{\bmu}^2 &= \bE_{X,V} \sbra{\Var_U \cond{\II_{U \leq \alpha(X,V)} \nabla_V g(X)}{X,V}} \\
        &= \bE_{X,V} \sbra{\alpha(X,V) (1-\alpha(X,V))\nabla_V g(X)^2}.
    \end{align*}

    \item Let $D_{-,\rmu}g := (I-\Pi_{\rmu})(P_{\mathrm{tr}}^{\ast})(g \circ \pi)$ denote the defect operator of $P_{\mathrm{tr}}^{\ast}$. From the definition, $D_{\rms,\rmu} = \frac{1}{2}(D_{+,\rmu} + D_{-,\rmu})$ thus
    \begin{equation*}
        \norm{D_{\rms,\rmu} g}_{\bmu}^2 = \frac{1}{4}\norm{D_{+,\rmu} g}_{\bmu}^2 + \frac{1}{4}\norm{D_{-,\rmu} g}_{\bmu}^2 + \frac{1}{2} \bracket{D_{+,\rmu} g, D_{-,\rmu} g}_{\bmu}.
    \end{equation*}
    By symmetry of $\nu$ the two first terms are equal, while the cross-term is
    \begin{align*}
        \bracket{D_{+,\rmu} g, D_{-,\rmu} g}_{\bmu} &= \bE_{X,V} \sbra{\Cov_U \cond{\left(\II_{U \leq \alpha(X,V)} \II_{U \leq \alpha(X,-V)} \right) \nabla_V g(X) \nabla_{-V} g(X)}{X,V}} \\
        &= \bE_{X,V} \sbra{ \left( \alpha(X,V) \wedge \alpha(X,-V) - \alpha(X,V) \alpha(X,-V) \right) \nabla_V g(X) \nabla_{-V} g(X)}.
    \end{align*}
    This proves the expression for $D_{\rms,\rmu}$. For the bounds notice that for all $(x,v) \in \cX \times \cV$ we can bound 
    \begin{equation*}
        \abs{\alpha(x,v) \wedge \alpha(x,-v) - \alpha(x,v) \alpha(x,-v)} \leq a \sqrt{\alpha(x,v) \left(1 - \alpha(x,v) \right) \alpha(x,-v) \left(1 - \alpha(x,-v) \right)}
    \end{equation*}
    so the inequalities follow from the AM-GM inequality. 

    \item Here
    \begin{equation*}
       D_{+,\rmv} g(x,v,u) = \alpha(x,v) \nabla_v g(x) - \bE_V \sbra{\alpha(x,V) \nabla_{V} g(x)}
    \end{equation*}
    and
    \begin{align*}
        \norm{D_{+,\rmv}g}_{\bmu}^2 = \bE_X \sbra{ \Var \cond{\alpha(X,V) \nabla_V g(X)}{X}}
    \end{align*}

    \item Using Cauchy-Schwarz inequality twice and the fact that $\Delta_v = \frac{1}{2} (\nabla_v + \nabla_{-v})$:
    \begin{align*}
         \norm{D_{\rms,\rmv}g}_{\bmu}^2 &= \frac{1}{4} \bE_X \sbra{ \Var_V \cond{\alpha(X,V) \nabla_V g(X) + \alpha(X,-V) \nabla_{-V} g(X)}{X}} \\
        &\leq \frac{1}{2} \bE_X \sbra{ \Var_V \cond{\nabla_V g(X) + \nabla_{-V} g(X) }{X}}\\
        &\qquad + \frac{1}{2} \bE_X \sbra{\Var_V \cond{\left(1- \alpha(X,V)\right) \nabla_{V} g(X) + \left(1-\alpha(X,-V)\right) \nabla_{-V} g(X)}{X}} \\
        &\leq 2 \bE_X \sbra{ \Var_V \cond{\Delta_V g(X)}{X}} + 2 \bE_X \sbra{\Var_V \cond{\left(1-\alpha(X,V)\right) \nabla_{V} g(X)}{X}}.
    \end{align*}
    Finally note that in the case $\bfU \equiv 0$ all acceptance probabilities are $1$ so one immediately gets the first variance term without the use of Cauchy-Schwarz inequality.
    \end{enumerate}
\end{proof}

\subsection{Gaussian tail lemmas}

We now state a simple technical lemma we will use to bound acceptance probabilities, both for the flat and convex potential cases.  

\begin{lemma}\label{lem:gaussian_tail}
    Suppose $\nu := \cN(0, \sigma^2 I)$ and let $\phi: \bR^{\cV} \rightarrow \bR_+$. Suppose there exists $A \geq 1, B \geq 0$ such that $\phi(2 v) \leq A e^{B \norm{v}} \phi(v)$ for all $v \in \cV$. There exists a universal constant $C > 0$ such that for all $a \geq 0$, if $a \sigma^2 d \leq 1/C$, then  
    \begin{equation*}
        \int_{\cV} \norm{v}^2 e^{a \norm{v}^2} \phi(v) \, \nu(dv) \leq A e^{B^2 \sigma^2} C \sigma^2 d \int_{\cV} \phi(v) \, \nu(dv).
    \end{equation*}
\end{lemma}

\begin{proof}
    Let $K := \sqrt{C \sigma^2 d}$ for a universal constant $C > 0$ to determine, $a \geq 0$ and suppose that $a \sigma^2 d \leq 1/C$. 
   Split the integral into
    \begin{equation*}
        I:= \int_{\cV} \norm{v}^2 e^{a \norm{v}^2} \phi(v) \, \nu(dv) =: I_{\leq K} + I_{> K}
    \end{equation*}
    where $I_{\leq K}, I_{> K}$ are the integrals restricted to the domains $\norm{v} \leq K$ and $\norm{v} > K$ respectively. By construction the assumption on $a$ gives
    \begin{equation*}
        I_{\leq K} \leq C \sigma^2 d \ e \int_{\cV} \phi(v) \, \nu(dv).
    \end{equation*}
    For the remaining integral, let $q_{\sigma}$ denote the density of $\nu = \cN(0, \sigma^2 I)$. 
    Note that
    \begin{equation*}
        e^{a \norm{v}^2} q_{\sigma}(v) = e^{-\left(\frac{3}{4} - 2 a \sigma^2 \right) \frac{\norm{v}^2}{2 \sigma^2}} q_{\sigma}(v/2) =: e^{-a' \norm{v}^2} q_{\sigma}(v/2).
    \end{equation*}
    where we write $a' := \frac{1}{2 \sigma^2} \left(\frac{3}{4} - 2 a \sigma^2 \right)$. Thus a change of variable $v' = v/2$ and the assumption on $\phi$ give:
    \begin{align*}
        I_{> K} &= \int_{\norm{v} > K} \norm{v}^2 e^{-a' \norm{v}^2} \phi(v) q_{\sigma}(v/2) \, dv \\
        &= 2^{d+2} \int_{\norm{v'} > K /2} \norm{v'}^2 e^{-4 a' \norm{v'}^2} \phi(2 v') q_{\sigma}(v') \, dv' \\
        &\leq A 2^{d+2} \int_{\norm{v} > K /2} \norm{v}^2 e^{-4 a' \norm{v}^2 + B \norm{v}} \phi(v) q_{\sigma}(v) \, dv.
    \end{align*} 
    Completing the square we then bound: 
    \begin{align*}
        e^{- a' \norm{v}^2 + B \norm{v}} = e^{-a' \left( \norm{v} - \frac{B}{2 a'} \right)^2 + \frac{B^2}{4 a'}} \leq e^{\frac{B^2}{4 a'}}.
    \end{align*}
    Picking $C$ large enough ensures $2 a \sigma^2 < 1/4$, thus $a' \geq \frac{1}{4 \sigma^2}$ and 
    \begin{equation*}
        e^{\frac{B^2}{4 a'}} \leq e^{B^2 \sigma^2}.
    \end{equation*}
    Up to taking $C$ even larger, we can also bound 
    \begin{equation*}
        \norm{v}^2 e^{-3 a' \norm{v}^2} \leq C \sigma^2 e^{\frac{- \norm{v}^2}{2 \sigma^2}} \leq C \sigma^2 e^{-C d / 8}
    \end{equation*}
    for all $v$ such that $\norm{v} > K /2$. Finally pick $C$ large enough so that it also compensate for the $2^d$ factor and obtain  
    \begin{equation*}
         I_{> K} \leq A C \sigma^2 e^{B^2 \sigma^2}  \int_{\cV} \phi(v) q_{\sigma}(v) \, dv.
    \end{equation*}



\end{proof}

For the convex case, we will also need the following two-variable version. 

\begin{lemma}\label{lem:gaussian_tail_2variables}
    Suppose $\nu := \cN(0, \sigma^2 I)$ and let $\psi: \bR^{\cV} \times \bR^{\cV} \rightarrow \bR_+$. Suppose there exists $A \geq 1$ such that $\psi(2 v, w) \leq A \psi(v,w)$ and $\psi(v, 2 w) \leq A \psi(v,w)$ and for all $v,w \in \cV$. There exists a universal constant $C > 0$ such that for all $a \geq 0$, if $a \sigma^2 d \leq 1/C$, then  
    \begin{equation*}
        \int_{\cV \times \cV} \norm{v}^2 \norm{w}^2 e^{a (\norm{v}^2 + \norm{w}^2)} \psi(v,w) \, \nu(dv) \nu(dw) \leq A^2 C \sigma^4 d^2 \int_{\cV \times \cV} \psi(v,w) \, \nu(dv) \nu(dw).
    \end{equation*}
\end{lemma}

\begin{proof}
    Apply the previous lemma twice, first to the function $v \mapsto \psi(v,w)$ for fixed $w$, then to the function $w \mapsto \int \psi(v,w) \, \nu(dv)$.
\end{proof}

We will apply the previous lemma with two functions for which we now check the "doubling condition" on $\phi(2v)$.

\begin{lemma}\label{lem:doubling_condition}
    \begin{enumerate}[label=(\roman*)]
        \item  Let $f \in L^2(\cX, \bmu)$ and consider the function $\phi: \cV \rightarrow \bR$ given by:
        \begin{equation*}
        \phi(v) := \int \alpha(x,v) \left[\nabla_v f(x) \right]^2 \, \bmu(dx).
    \end{equation*}
    If $\bfU$ is convex then $\phi(2 v) \leq 4 \phi(v)$ for all $v \in \cV$. If $\bfU$ is $L$-Lipschitz we have that $\phi(2 v) \leq 4 e^{L \norm{v}} \phi(v)$.
    \item Let $f \in L^2(\cX, \bmu)$ and consider the function $\psi: \cV \times \cV \rightarrow \bR$ given by:
        \begin{equation*}
        \psi(v,w) := e^{- L \norm{v} \norm{w}} \int \alpha(x,v) \alpha(x,w) \left[\nabla_v \nabla_w f(x) \right]^2 \, \bmu(dx).
    \end{equation*}
    If $\bfU$ is convex and $L$-smooth then $\psi(2 v, w) \leq 4 \psi(v, w)$ and $\psi(v, 2 w) \leq 4 \psi(v, w)$ for all $v,w \in \cV$. 
    \end{enumerate}
\end{lemma}

\begin{proof}
    Note that $\nabla_{2v} f(x) = \nabla_v f(x) + \nabla_v f(x+v)$. We then compare the weights $\rho(x) \alpha(x,2v) = e^{-\bfU(x)} \wedge e^{-\bfU(x+2v)}$.    
    In the case $\bfU$ is convex, we can bound
    \begin{equation*}
        \rho(x) \alpha(x, 2v) \leq \min \left(\rho(x) \alpha(x,v), \rho(x+v) \alpha(x+v,v) \right).
    \end{equation*}
    If $\bfU$ is $L$-Lipschitz case, we bound instead
    \begin{equation*}
        \rho(x) \alpha(x,2v) \leq e^{L \norm{v}} \min \left(\rho(x) \alpha(x,v), \rho(x+v) \alpha(x+v,v) \right).
    \end{equation*}
    Thus using the inequality $(a+b)^2 \leq 2 (a^2 + b^2)$ and a change of variable, we deduce for case (i) that
    \begin{align*}
        \phi(2v) &\leq 2 \int \alpha(x,v) \left[\nabla_v f(x) \right]^2 \, \bmu(dx) + 2 \int \rho(x+v) \alpha(x+v,v) \left[\nabla_v f(x+v) \right]^2 \, dx \\
        &= 4 \phi(v)
    \end{align*}
    for convex $\bfU$ and with an additional factor $e^{L \norm{v}}$ in the Lipschitz case. 

    The same arguments apply for (ii), giving 
    \begin{align*}
        \psi(2v,w) &\leq 2 e^{- 2 L \norm{v} \norm{w}} \int \alpha(x,v) \alpha(x,w) \left[\nabla_v \nabla_w f(x) \right]^2 \, \bmu(dx) \\
        &\qquad + 2 e^{- 2 L \norm{v} \norm{w}} \int \rho(x+v) \alpha(x+v,v) \alpha(x,w)  \left[ \nabla_v \nabla_w f(x+v) \right]^2 \, dx.
    \end{align*}
    The only additional term bound is $\alpha(x,w)$. Using the $L$-smoothness,
    \begin{equation*}
        \frac{\alpha(x,w)}{\alpha(x+v,w)} \leq e^{\abs{\nabla v \nabla_w \bfU(x)}} \leq e^{L \norm{v} \norm{w}}
    \end{equation*}
    thus we can bound $\alpha(x,w) \leq e^{L \norm{v} \norm{w}} \alpha(x+v,w)$ and after simplification of the exponential factor we obtain $\psi(2v,w) 
    \leq 4 \psi(v,w)$. Finally the bound $\psi(v,2w) \leq 4 \psi(v,w)$ by symmetry.
\end{proof}

\subsection{Proof for the random walk case}

We first consider the case of a persistent random walk, for which $\bfU \equiv 0$ and $\alpha(x,v) = 1$ for all $x \in \cX$ and $v \in \cV$. 

\begin{lemma}\label{lem:kappa_persistent_random_walk}
    Suppose $\bfU \equiv 0$. 
    Then for all $g \in L^2(\cX, \unif)$, we have
    \begin{equation*}
        \norm{D_{\rms} g}_{\unif}^2 = \bE_X \sbra{\Var_V \cond{\Delta_V g(X)}{X}} \leq \kappa_{RW}^2 \norm{(I-\bar{P}^2)g }_{\unif}^2.
    \end{equation*}
    with
    \begin{equation*}
       \kappa_{RW}^2 = \sup_{\substack{k \in \bZ^d \\ k \neq 0}} \frac{\Var_V \sbra{\cos \left( 2 \pi k \cdot V\right)}}{\left(1-\bE_V \sbra{\cos \left( 2 \pi k \cdot V\right)}^2 \right)^2}.
    \end{equation*}
    In particular for $\nu = \cN(0, \sigma^2 I)$ 
    \begin{equation*}
        \kappa_{RW}^2 = \frac{1}{2}.
    \end{equation*}
\end{lemma}

\begin{proof}
    Suppose $\bfU \equiv 0$. Then using $\alpha \equiv 1$ in Lemma \ref{lem:defect_norms} shows that 
    \begin{equation*}
        \norm{D_{\rms} g}_{\bmu}^2 = \bE_X \sbra{\Var_V \cond{\Delta_V g(X)}{X}}
    \end{equation*}
    for all $g \in L^2(\cX, \bmu)$. The gain in symmetry allows us to use Fourier transform. Given $k \in \bZ^d$, define
    \begin{equation*}
        e_k(x):=\exp \left(2 i \pi k \cdot x \right).
    \end{equation*}
    Then by symmetry of $\nu$ one has that
    \begin{equation*}
        (I-\bar{P}) e_k = \left(1-\bE_V \sbra{\cos \left( 2 \pi k \cdot V\right)} \right)e_k
    \end{equation*}
    while
    \begin{equation*}
        \Delta_v e_k(x,v) = \left( \cos \left( 2 \pi k \cdot v\right) - 1 \right) e_k(x).
    \end{equation*}
    Therefore provided the denominator is non zero,
    \begin{equation*}
        \frac{\norm{D_{\rms} e_k}_{\bmu}^2}{\norm{(I - \bar{P}^2) e_k}_{\bmu}^2} =  \frac{\Var_V \sbra{\cos \left( 2 \pi k \cdot V\right)}}{\left(1-\bE_V \sbra{\cos \left( 2 \pi k \cdot V\right)}^2 \right)^2}.
     \end{equation*}
     The result follows by maximizing over $k$, as the family $(e_k)_{k \in \bZ^d}$ is an orthonormal basis of $L^2(\cX, \bmu)$ which diagonalizes $\bar{P}$.

    Finally if $\nu \sim \cN(0, \sigma^2 I)$, then we can compute the expectation and variance explicitly to arrive at
    \begin{equation*}
        \phi(k) := \bE_V \sbra{\cos \left( 2 \pi k \cdot V\right)} = e^{- 2 \pi^2 \norm{k}^2 \sigma^2}
    \end{equation*}
    and 
    \begin{align*}
        \Var_V \sbra{\cos \left( 2 \pi k \cdot V\right)} &= \frac{1}{2}\left(1 + \phi(2k)\right) - \phi(k)^2 \\
        &= \frac{1}{2}\left(1 + \phi(k)^4 \right) - \phi(k)^2 \\
        &= \frac{1}{2} \left(1 - \phi(k)^2\right)^2
    \end{align*}
    which gives the result. 
\end{proof}

\begin{proof}[Proof of Proposition \ref{prop:gap_RW_metropolis_torus}]
    Let $Q$ denote the transition kernel of the random walk.  From the Fourier computation of the previous proof, we can see that the spectral gap is $1 - e^{- 2 \pi^2 \sigma^2}$ for the case where $\bfU \equiv 0$. By a simple comparison of Dirichlet forms, we have 
    \begin{equation*}
        \inf \rho \, \cE_{Q}(f,f)\leq \cE_{\bar{P}}(f,f) \leq \sup \rho \, \cE_{Q}(f,f)
    \end{equation*}
    for all $f \in L_0^{2}(\bmu)$. 
    Using the property $\Var_{\bmu}(f) = \inf_c \norm{f - c}_{\bmu}^2$, we also have
    \begin{equation*}
        \inf \rho \, \Var_{\unif}(f) \leq \Var_{\bmu}(f) \leq \sup \rho \, \Var_{\unif}(f)
    \end{equation*}
    Thus in total we deduce that the spectral gap $g$ of $\bar{P}$ satisfies 
    \begin{equation*}
        e^{- \norm{\bfU}_{\infty}} (1 - e^{- 2 \pi^2 \sigma^2}) \leq g \leq e^{\norm{\bfU}_{\infty}} (1 - e^{- 2 \pi^2 \sigma^2}).
    \end{equation*}
    Finally the gap $\bgamma$ of $\bar{P}^2$ is given by $\bgamma = g(2-g)$. Since the map $\phi: x \mapsto x(2-x)$ is increasing, concave and satisfies $\phi(0)=0$, we deduce 
    \begin{equation*}
        \bgamma \geq \phi(e^{- \norm{\bfU}_{\infty}} (1 - e^{- 2 \pi^2 \sigma^2})) \geq e^{- \norm{\bfU}_{\infty}} \phi (1 - e^{- 2 \pi^2 \sigma^2}) = e^{- \norm{\bfU}_{\infty}} (1- e^{-4 \pi^2 \sigma^2}).
    \end{equation*} 
    Exchanging the roles of $Q$ and $\bar{P}$ gives the opposite inequality. 
\end{proof}

\subsection{Proof for a bounded, Lipschitz potential (Theorem \ref{thm:persistent_metropolis_lipschitz})}

We move back to the case where $\bfU \nequiv 0$. We will combine the previous lemma with a change of measure permitted by \eqref{eq:comparison_mu_unif} to bound the corresponding term in Lemma \ref{lem:defect_norms}. This will leave us the two other terms to bound, which we do in the following lemma.

\begin{lemma}\label{lem:rejection_variance}
    There exists a universal constant $c >0$ such that if $L \sqrt{\sigma^2 d} < c$ then for all $g \in L^2(\cX, \bmu)$ we have 
    \begin{equation*}
       \bE_{X,V} \sbra{\alpha(X,V) \left(1 - \alpha(X,V) \right) \nabla_V g(X)^2} \lesssim L \sqrt{\sigma^2 d}  \, \cE_{\bar{P}}(g,g)
    \end{equation*}
    and
    \begin{equation*}
        \bE_{X,V} \sbra{ (1-\alpha(X,V))^2 \nabla_{V} g(X)^2} \lesssim L^2 \sigma^2 d \, \cE_{\bar{P}}(g,g).
    \end{equation*}
\end{lemma}

\begin{proof}
    Notice that for all $x \in \cX, v \in \cV$,
    \begin{equation*}
        \alpha(x,v) = e^{-\left[\nabla_v \bfU(x)\right]_+}
    \end{equation*}
    so by the Lipschitz assumption \eqref{eq:beta_lipschitz} and the inequality $e^{x} \geq 1+x$ we can bound 
    \begin{align*}
        0 \leq 1 - \alpha(x,v) \leq \left[\nabla_v \bfU(x)\right]_+ \leq L \norm{v}.
    \end{align*}
    Combined with Cauchy-Schwarz inequality this shows:
    \begin{align*}
        \bE_{X,V} \sbra{\alpha(X,V) \left(1 - \alpha(X,V) \right) \nabla_V g(X)^2} &\leq L \, \bE_{X,V} \sbra{ \norm{V} \alpha(X,V) \nabla_V g(X)^2} \\
        &\leq L \, \bE_{X,V} \sbra{ \norm{V}^2 \alpha(X,V) \nabla_V g(X)^2}^{1/2} \bE_{X,V} \sbra{\alpha(X,V) \nabla_V g(X)^2}^{1/2}.
    \end{align*}
    Now apply Lemma \ref{lem:gaussian_tail} with the function $\phi(v) = \bE_X \cond{\alpha(X,V) \nabla_V g(X)^2}{V=v}$. We checked that $\phi(2v) \leq 4 e^{L \norm{V}} \phi(v)$ in Lemma \ref{lem:doubling_condition} so that the lemma and \eqref{eq:dirichlet_form} give:
    \begin{equation*}
        \bE_{X,V} \sbra{ \norm{V}^2 \alpha(X,V) \nabla_V g(X)^2} \lesssim \sigma^2 d e^{L^2 \sigma^2} \, \cE_{\bar{P}}(g,g)
    \end{equation*}
    provided $L \sqrt{\sigma^2 d}$ is small enough. This condition also gives $e^{L^2 \sigma^2} \lesssim 1$, proving the first inequality.
    
    For the second inequality, we use what precedes to upper bound $(1-\alpha(x,v))^2 \leq L^2 \norm{v}^2$ but also lower bound 
    \begin{equation*}
        \alpha(x,v) \geq e^{-L \norm{v}}
    \end{equation*}
    to obtain 
    \begin{align*}
        \bE_{X,V} \sbra{ (1-\alpha(X,V))^2 \nabla_{V} g(X)^2} \leq L^2 \bE_{X,V} \sbra{ \norm{V}^2 e^{L \norm{V}} \alpha(X,V) \nabla_{V} g(X)^2}.
    \end{align*}
    Then Lemmas \ref{lem:gaussian_tail} and \ref{lem:doubling_condition} give that, provided that $L \sqrt{\sigma^2 d}$ is smaller than a universal constant $c > 0$:
    \begin{align*}
        \bE_{X,V} \sbra{ (1-\alpha(X,V))^2 \nabla_{V} g(X)^2} &\lesssim L^2 \sigma^2 d e^{L^2 \sigma^2} \, \cE_{\bar{P}}(g,g) \\
        &\lesssim L^2 \sigma^2 d  \, \cE_{\bar{P}}(g,g).
    \end{align*}
\end{proof}

\begin{lemma}\label{lem:velocity_variance}
    Recall the value of $\kappa_{RW}$ defined in Lemma \ref{lem:kappa_persistent_random_walk}.
    There exists a universal constant $c >0$ such that if $L \sqrt{\sigma^2 d} < c$ then for all $g \in L^2(\cX, \bmu)$ we have 
    \begin{equation*}
        \bE_{X} \sbra{\Var_V \cond{\Delta_V g(X)}{X}} \lesssim  e^{2 \norm{\bfU}_{\infty}} \kappa_{RW}^2 \left[ \norm{(I-\bar{P}^2)g}_{\bmu \otimes \nu}^2 + 2 L^2 \sigma^2 d \, \cE_{\bar{P}}(g,g) \right].
    \end{equation*}
\end{lemma}

\begin{proof}
    Let
    \begin{equation*}
        Q f(x) := \int_{\cV} f(x+v) \, \nu(dv)
    \end{equation*}
    be the transition kernel of a standard random walk with increments $\nu$. Lemma \ref{lem:kappa_persistent_random_walk} established that
    \begin{equation*}
        \bE_{X \sim \unif} \sbra{\Var_V \cond{\Delta_V g(X)}{X}} \leq \kappa_{RW}^2 \norm{(I-Q^2)f}_{\unif \otimes \nu}^2.
    \end{equation*}
    Using the telescopic identity $Q^2 - \bar{P}^2 = Q (Q - \bar{P}) + (Q- \bar{P}) \bar{P}$, we can bound
    \begin{align*}
        \norm{(Q^2 - \bar{P}^2)f}_{\unif} &\leq \norm{Q (Q - \bar{P})f}_{\unif} + \norm{(Q - \bar{P}) \bar{P}f}_{\unif} \\
        &\leq \norm{(Q - \bar{P})f}_{\unif} + \norm{(Q - \bar{P}) \bar{P}f}_{\unif}
    \end{align*}
    where in the second line we have that $Q$ is a contraction in $L^2(\cX, \unif)$. Then the simple comparison \eqref{eq:comparison_mu_unif} gives
    \begin{align*}
        \bE_{X \sim \bmu} \sbra{\Var_V \cond{\Delta_V g(X)}{X}} &\leq e^{\norm{\bfU}_{\infty}} \bE_{X \sim \unif} \sbra{\Var_V \cond{\Delta_V g(X)}{X}} \\
        &\leq e^{\norm{\bfU}_{\infty}} \kappa_{RW}^2 \norm{(I-Q^2)g}_{\unif \otimes \nu}^2 \\
        &\leq e^{\norm{\bfU}_{\infty}} \kappa_{RW}^2 \left[ \norm{(I-\bar{P}^2)g}_{\unif \otimes \nu} + \norm{(Q^2 - \bar{P}^2)g}_{\unif \otimes \nu} \right]^2 \\
        &\leq e^{\norm{\bfU}_{\infty}} \kappa_{RW}^2 \left[ \norm{(I-\bar{P}^2)g}_{\unif \otimes \nu} + \norm{(Q - \bar{P})g}_{\unif} + \norm{(Q - \bar{P}) \bar{P}g}_{\unif} \right]^2 \\
        &\leq 3 e^{2 \norm{\bfU}_{\infty}} \kappa_{RW}^2 \left[ \norm{(I-\bar{P}^2)g}_{\bmu \otimes \nu}^2 + \norm{(Q - \bar{P})g}_{\bmu \otimes \nu}^2 + \norm{(Q - \bar{P}) \bar{P}g}_{\bmu \otimes \nu}^2 \right].
    \end{align*}
    Now
    \begin{equation*}
        (Q-\bar{P})g(x) = \int  (1-\alpha(x,v)) \nabla_v g(x) \, \nu(dv) = \bE_{V} \cond{(1-\alpha(X,V)) \nabla_V g(X)}{X=x}
    \end{equation*}
    so Jensen's inequality implies
     \begin{equation}
        \norm{(Q - \bar{P})g}_{\bmu}^2 \leq \bE_{X,V} \sbra{(1-\alpha(X,V))^2 \nabla_V g(X)^2} \lesssim L^2 \sigma^2 d \cE_{\bar{P}}(g,g)
    \end{equation}
    by Lemma \ref{lem:rejection_variance} under the requirement that $L \sqrt{\sigma^2 d}$ is small enough. Thus all in all
    \begin{equation*}
        \bE_{X} \sbra{\Var_V \cond{\Delta_V g(X)}{X}} \lesssim e^{2 \norm{\bfU}_{\infty}} \kappa_{RW}^2 \left[ \norm{(I-\bar{P}^2)g}_{\bmu \otimes \nu}^2 + L^2 \sigma^2 d \cE_{\bar{P}}(g,g) + L^2 \sigma^2 d \cE_{\bar{P}}(\bar{P}g,\bar{P}g) \right].
    \end{equation*}
    Using that $\bar{P}$ is a contraction in $L^2(\cX,\bmu)$ concludes.
    \end{proof}

\begin{proof}[Proof of Theorem \ref{thm:persistent_metropolis_lipschitz}]
    Combining the results of Lemma \ref{lem:defect_norms}, Lemma \ref{lem:rejection_variance} and Lemma \ref{lem:velocity_variance} yields the bounds
    \begin{equation*}
        \norm{D_{\rms,\rmu} g}^2 \leq \norm{D_{+,\rmu} g}^2 \lesssim L \sqrt{\sigma^2 d} \, \cE_{\bar{P}}(g,g)
    \end{equation*}
    and
    \begin{equation*}
        \norm{D_{\rms,\rmv} g}_{\bmu}^2 \lesssim e^{2 \norm{\bfU}_{\infty}} \kappa_{RW}^2 \left[ \norm{(I-\bar{P}^2)g}_{\bmu \otimes \nu}^2 + 2 L^2 \sigma^2 d \, \cE_{\bar{P}}(g,g) \right] + L^2 \sigma^2 d \, \cE_{\bar{P}}(g,g).
    \end{equation*}
    For isotropic gaussian increments $\bar{P}$ is a p.s.d. operator so we have the inequality $I-\bar{P} \preceq I - \bar{P}^2$. Then using the Poincar\'{e} inequality we bound $\cE_{\bar{P}}(g,g) \leq \bgamma^{-1} \norm{(I-\bar{P}^2) g}_{\bmu}^2$ and obtain 
    \begin{equation*}
        \norm{D_{\rms,\rmu} g}^2 \leq \norm{D_{+,\rmu} g}^2 \lesssim L \sqrt{\sigma^2 d} \bgamma^{-1} \norm{(I-\bar{P}^2) g}_{\bmu}^2
    \end{equation*}
    and
    \begin{equation*}
        \norm{D_{\rms,\rmv} g}_{\bmu}^2 \lesssim e^{2 \norm{\bfU}_{\infty}} (1+\kappa_{RW}^2) (1+ L^2 \sigma^2 d \, \bgamma^{-1}) \norm{(I-\bar{P}^2) g}_{\bmu}^2.
    \end{equation*}
    Together with the trivial bound $\kappa_{+,\rmv}^2 \leq \bgamma^{-1}$ this establishes the assumption of Theorem \ref{thm:FPI_anisotropic} with 
    \begin{align*}
        \kappa_{\rms,\rmu}^2 \leq \kappa_{+,\rmu}^2& \lesssim L \sqrt{\sigma^2 d} \bgamma^{-1}, \\
        \kappa_{+,\rmv}^2 &\leq \bgamma^{-1}, \\
        \kappa_{\rms,\rmv}^2 &\lesssim e^{2 \norm{\bfU}_{\infty}} (1+\kappa_{RW}^2) (1+ L^2 \sigma^2 d \bgamma^{-1}) .
    \end{align*} 
    Thus the proposition gives
    \begin{align*}
        \cC_{\mathrm{FPI}} \lesssim \left( 1 + \frac{1}{\bgamma T^2} \right) \left[ (1 + L \sqrt{\sigma^2 d} \bgamma^{-1}) (\tp_{\rmu} + \tp_{\rmu}^{-1}) + e^{2 \norm{\bfU}_{\infty}} (1+\kappa_{RW}^2) (1+ L^2 \sigma^2 d \bgamma^{-1})  \tp_{\rmv}^{-1} + \bgamma^{-1} \tp_{\rmv} \right].
    \end{align*}
\end{proof}

%% file: persistent_MH_convex.tex
\section{Persistent Metropolis with a convex, smooth potential (proof of Theorem \ref{thm:persistent_metropolis_convex})}\label{sec:proof_persistent_convex}

In this section we prove Theorem \ref{thm:persistent_metropolis_convex}. Again the proof is entirely devoted to bounding the defect operators $\norm{D_+ g}_{\bmu}^2, \norm{D_{\rms} g}_{\bmu}^2$. We summarize our bounds in the following lemma, from which the theorem follows.

\begin{lemma}\label{lem:Ds_MH_convex}
    Suppose $\nu = \cN(0, \sigma^2 I)$. There exists a universal constant $c > 0$ such that if $\varsigma^2 = L \sigma^2 d < c$, then for all $f \in L^2(\cX, \bmu)$:
    \begin{equation*}
        \norm{D_{\rms,\rmv} f}^2 \lesssim d \norm{(I-\bar{P}) f}^2 + \varsigma^2 \cE_{\bar{P}}(f,f)
    \end{equation*}
    and
    \begin{equation*}
        \norm{D_{\rms,\rmu}f}^2 \leq \norm{D_{+,\rmu}f}^2 \lesssim \sqrt{d} \,  \norm{(I-\bar{P}) f} \cE_{\bar{P}}(f,f)^{1/2}+ \varsigma \, \cE_{\bar{P}}(f,f) .
    \end{equation*}
\end{lemma}

The proof is divided into the next sections. We first show how it leads to Theorem \ref{thm:persistent_metropolis_convex}.

\begin{proof}[Proof of Theorem \ref{thm:persistent_metropolis_convex}]
    For $\nu = \cN(0,\sigma^2 I)$ the operator $\bar{P}$ is p.s.d., so we can bound $I-\bar{P} \preceq I-\bar{P}^2$ and then use the Poincar\'{e} inequality to obtain
    \begin{equation*}
        \cE_{\bar{P}}(g,g) \leq \bgamma^{-1} \norm{(I-\bar{P}^2)g}^2.
    \end{equation*}
    Plug this inequality in Lemma \ref{lem:Ds_MH_convex}: this yields
    \begin{align*}
        \norm{D_{\rms,\rmv} g}^2 &\lesssim \left(d + \varsigma^2 \bgamma^{-1} \right) \norm{(I-\bar{P}^2)g}^2, \\
        \norm{D_{\rms,\rmu}g}^2 \leq \norm{D_{+,\rmu}g}^2 &\lesssim \left(\sqrt{d \bgamma^{-1}} + \varsigma \bgamma^{-1} \right) \norm{(I-\bar{P}^2)g}^2.
    \end{align*}
    This establishes the bounds required to apply Theorem \ref{thm:FPI_anisotropic}. Using the notations of the theorem, we have established:
    \begin{align*}
        \kappa_{\rms,\rmv}^2 &\leq  d + \varsigma^2 \bgamma^{-1} \\
        \kappa_{+,\rmu}^2, \kappa_{\rms,\rmu}^2 &\leq \sqrt{d \bgamma^{-1}} + \varsigma \bgamma^{-1}.
    \end{align*}
    For the remaining $\kappa_{+,\rmv}$ we use the trivial bound of Remark \ref{rk:trivial_bound}, namely
    \begin{equation*}
        \kappa_{+,\rmv}^2 \leq \bgamma^{-1}.
    \end{equation*}
    Thus Theorem \ref{thm:FPI_anisotropic} yields:
    \begin{align*}
        \cC_{\mathrm{FPI}} &\lesssim \left(1+\frac{1}{\bgamma T^2}\right) \left[ \left(\sqrt{d \bgamma^{-1}} + \varsigma \bgamma^{-1} \right) \left(\tp_{\rmu}^{-1} + \tp_{\rmu} \right) + \left(d + \varsigma^2 \bgamma^{-1}\right)\tp_{\rmv} ^{-1} + \bgamma^{-1} \tp_{\rmv} + (\min(\tp_{\rmu}, \tp_{\rmv})^{-1})\right] \\
        &\lesssim \left(1+\frac{1}{\bgamma T^2}\right) \left[ \left(\sqrt{d \bgamma^{-1}} + \varsigma \bgamma^{-1} \right) \left(\tp_{\rmu}^{-1} + \tp_{\rmu} \right) + \left(d + \varsigma^2 \bgamma^{-1}\right)\tp_{\rmv} ^{-1} + \bgamma^{-1} \tp_{\rmv} \right]. \\
    \end{align*}
\end{proof}

\subsection{Control of the symmetric defects via curvature and Bochner identities}

The proof of Lemma \ref{lem:Ds_MH_convex} will occupy the three next sections. In this section, we establish the main parts of the arguments, which will be proved in detail in the sequel. 

Let $\cL := \bar{P} - I$ be the generator of the reversible Markov chain on $\cX$ and given $v \in \cV$, let $\cL_v$ be the operator given by:
    \begin{equation*}
        \cL_v f(x) := \alpha(x,v) \nabla_v f(x)
    \end{equation*}
for all $f \in L^2(\cX, \bmu)$ and $x \in \cX$. We will be mostly interested in the symmetric operator
\begin{equation*}
    \cL_{v}^{(sym)} := \frac{\cL_v + \cL_{-v}}{2}.
\end{equation*}
By symmetry of $\nu$ we have
\begin{equation*}
    \bE_V \sbra{\cL_V} = \bE_V \sbra{\cL_{V}^{(sym)}} = \cL.
\end{equation*}

As a starting point, we show that the bounds required on $\norm{D_{\rms,\rmu} f}^2, \norm{D_{\rms,\rmv} f}^2$ both reduce to inequality of the form:
\begin{equation}\label{eq:ineq_Lv_L}
    \forall f \in L^2(\cX, \bmu): \quad \bE_V \sbra{\norm{\cL_{V}^{(sym)} f}^2} \leq (1+\kappa^2) \norm{\bE_V \sbra{\cL_{V}^{(sym)}} f}^2.
\end{equation}
Indeed one can notice that
\begin{equation*}
    D_{\rms,\rmv} f = (\cL_{v}^{(sym)} - \cL)f
\end{equation*}
and thus
\begin{align*}
    \norm{D_{\rms,\rmv} f}^2 &= \bE_{X} \sbra{ \bE_V \cond{\left((\cL_{V}^{(sym)} - \cL)f(X)\right)^2}{X}} \\
    &\leq \bE_{X,V} \sbra{\left((\cL_{V}^{(sym)}-\cL)f(X)\right)^2}\\
    &= \bE_V \norm{(\cL_{V}^{(sym)} - \cL)f}^2 \\
    &= \bE_V \norm{\cL_{V}^{(sym)} f}^2 - \norm{\cL f}^2.
\end{align*}
Therefore the inequality $\norm{D_{\rms,\rmv} f}^2 \leq \kappa^2 \norm{(I-\bar{P})f}^2$ is equivalent to \eqref{eq:ineq_Lv_L}. 
The following lemma then shows $\norm{D_{\rms,\rmu} f}^2$ can also be controlled by \eqref{eq:ineq_Lv_L}.


\begin{lemma}\label{lem:U_defect}
    Suppose that $\bfU$ is convex. Then for all $f \in L^2(\cX)$:
    \begin{equation*}
        \norm{D_{+,\rmu} f}^2 \leq 2 \sqrt{2} \cE_{\bar{P}}(f,f)^{1/2} \left(\bE_V \norm{\cL_{V}^{(sym)} f}^2\right)^{1/2}
    \end{equation*}

\end{lemma}

This lemma will be proved at the end of this section. We first state three intermediate results below that form the core of the argument, and show how they imply Lemma \ref{lem:Ds_MH_convex}. 

\medskip
The above left us with the problem of proving \eqref{eq:ineq_Lv_L}. Our strategy is inspired by the application of flow Poincar\'{e} inequalities to Langevin dynamics in \cite[Example 15]{eberleConvergenceNonreversibleMarkov2025}. The first ingredient, given in the following proposition, will be to establish two Bochner-type identities that express the second-order quantities $\norm{\cL f}^2$ and $\bE_V \norm{\cL_V^{(sym)} f}^2$ as a Hessian norm - like term plus a curvature term. 

\begin{proposition}[Bochner identities]\label{prop:bochner_MH}
    Provided the integrals are well-defined, the following holds.
    \begin{itemize}
        \item For all $f \in L^2(\cX, \bmu)$ we have
    \begin{equation*}
        \norm{\cL f}^2 =  H(f) + R(f)
    \end{equation*}
    with
    \begin{align*}
        H(f) &= \frac{1}{4} \int \alpha(x,v) \alpha(x,w) \left[\nabla_v \nabla_w f(x)\right]^2 \, (\nu \otimes \nu) (dv dw) \, \bmu(dx), \\
        R(f) &= \frac{1}{4} \int \alpha(x,v) \left(\alpha(x,w) - \alpha(x+v,w) \right) \nabla_w f(x) \left( 2 \nabla_v f(x) - \nabla_v \nabla_w f(x) \right) \, (\nu \otimes \nu) (dv dw) \, \bmu(dx) \\
        &= \frac{1}{4} \int \alpha(x,v) \left( \alpha(x,w) - \alpha(x+v,w) \right) \left[\nabla_v f(x) + \nabla_w f(x) \right]^2 \, (\nu \otimes \nu) (dv dw) \, \bmu(dx).
    \end{align*}
    \item For all $f \in L^2(\cX, \bmu)$, $v \in \cV$ we have
    \begin{equation*}
        \norm{\cL_v^{(sym)} f}_{\bmu}^2 = H_v(f) + R_v(f)
    \end{equation*}
    with
    \begin{align*}
        &H_v(f) = \frac{1}{4} \int \alpha(x,v) \alpha(x,-v) \abs{\nabla_v \nabla_{-v} f(x)}^2  \, \bmu(dx) , \\
        &R_v(f) = \frac{1}{4} \int \alpha(x,v) \left(\alpha(x,v) - \alpha(x+v,v) + \alpha(x+v,-v) - \alpha(x,-v)\right) \abs{\nabla_v f(x)}^2 \, \bmu(dx).
    \end{align*}
    \end{itemize}
    In the case $\nu = \cN(0, \sigma^2 I)$, a sufficient condition for the integrals to be well-defined is to have $L \sigma^2 < 1$.
\end{proposition}


This proposition is proved in Section \ref{subsec:bochner}. Assumption \eqref{eq:assumption_smooth_convex_potential} will then be used to bound the curvature terms, allowing to compare the second-order quantities $\norm{\cL f}^2$ and $\bE_V \norm{\cL_V^{(sym)} f}^2$ with the Hessian terms (Prop. \ref{prop:Hf_bound}), which are then compared together (Prop. \ref{prop:Hv_to_H}). In the sequel, let
    \begin{equation*}
        H_{\Diag}(f) := \int H_v(f) \nu(dv), \qquad R_{\Diag}(f) := \int R_v(f) \nu(dv)
    \end{equation*} 
with $H_v(f), R_v(f)$ as is Proposition \ref{prop:bochner_MH}.

\begin{proposition}[Curvature bounds]\label{prop:Hf_bound}
    Suppose $\nu = \cN(0, \sigma^2 I)$. Provided $\varsigma^2 = L \sigma^2 d$ is smaller than a certain universal constant, the following holds for all $f \in L^2(\cX ,\bmu)$:
    \begin{itemize}
        \item  $0\leq R_{\Diag}(f) \lesssim \varsigma^2 \, \cE_{\bar{P}(f,f)}$,
        \item $H(f) \lesssim (1+ \varsigma^2) \norm{\cL f}^2 + \frac{\varsigma^2}{d} (1+\varsigma^2) \cE_{\bar{P}}(f,f)$.
    \end{itemize}
\end{proposition}

\begin{proposition}[Hessian comparison]\label{prop:Hv_to_H}
    Suppose $\nu = \cN(0, \sigma^2 I)$. Provided $\varsigma^2 = L \sigma^2 d$ is smaller than a certain universal constant, the following holds for all $f \in L^2(\cX ,\bmu)$:
    \begin{equation*}
       H_{\Diag}(f) \lesssim d H(f).
    \end{equation*}
\end{proposition}

The two previous propositions will be proved in Sections \ref{subsec:curvature_bounds} and \ref{subsec:hessian_bounds} respectively. We now show how to deduce Lemma \ref{lem:Ds_MH_convex}.

\begin{proof}[Proof of Lemma \ref{lem:Ds_MH_convex}]
   Suppose $\varsigma^2$ is small enough that the conclusions of the above propositions hold. 

    We have already seen how Lemma \ref{lem:defect_norms} shows
    \begin{align*}
        \norm{D_{\rms,\rmv} f}^2 &= \bE_V \sbra{\norm{\cL_V^{(sym)} f}^2} - \norm{L f}^2.
    \end{align*}
    Then Propositions \ref{prop:bochner_MH}, \ref{prop:Hf_bound} and \ref{prop:Hv_to_H} give the following sequence of inequalities:
    \begin{align*}
        \bE_V \sbra{\norm{\cL_V^{(sym)} f}^2} &= H_{\Diag}(f) + R_{\Diag}(f) \\
        &\lesssim H_{\Diag}(f) + \varsigma^2 \cE_{\bar{P}}(f,f) \\
        &\lesssim d \, H(f) + \varsigma^2 \cE_{\bar{P}}(f,f) \\
        &\lesssim d \left( (1+ \varsigma^2) \norm{\cL f}^2 + \frac{\varsigma^2}{d} (1+\varsigma^2) \cE_{\bar{P}}(f,f) \right) + \varsigma^2 \cE_{\bar{P}}(f,f) \\
        &\lesssim d (1+ \varsigma^2) \norm{\cL f}^2 + \varsigma^2 (1+\varsigma^2) \cE_{\bar{P}}(f,f).
    \end{align*}
    Using $\varsigma^2 \lesssim 1$ this simplifies to:
    \begin{equation*}
        \bE_V \sbra{\norm{\cL_V^{(sym)} f}^2} \lesssim d \norm{\cL f}^2 + \varsigma^2 \cE_{\bar{P}}(f,f).
    \end{equation*}
    and consequently 
    \begin{equation*}
        \norm{D_{\rms,\rmv} f}^2 \lesssim d \norm{\cL f}^2 + \varsigma^2 \cE_{\bar{P}}(f,f).
    \end{equation*}

    Finally Lemma \ref{lem:U_defect} shows
    \begin{align*}
        \norm{D_{\rms,\rmu} f}^2 \leq \norm{D_{+,\rmu} f}^2 \leq 2 \sqrt{2} \cE_{\bar{P}}(f,f)^{1/2} \left(\bE_V \norm{\cL_V^{(sym)} f}^2\right)^{1/2}
    \end{align*}
    hence using the inequality $(a+b)^{1/2} \leq a^{1/2} + b^{1/2}$ for all $a,b \geq 0$, we deduce
    \begin{equation*}
        \norm{D_{\rms,\rmu} f}^2 \leq \norm{D_{+,\rmu} f}^2 \lesssim \sqrt{d} \norm{\cL f} \cE_{\bar{P}}(f,f)^{1/2} + \varsigma \, \cE_{\bar{P}}(f,f).
    \end{equation*}
\end{proof}

\begin{proof}[Proof of Lemma \ref{lem:U_defect}]
    By Lemma {\ref{lem:defect_norms}}, $\norm{D_{+,\rmu}f}^2 \leq V_R(f)$ where
      \begin{align*}
        V_R(f) &= \bE_{X,V} \sbra{\alpha(X,V) (1-\alpha(X,V)) \abs{\nabla_V f(X)}^2} \\
        &= \int \left[\rho(x) \wedge \rho(x+v) \right] (1-\alpha(x,v)) \abs{\nabla_v f(x)}^2 \, \nu(dv) \, dx \\
        &= \int \left[\rho(x) \wedge \rho(x+v) \right]^{-1} (1-\alpha(x,v)) j_v(x)^2 \, \nu(dv) \, dx
    \end{align*}
    where we write $j_v(x) := \left[\rho(x) \wedge \rho(x+v) \right] \nabla_v f(x)$.
    Note that
    \begin{equation*}
        (\rho(x) \wedge \rho(x+v))^{-1} (1-\alpha(x,v)) = \left[\frac{1}{\rho(x+v)} - \frac{1}{\rho(x)}\right]_+,
    \end{equation*}
    so
    \begin{equation*}
        V_R(f) = \int \left[\frac{1}{\rho(x+v)} - \frac{1}{\rho(x)}\right]_+ j_v(x)^2 \, \nu(dv) \, dx.
    \end{equation*}
    With the change variable $(x',v') = (x+v,-v)$, using the symmetry of $\nu$ we deduce
    \begin{equation*}
        V_R(f) = \int \left[\frac{1}{\rho(x)} - \frac{1}{\rho(x+v)}\right]_+ \abs{j_{-v}(x+v)}^2 \, \nu(dv) \, dx.
    \end{equation*}
    However $j_{-v}(x+v) = -j_v(x)$ hence taking the average of the two right hand sides above we obtain
    \begin{equation*}
        V_R(f) \leq \frac{1}{2} \int \abs{\frac{1}{\rho(x+v)} - \frac{1}{\rho(x)}} j_v(x)^2 \, \nu(dv) \, dx.
    \end{equation*}
    Let
    \begin{equation*}
        \sigma_v(x) := \left\{ \begin{array}{l l}
            1 & \text{if $\bmu(x+v) \leq \bmu(x)$} \\
            -1 & \text{if $\bmu(x+v) > \bmu(x)$}
        \end{array} \right.
    \end{equation*}
    We can then replace the absolute value by using $\sigma_v$ and make a change of variable to perform an integration by parts:
    \begin{align*}
        V_R(f) &\leq \frac{1}{2} \int \left(\frac{1}{\rho(x+v)} - \frac{1}{\rho(x)} \right) \sigma_v(x) j_v(x)^2 \, \nu(dv) \, dx \\
        &= \frac{1}{2} \int \frac{1}{\rho(x)} \left(\sigma_v(x-v) j_v(x-v)^2 - \sigma_v(x) j_v(x)^2 \right) \, \nu(dv) \, dx.
    \end{align*}
    By the convexity of $\bfU$, we have that $\sigma_v(x-v) \leq \sigma_v(x)$ hence
    \begin{align*}
        V_R(f) &\leq \frac{1}{2} \int \frac{\sigma_v(x)}{\rho(x)} \left(j_v(x-v)^2 - j_v(x)^2 \right) \, \nu(dv) \, dx \\
        &=  \frac{1}{2} \int \frac{\sigma_v(x)}{\rho(x)} \left(j_v(x-v) - j_v(x) \right) \left(j_v(x-v) + j_v(x) \right) \, \nu(dv) \, dx \\
        &\leq \frac{1}{2} \left( \int \frac{\left(j_v(x-v) - j_v(x) \right)^2 }{\rho(x)} \, \nu(dv) \, dx \right)^{1/2} \left(\int \frac{\left(j_v(x-v) + j_v(x) \right)^2}{\rho(x)}  \, \nu(dv) \, dx \right)^{1/2}
    \end{align*}
    Now one can check that
    \begin{align*}
        \rho(x)^{-1}(j_v(x-v) - j_v(x)) &= \rho(x)^{-1} \left[\rho(x) \wedge \rho(x-v) \right] \nabla_v f(x-v) - \left[\rho(x) \wedge \rho(x+v) \right] \nabla_v f(x) \\
        &= \alpha(x,-v) \nabla_v f(x-v) - \alpha(x,v) \nabla_v f(x) \\
        &= - \left( \alpha(x,-v) \nabla_{-v} f(x) + \alpha(x,v) \nabla_v f(x)\right) \\
        &= - 2 \cL_V^{(sym)} f(x).
    \end{align*}
    Therefore the first integral is exactly $4\bE_V \norm{\cL_V^{(sym)} f}^2$, while for the second integral we can simply bound
    \begin{equation*}
        \left(j_v(x-v) + j_v(x) \right)^2 \leq 2 j_v(x-v)^2 + 2 j_v(x)^2
    \end{equation*}
    to arrive at $8 \cE_{\bar{P}}(f,f)$, proving the result.
\end{proof}

\subsection{Proofs of Bochner identities via Gamma calculus}\label{subsec:bochner}

The proof of Proposition \ref{prop:bochner_MH} will be based on Gamma calculus. See \cite{bakryAnalysisGeometryMarkov2014} for a reference.
Define the carr\'{e}-du-champ operators
\begin{equation}
    \begin{split}
        \Gamma_v(f,g) &:= \frac{1}{2} \left(\cL_v(fg) - (\cL_v f) g - f (\cL_v g) \right) \\
        {\Gamma_{v}^{(sym)}} &:= \frac{1}{2}(\Gamma_v + \Gamma_{-v}), \\ 
        \Gamma(f,g) &:= \frac{1}{2} \left(\cL (fg) - (\cL f) g - f (\cL g) \right).
    \end{split}
\end{equation}
By linearity of expectation and the symmetry of $\nu$,
\begin{equation*}
    \Gamma = \bE_V \sbra{\Gamma_V}= \bE_V \sbra{\Gamma_{V}^{(sym)}}.
\end{equation*}
It is an easy and well known fact that for a self-adjoint Markov operator integrating the carr\'{e} du champ operator with respect to the invariant measure gives the Dirichlet form. Thus 
\begin{align}\label{eq:int_carre_du_champ}
    \int \Gamma_{v}^{(sym)}(f,g)(x) \, \bmu(dx) = \bracket{- \cL_v^{(sym)} f, g}, \qquad \int \Gamma(f,g)(x) \, \bmu(dx) = \cE_{\bar{P}}(f,g).
\end{align}

The iterated carr\'{e}-du-champ operator is then obtained by formally replacing the product in the definition by $\Gamma$.
Thus define
\begin{equation*}
    \Gamma_{2}^{(v,w)}(f,g) = \frac{1}{2} \left(\cL_v(\Gamma_w(f,g)) - \Gamma_w(\cL_v f, g) - \Gamma_w(f ,\cL_v g) \right).
\end{equation*}
The iterated carr\'{e}-du-champ operator $\Gamma_2$ of $\cL$ can thus be obtained as:
\begin{equation*}
    \Gamma_2 = \bE_{V,W} \sbra{\Gamma_{2}^{(V,W)}}
\end{equation*}
where $V,W$ are independent. Again as a consequence of self-adjointness and \eqref{eq:int_carre_du_champ}
\begin{equation}\label{eq:int_Gamma}
    \norm{Lf}_{\bmu}^2 = \int \Gamma_2(f,f)(x) \, \bmu(dx).
\end{equation}

On the other hand, observing that the carr\'{e}-du-champ operator is linear as a function of the generator, $\Gamma_{2}^{(v,w)}$ is bilinear in $(\cL_v, \cL_w)$. Thus we deduce that the iterated carr\'{e}-du-champ operator of $\cL_v^{(sym)}$ is
\begin{equation}\label{eq:Gamma2_sym}
    \Gamma^{(v, sym)}_{2} = \frac{1}{4} \left(\Gamma_2^{(v,v)} + \Gamma_2^{(v,-v)} + \Gamma_2^{(-v,v)} + \Gamma_2^{(-v,-v)}\right).
\end{equation}
Thus all carr\'{e}-du-champ operators are obtained from $\Gamma_v$ and $\Gamma_2^{(v,w)}$. 
Integrating over $x$ gives:
\begin{equation}\label{eq:int_Gammav}
    \norm{\cL_v^{(sym)} f}^2 = \int \Gamma^{(v, sym)}_{2}(f,f) \, \bmu(dx).
\end{equation}
In the sequel we write $\alpha_v(x) := \alpha(x,v)$.



\begin{lemma}\label{lem:gamma_MH}
    For all $f \in L^2(\cX, \bmu)$, $x \in \cX$ we have
    \begin{equation*}
        \Gamma_v f(x) = \frac{1}{2} \alpha(x,v) \left[ \nabla_v f(x) \right]^2.
    \end{equation*}
    and for all $v,w \in \cV$
    \begin{align*}
        4 \Gamma_2^{(v,w)}(f,f) &= \alpha(x,v) \alpha(x,w) \left[ \nabla_v \nabla_w f(x) \right]^2 + \alpha(x,v) \nabla_v \alpha_w(x) \left[ \nabla_w f(x+v)\right]^2 \\
        &\quad - 2 \alpha(x,w) \nabla_w \alpha_v(x) \nabla_w f(x) \nabla_v f(x+w).
    \end{align*}
\end{lemma}

\begin{proof}
    From 
    \begin{equation*}
        \nabla_v \left(f^2\right)(x) = f(x+v)^2 - f(x)^2 = \nabla_v f(x) \left(f(x+v) + f(x)\right)
    \end{equation*}
    we get
    \begin{align*}
        \Gamma_v(f,f) &= \frac{1}{2} \cL_v(f^2)(x) - f(x) (\cL_v f)(x) \\
        &= \frac{1}{2} \alpha(x,v) \nabla_v f(x) \left(f(x+v) + f(x) \right) - \alpha(x,v) f(x) \nabla_v f(x) \\
        &= \frac{1}{2} \alpha(x,v) \left[\nabla_v f(x)\right]^2.
    \end{align*}
    Polarization gives the general formula for $\Gamma_v(f,g)$.

    Similarly for $\Gamma_2^{(v,w)}$ we compute:
    \begin{align*}
        \cL_v(\Gamma_w(f)) &= \frac{1}{2} \alpha(x,v) \left(\alpha(x+v,w) \left[\nabla_w f(x+v) \right]^2 - \alpha(x,w) \left[\nabla_w f(x)\right]^2 \right) \\
        &= \frac{1}{2} \alpha(x,v) \left( (\alpha(x,w) + \nabla_v \alpha(x,w)) \left[\nabla_w f(x) + \nabla_v \nabla_w f(x) \right]^2 - \alpha(x,w) \left[\nabla_w f(x)\right]^2 \right) \\
        &= \frac{1}{2} \alpha(x,v) \left( \alpha(x,w) \left( 2 \nabla_w f(x) \nabla_v \nabla_w f(x) + \left[ \nabla_v \nabla_w f(x) \right]^2 \right) + \nabla_v \alpha(x,w) \left[ \nabla_w f(x+v) \right]^2 \right) \\
        &= \frac{1}{2} \alpha(x,v) \alpha(x,w) \left[ \nabla_v \nabla_w f(x) \right]^2 +\alpha(x,w) \nabla_w f(x) \cL_v (\nabla_w f)(x) + \frac{1}{2} (\cL_v \alpha_w)(x) \left[ \nabla_w f(x+v)\right]^2.
    \end{align*}
    On the other hand by the above
    \begin{align*}
        \Gamma_w(f, \cL_v f) &= \frac{1}{2} \alpha(x,w) \nabla_w f(x) \nabla_w (\cL_v f(x)) \\
        &=\frac{1}{2} \alpha(x,w) \nabla_w f(x) \left( \alpha(x+w,v) \nabla_v f(x+w) - \alpha(x,v) \nabla_v f(x) \right)
    \end{align*}
    Thus
    \begin{align*}
        \Gamma_2^{(v,w)}(f,f) &= \frac{1}{2} \cL_v(\Gamma_w(f)) - \Gamma_w(f, \cL_v f) \\
        &= \frac{1}{4} \alpha(x,v) \alpha(x,w) \left[ \nabla_v \nabla_w f(x) \right]^2 + \frac{1}{4} (\cL_v \alpha_w)(x) \left[ \nabla_w f(x+v)\right]^2 \\
        &\qquad + \frac{1}{2}\alpha(x,w) \nabla_w f(x) \left( \cL_v (\nabla_w f)(x) - \nabla_w (\cL_v f)(x) \right)
    \end{align*}
    Now
    \begin{align*}
        \left(\cL_v \nabla_w - \nabla_w \cL_v\right) f (x) &= \alpha(x,v) \nabla_v \nabla_w f(x) - \left[\alpha(x+w,v) \nabla_v f(x+w) - \alpha(x,v) \nabla_v f(x) \right] \\
        &= \alpha(x,v) \left[\nabla_v f(x+w) - \nabla_v f(x) \right] - \alpha(x+w,v) \nabla_v f(x+w) + \alpha(x,v) \nabla_v f(x)  \\
        &= \left(\alpha(x,v) - \alpha(x+w,v) \right) \nabla_v f(x+w) \\
        &= - \nabla_w \alpha_v(x) \nabla_v f(x+w)
    \end{align*}

\end{proof}

\begin{proof}[Proof of Proposition \ref{prop:bochner_MH}]
    We first establish the formulas assuming integral manipulations are valid, and will justify integrability for the gaussian case at the end of the proof. 

    For the formula for $\norm{\cL f}^2$, apply \eqref{eq:int_Gamma}. Because the expectations we want to compute are symmetric w.r.t. $v,w$, we can exchange the roles of $v,w$ in the expression provided by Lemma \ref{lem:gamma_MH} when we integrate. Specifically, interchange $v,w$ in the third term to obtain:
    \begin{align*}
    \norm{\cL f}^2 = H(f) + \frac{1}{4} \int \alpha(x,v) \nabla_v \alpha_w(x) \left( \left[ \nabla_w f(x+v)\right]^2 - 2 \nabla_v f(x) \nabla_w f(x+v) \right) \, (\nu \otimes \nu) (dv dw) \, \bmu(dx).
\end{align*}
    

Use the change of variable $(x,v) \mapsto (x+v,-v)$ in the remainder term. As $\rho(x) \alpha(x,v) = \rho(x+v) \alpha(x+v,-v)$ and $\nabla_{-v}f(x+v) = - \nabla_v f(x)$, the remainder becomes
\begin{equation}\label{eq:int_Gamma_proof_no_square}
    - \frac{1}{4} \int \alpha(x,v) \nabla_v \alpha_w(x) \left( \left[ \nabla_w f(x)\right]^2 + 2 \nabla_v f(x) \nabla_w f(x) \right) \, (\nu \otimes \nu) (dv dw) \, \bmu(dx). 
\end{equation}
The same change of variable shows 
\begin{equation*}
    \int \alpha(x,v) \nabla_v \alpha_w(x) \nabla_w f(x) \nabla_w f(x+v) \, (\nu \otimes \nu) (dv dw) \, \bmu(dx) = 0,
\end{equation*}
the integrand flipping sign under the change of variable.
Noticing that  
\begin{equation*}
    \nabla_w f(x) \nabla_w f(x+v) = \left[\nabla_w f(x)\right]^2 + \nabla_w f(x) \nabla_v \nabla_w f(x)
\end{equation*}
we can thus replace $\left[ \nabla_w f(x)\right]^2$ above by $- \nabla_w f(x) \nabla_v \nabla_w f(x)$, which gives exactly the first expression of $R(f)$ given in the proposition. The second expression can be obtained by completing the square in \eqref{eq:int_Gamma_proof_no_square} and observing that 
\begin{equation*}
    \int \alpha(x,v) \nabla_v \alpha_w(x) \left[\nabla_v f(x)\right]^2 \, (\nu \otimes \nu) (dv dw) \, \bmu(dx) = 0
\end{equation*}
as a result of the integrand being antisymmetric under the change of variable $(x,v) \mapsto (x+v,-v)$.



To prove the expression for $\norm{\cL_v^{(sym)}f}^2$, use \eqref{eq:Gamma2_sym}. Taking $v=w$ in Lemma \ref{lem:gamma_MH} and completing the square yields: 
\begin{align*}
    4 \Gamma_2^{(v,v)}(f,f)(x) &= \alpha(x,v)^2 \left[ \nabla_v \nabla_v f(x) \right]^2 + \alpha(x,v) \nabla_v \alpha_v(x) \left[ \nabla_v f(x+v) - \nabla_v f(x) \right]^2 \\
        &\quad - \alpha(x,v) \left( \alpha(x+v,v) - \alpha(x,v) \right) \left[\nabla_v f(x)^2\right].
\end{align*}
Note that $\nabla_v f(x+v) - \nabla_v f(x) =  \nabla_v \nabla_{v} f(x)$ so the two first terms sum to $\alpha(x,v) \alpha(x+v,v) \left[\nabla_v \nabla_v f(x) \right]^2$. As $\nabla_v \nabla_v f(x)= - \nabla_v \nabla_{-v} f(x+v)$, the change of variable $x \mapsto x+v$ and detailed balance equation $\rho(x) \alpha(x,v) = \rho(x+v) \alpha(x+v,-v)$ thus give when integrating over $x$: 
\begin{equation}\label{eq:alpha_squared_change_of_variable}
    \int \alpha(x,v) \alpha(x+v,v) \left[\nabla_v \nabla_v f(x)\right]^2 \, \bmu(dx) = \int \alpha(x,v) \alpha(x,-v) \left[\nabla_v \nabla_{-v} f(x)\right]^2 \, \bmu(dx)
\end{equation}
and
\begin{align*}
    4 \int \Gamma_2^{(v,v)}(f,f)(x) \, \bmu(dx) &= \int \alpha(x,v) \alpha(x,-v) \left[ \nabla_v \nabla_{-v} f(x) \right]^2 \, \bmu(dx) \\
    &\qquad + \int \alpha(x,v) \left( \alpha(x,v) - \alpha(x+v,v) \right) \left[\nabla_v f(x)^2\right] \, \bmu(dx).
\end{align*}
Then take $w=-v$ in the lemma: 
\begin{align*}
    4 \, \Gamma_2^{(v,-v)}(f,f)(x) &= \alpha(x,v) \alpha(x,-v) \left[ \nabla_v \nabla_{-v} f(x) \right]^2 + \alpha(x,v) \nabla_v \alpha_{-v}(x) \left[ \nabla_{-v} f(x+v) \right]^2 \\
        &\quad - 2 \alpha(x,-v) \nabla_{-v} \alpha_v(x) \nabla_{-v} f(x) \nabla_{v} f(x-v).
\end{align*}
Again we can replace $\nabla_{-v} f(x+v) = - \nabla_v f(x)$ in the second term, and perform a change of variable $x \mapsto x+v$ for the third term, to arrive at:
\begin{align*}
    4 \int \Gamma_2^{(v,-v)}(f,f)(x) \, \bmu(dx) &= \int \alpha(x,v) \alpha(x,-v) \left[ \nabla_v \nabla_{-v} f(x) \right]^2 \, \bmu(dx) \\
    &\qquad + \int \alpha(x,v) \left(\alpha(x+v,-v) - \alpha(x,-v) \right)  \left[ \nabla_{v} f(x) \right]^2 \, \bmu(dx) \\
    &\qquad + 2 \int \alpha(x,v) \left( \alpha(x,v) - \alpha(x+v,v) \right) \left[\nabla_v f(x)\right]^2 \, \bmu(dx).
\end{align*}
In total we thus have 
\begin{align*}
    4 & \int \left(\Gamma_2^{(v,v)}(f,f)(x) + \Gamma_2^{(v,-v)}(f,f)(x)\right) \, \bmu(dx) = 8 H_v(f) \\
    &\qquad + 3 \int \alpha(x,v) \left( \alpha(x,v) - \alpha(x+v,v) \right) \left[\nabla_v f(x)^2\right] \, \bmu(dx) \\
    &\qquad + \int \alpha(x,v) \left( \alpha(x+v,-v) - \alpha(x,-v) \right) \left[\nabla_v f(x)^2\right] \, \bmu(dx).
\end{align*}
The term $H_v(f)$ is symmetric in $v$, while writing $I_2(v), I_3(v)$ for the two remaining integrals, detailed balance equation shows that the change of variable $x \mapsto x+v$ transforms these into $I_3(-v)$ and $I_2(-v)$. Thus adding the pairs $(-v,v)$ and $(-v,-v)$, we can recombine the terms together to arrive at the claimed expression for $R_v(f)$. 

Finally we justify the integrability in the case $\nu = \cN(0, \sigma^2 I)$. Expanding the finite differences and applying Cauchy-Schwarz inequality, it suffices to justify the integrability of the product of two acceptance probabilities $\alpha(x,v) \alpha(x,w), \alpha(x,v) \alpha(x+v,w)$ or $\alpha(x,w) \alpha(x+w,v)$ with a term $f(x)^2$, $f(x+v)^2$, $f(x+w)^2$ or $f(x+v+w)^2$. The change of variable $x \mapsto x+v$ (or $x \mapsto x+w$) and detailed balance equation reduce the second and third probabilities product to the first. Since acceptance probabilities are bounded by $1$ integrating $f(x)^2$ is straightforward. The detailed balance equation then shows
\begin{equation*}
    \int \alpha(x,v) \alpha(x,w) f(x+v)^2 \, \bmu(dx) \leq \norm{f}_{\bmu}^2.
\end{equation*}
By symmetry this also proves the integrability the $f(x+w)^2$ terms, leaving us with justifying the integrability of the $f(x+v+w)^2$ terms. By the $L$-smoothness, we can bound
\begin{equation*}
    \alpha(x,w) \leq e^{L \norm{v} \norm{w}} \alpha(x+v, w).
\end{equation*}
Then detailed balance equation gives
\begin{align*}
    \int \alpha(x,v) \alpha(x,w) f(x+v+w)^2 \, \bmu(dx) &\leq e^{L \norm{v} \norm{w}} \int \alpha(x,v) \alpha(x+v,w) f(x+v+w)^2  \, \bmu(dx) \\
    &= e^{L \norm{v} \norm{w}} \int \alpha(x,-v) \alpha(x,w) f(x+w)^2  \, \bmu(dx) \\
    &\leq e^{L \norm{v} \norm{w}} \norm{f}_{\bmu}^2.
\end{align*}
Finally bounding $\norm{v} \norm{w} \leq \frac{1}{2}(\norm{v}^2 + \norm{w}^2)$ the exponential term is integrable w.r.t. $\nu \otimes \nu$ if $L \sigma^2 < 1$.
\end{proof}

\subsection{Curvature bounds}\label{subsec:curvature_bounds}

We now bound the curvature terms to prove Proposition \ref{prop:Hf_bound}. We now suppose that $\nu = \cN(0, \sigma^2 I)$. We recall we write $\grad f$ for the gradient of a function $f$. If $f$ is multivariate, we write $\grad_v f$ to specify the differentiation variable. This is to be distinguished from the finite difference $\nabla_v f$. 

\bigskip 

We start by collecting a few elementary facts arising from convexity and smoothness (Assumption \eqref{eq:assumption_smooth_convex_potential}) which will be used throughout the proofs. 

First it is a well known fact that Assumption \eqref{eq:assumption_smooth_convex_potential} implies that $\grad \bfU$ is $L$-Lipschitz:
\begin{equation}\label{eq:grad_U_lipschitz}
    \norm{\grad \bfU(x) - \grad \bfU(y)}\leq L \norm{x-y}.
\end{equation}
See for instance \cite[Thm. 2.1.5]{nesterovLecturesConvexOptimization2018}. This implies in turn that $\nabla_v \bfU(x)$ is $L \norm{v}$ - Lipschitz. In particular we deduce the inequality
\begin{equation}\label{eq:ineq_nabla2_U}
    \forall x \in \cX, \forall v,w \in \cV: \qquad \abs{\nabla_v \nabla_w \bfU(x)} \leq L \norm{v} \norm{w}.
\end{equation}

Secondly, observe that
    \begin{align*}
        \frac{\nabla_v \alpha(x,w)}{\alpha(x,w)} = e^{-[\nabla_w \bfU(x+v)]_+ + [\nabla_w \bfU(x)]_+} - 1
    \end{align*}
so that by the mean value inequality
    \begin{equation}\label{eq:ineq_nabla_alpha}
        \frac{\abs{\nabla_v \alpha(x,w)}}{\alpha(x,w)} \leq \abs{\nabla_v \nabla_w \bfU(x)} e^{\abs{\nabla_v \nabla_w \bfU(x)}}.
    \end{equation}

We can use the Lemma \ref{lem:gaussian_tail} to bound $R_{\Diag}(f)$, proving one part of Proposition \ref{prop:Hf_bound}. Integrating over $v$ the result of Proposition \ref{prop:bochner_MH} yields 
\begin{align*}
    R_{\Diag}(f) = \frac{1}{4} \int \alpha(x,v) \left(\alpha(x,v) - \alpha(x+v,v) + \alpha(x+v,-v) - \alpha(x,-v)\right) \abs{\nabla_v f(x)}^2 \nu(dv) \bmu(dx). 
\end{align*}
The change of variable $(x,v) \mapsto (x+v,-v)$ and detailed balance equation give the more compact expression
\begin{equation}
    R_{\Diag}(f) = \frac{1}{2} \int \alpha(x,v) \left(\alpha(x,v) - \alpha(x+v,v)\right) \abs{\nabla_v f(x)}^2 \nu(dv) \bmu(dx). 
\end{equation}
Now by convexity of $\bfU$, $\alpha(x,v) - \alpha(x+v,v) \geq 0$ for all $x \in \cX, v \in \cV$, showing $R_{\Diag}(f) \geq 0$. On the other hand, combining \eqref{eq:ineq_nabla_alpha} and \eqref{eq:ineq_nabla2_U} shows
\begin{equation*}
     R_{\Diag}(f) \leq \frac{L}{2} \int \alpha(x,v) \norm{v}^2 e^{L \norm{v}^2} \left[\nabla_v f(x)\right]^2 \, \nu(dv) \bmu(dx)
\end{equation*}
hence we can use Lemma \ref{lem:gaussian_tail} and Lemma \ref{lem:doubling_condition} to obtain that, provided $L \sigma^2 d$ is smaller than a certain universal constant,
\begin{equation}
    R_{\Diag}(f) \lesssim L \sigma^2 d \int \alpha(x,v) \left[\nabla_v f(x)\right]^2 \, \nu(dv) \bmu(dx).
\end{equation}
Thus we obtained 
\begin{equation}\label{eq:bound_Rdiag}
    0 \leq R_{\Diag}(f) \lesssim  L \sigma^2 d \, \cE_{\bar{P}}(f,f).
\end{equation}

We could apply the same argument to obtain a similar bound on $R(f)$:
\begin{equation}\label{eq:curvature_bound_naive}
    \abs{R(f)} \lesssim L \sigma^2 d \, \cE_{\bar{P}}(f,f).
\end{equation}
However this is sub-optimal for isotropic velocities, eventually resulting in a bound on $\cC_{\mathrm{FPI}}$ in Corollary \ref{cor:poincare_MH} of order $K d^{3/2} / \varsigma$, which is off by a factor $\sqrt{d}$. Therefore the rest of this section is devoted to improve the naive estimate \eqref{eq:curvature_bound_naive}. By allowing the right hand side to also depend on $H(f)$ with a factor that can be made arbitrarily small, we will be able to drop a factor $d$ on the Dirichlet form. 

\bigskip

 Let 
\begin{equation}\label{eq:def_RUf}
    R_{\bfU}(f) := \frac{1}{4} \int \alpha(x,v) \alpha(x,w) \nabla_v \nabla_w \bfU(x) \nabla_v f(x) \nabla_w f(x) \, (\nu \otimes \nu) (dv dw) \, \bmu(dx)
\end{equation}
and 
\begin{equation}\label{eq:def_Jf}
    J(f) := \int \alpha(x,v) \alpha(x,w) \abs{\nabla_v \nabla_w \bfU(x)}^2 e^{4 \abs{\nabla_v \nabla_w \bfU(x)}} \left[ \nabla_w f(x) \right]^2 \, (\nu \otimes \nu) (dv dw) \, \bmu(dx).
\end{equation}

\begin{lemma}\label{lem:R_RU_diff}
    For all $f \in L^2(\cX, \bmu)$ we have: 
    \begin{equation*}
        \abs{R(f) - R_{\bfU}(f)} \leq J(f) + \sqrt{H(f) J(f)}.
    \end{equation*}
\end{lemma}

\begin{proof}
    From Proposition \ref{prop:bochner_MH}, split $R(f) = R_1(f) + R_2(f)$ with
    \begin{equation}
    \begin{gathered}
        R_1(f) := \frac{1}{2} \int \alpha(x,v) \left( \alpha(x,w) - \alpha(x+v,w) \right) \nabla_v f(x) \nabla_w f(x) \, (\nu \otimes \nu) (dv dw) \, \bmu(dx). \\
        R_2(f) := - \frac{1}{4} \int \alpha(x,v) \left( \alpha(x,w) - \alpha(x+v,w) \right) \nabla_w f(x) \nabla_v \nabla_w f(x) \, (\nu \otimes \nu) (dv dw) \, \bmu(dx).
    \end{gathered}
\end{equation}
    We first bound $R_2(f)$. 
    Plugging the inequality \eqref{eq:ineq_nabla_alpha} in $R_2(f)$ yields
    \begin{equation}\label{eq:Rf_double_difference}
        \abs{R_2(f)} \leq \frac{1}{4} \int \alpha(x,v) \alpha(x,w) \abs{\nabla_v \nabla_w \bfU(x)} e^{\abs{\nabla_v \nabla_w \bfU(x)}} \abs{\nabla_w f(x) \nabla_v \nabla_w f(x)} \, (\nu \otimes \nu) (dv dw) \, \bmu(dx)
    \end{equation}
    which we can bound by Cauchy-Schwarz inequality to obtain:
    \begin{align}
        \abs{R_2(f)} &\leq \frac{1}{4} \left( \int \alpha(x,v) \alpha(x,w) \left[ \nabla_v \nabla_w f(x) \right]^2 \, (\nu \otimes \nu) (dv dw) \, \bmu(dx)\right)^{1/2} \nonumber \\
        &\qquad \times \left( \int \alpha(x,v) \alpha(x,w) \abs{\nabla_v \nabla_w \bfU(x)}^2 e^{2 \abs{\nabla_v \nabla_w \bfU(x)}} \left[ \nabla_w f(x) \right]^2 \, (\nu \otimes \nu) (dv dw) \, \bmu(dx) \right)^{1/2} \nonumber \\
        &\leq \frac{1}{2} \sqrt{H(f) J(f)} \label{eq:R2_bound}
    \end{align}

    For $R_1(f)$, start by applying the change of variable $(x,w) \mapsto (x+w,-w)$. This yields:
    \begin{align*}
        R_1(f) = - \frac{1}{2} \int \rho(x+w) \alpha(x+w,v) \left( \alpha(x+w,-w) - \alpha(x+v+w,-w) \right) \nabla_v f(x+w) \nabla_w f(x) \, (\nu \otimes \nu) (dv dw) \, dx. 
    \end{align*}
    where we have used $\nabla_{-w} f(x+w) = - \nabla_w f(x)$. Now the detailed balance equation gives 
    \begin{equation*}
        \rho(x+w) \alpha(x+w,-w) = \rho(x) \alpha(x,w)
    \end{equation*}
    and 
    \begin{equation*}
        \frac{\rho(x+w)}{\rho(x)} \alpha(x+v+w,-w) = \frac{\rho(x+w) \rho(x+v)}{\rho(x) \rho(x+v+w)} \alpha(x+v,w) = e^{\nabla_v \nabla_w \bfU(x)} \alpha(x+v,w) .
    \end{equation*}
    Thus 
    \begin{align*}
        R_1(f) = \frac{1}{2} \int \alpha(x+w,v) \left( e^{\nabla_v \nabla_w \bfU(x)} \alpha(x+v,w) - \alpha(x,w) \right) \nabla_v f(x+w) \nabla_w f(x) \, (\nu \otimes \nu) (dv dw) \, \bmu(dx). 
    \end{align*}
    Expanding $\nabla_v f(x+w) = \nabla_v f(x) + \nabla_v \nabla_w f(x)$, we can express $R_1(f) = R_1'(f) + R_2'(f)$ where
    \begin{equation*}
    \begin{gathered}
        R_1'(f) := \frac{1}{2} \int \alpha(x+w,v) \left( e^{\nabla_v \nabla_w \bfU(x)} \alpha(x+v,w) - \alpha(x,w) \right) \nabla_v f(x) \nabla_w f(x) \, (\nu \otimes \nu) (dv dw) \, \bmu(dx), \\
        R_2'(f) := \frac{1}{2} \int \alpha(x+w,v) \left( e^{\nabla_v \nabla_w \bfU(x)} \alpha(x+v,w) - \alpha(x,w) \right) \nabla_v \nabla_w f(x) \nabla_w f(x) \, (\nu \otimes \nu) (dv dw) \, \bmu(dx).
    \end{gathered}
\end{equation*}
    One can check that
    \begin{equation*}
        \alpha(x+w,v) \abs{e^{\nabla_v \nabla_w \bfU(x)} \alpha(x+v,w) - \alpha(x,w) } \leq \alpha(x,v) \alpha(x,w) \left(e^{\abs{\nabla_v \nabla_w \bfU(x)}} - 1 \right).
    \end{equation*}
    which gives the bound
    \begin{align*}
        \abs{R_2'(f)} \leq \frac{1}{2} \int \alpha(x,v) \alpha(x,w) \left(e^{\abs{\nabla_v \nabla_w \bfU(x)}} - 1 \right) \abs{\nabla_v \nabla_w f(x) \nabla_w f(x)} \, (\nu \otimes \nu) (dv dw) \, \bmu(dx).
    \end{align*}
    This is bounded by twice the right hand side of \eqref{eq:Rf_double_difference}, so that by the above 
    \begin{equation}\label{eq:ineq_R2'}
        \abs{R_2'(f)} \leq \sqrt{H(f) J(f)}.
    \end{equation}
    The remaining term $R_1'(f)$ is used to re-express $R_1$ as an average, up to a $R_2'(f)$ error, namely: 
    \begin{equation}\label{eq:average_R1}
        R_1(f) = \frac{R_1(f) + R_1'(f)}{2} + \frac{R_2'(f)}{2}.
    \end{equation}
    By what precedes $R_1(f) + R_1'(f)$ has the form
    \begin{equation*}
        R_1(f) + R_1'(f) = \frac{1}{2} \int \beta(x,v,w) \nabla_v f(x) \nabla_w f(x) \, (\nu \otimes \nu) (dv dw) \, \bmu(dx)
    \end{equation*}
    where 
    \begin{align*}
        \beta(x,v,w) & = \alpha(x,v) \left( \alpha(x,w) - \alpha(x+v,w) \right)  + \alpha(x+w,v) \left(e^{\nabla_v \nabla_w \bfU(x)} \alpha(x+v,w) - \alpha(x,w) \right) \\
        & = \left(\alpha(x,v) - \alpha(x+w,v) \right) \left( \alpha(x,w) - \alpha(x+v,w) \right) \\
        &\qquad  + \alpha(x+v,w) \alpha(x+w,v) \left(e^{\nabla_v \nabla_w \bfU(x)} - 1\right) \\
        &= \nabla_w \alpha_v(x) \nabla_v \alpha_w(x) + \left( \alpha(x+v,w) \alpha(x+w,v) - \alpha(x,v) \alpha(x,w) \right) \left(e^{\nabla_v \nabla_w \bfU(x)} - 1\right) \\
        &\qquad + \alpha(x,v) \alpha(x,w) \left(e^{\nabla_v \nabla_w \bfU(x)} - 1\right)
    \end{align*}
    Thus we can write 
    \begin{equation*}
        \beta(x,v,w) = \alpha(x,v) \alpha(x,w) \nabla_v \nabla_w \bfU(x) + \beta_1(x,v,w) + \beta_2(x,v,w) + \beta_3(x,v,w)
    \end{equation*}
    where 
    \begin{align*}
        \beta_1(x,v,w) &= \nabla_w \alpha_v(x) \nabla_v \alpha_w(x) \\
        \beta_2(x,v,w) &= \left( \alpha(x+v,w) \alpha(x+w,v) - \alpha(x,v) \alpha(x,w) \right) \left(e^{\nabla_v \nabla_w \bfU(x)} - 1\right) \\
        \beta_3(x,v,w) &= \alpha(x,v) \alpha(x,w)\left(e^{\nabla_v \nabla_w \bfU(x)} - 1 - \nabla_v \nabla_w \bfU(x) \right). 
    \end{align*}
    Integrating, the first term gives $R_{\bfU}(f)$, so it suffices to bound the integrals with coefficients $\beta_1, \beta_2, \beta_3$. We can bound these three terms as:
    \begin{align*}
        \abs{\beta_1(x,v,w)} &\leq \alpha(x,v) \alpha(x,w) \abs{\nabla_v \nabla_w \bfU(x)} ^2 e^{2 \abs{\nabla_v \nabla_w \bfU(x)}}, \\
        \abs{\beta_2(x,v,w)} &\leq 2 \alpha(x,v) \alpha(x,w) \abs{\nabla_v \nabla_w \bfU(x)} ^2 e^{3 \abs{\nabla_v \nabla_w \bfU(x)}}, \\
        \abs{\beta_3(x,v,w)} &\leq \frac{1}{2} \alpha(x,v) \alpha(x,w) \abs{\nabla_v \nabla_w \bfU(x)} ^2 e^{ \abs{\nabla_v \nabla_w \bfU(x)}}. \\
    \end{align*}
    using \eqref{eq:ineq_nabla_alpha} and the mean value inequality. Then using $\abs{ab} \leq \frac{a^2 + b^2}{2}$ we can bound
    \begin{align*}
        &\abs{\int \left(\beta_1(x,v,w) + \beta_2(x,v,w) + \beta_3(x,v,w) \right) \nabla_v f(x) \nabla_w f(x) \, (\nu \otimes \nu) (dv dw) \, \bmu(dx)} \\
        &\qquad \leq 2 \int \alpha(x,v) \alpha(x,w) \abs{\nabla_v \nabla_w \bfU(x)} ^2 e^{3 \abs{\nabla_v \nabla_w \bfU(x)}} \left( \left[\nabla_v f(x)\right]^2 + \left[\nabla_w f(x)\right]^2 \right) \, (\nu \otimes \nu) (dv dw) \, \bmu(dx) \\
        &\leq 4 J(f).
    \end{align*}
    Combining \eqref{eq:ineq_R2'}, \eqref{eq:average_R1} we get in total 
    \begin{equation*}
        \abs{R_1(f) - R_{\bfU}(f)} \leq \frac{1}{2}\sqrt{H(f) J(f)} + J(f)
    \end{equation*}
    and with \eqref{eq:R2_bound}
    \begin{equation*}
        \abs{R(f) - R_{\bfU}(f)} \leq \sqrt{H(f) J(f)} + J(f).
    \end{equation*}
\end{proof}

The following lemma will be used to bound $R_{\bfU}(f)$ \eqref{eq:def_RUf}.

\begin{lemma}\label{lem:RU_bound}
    For all $g \in L^2(\cV, \nu)$ 
    \begin{equation*}
        \abs{\bE_{V,W} \sbra{\nabla_V \nabla_W \bfU(x) g(V) g(W)}} \leq 2 L \sigma^2 \Var_V \sbra{g} + 2 L \sigma^2 d \, \bE_V \sbra{g}^2.
    \end{equation*}
\end{lemma}

\begin{proof}
    The proof relies on multiple applications of the Gaussian Poincar\'{e} inequality (see e.g. \cite{boucheronConcentrationInequalities2013}[Thm. 3.20]). In its usual form, it states that for all continuously differentiable function $f$ on $\cV$, 
    \begin{equation*}
        \Var \sbra{f(V)} \leq \sigma^2 \bE \sbra{\norm{\grad f (V)}^2 }.
    \end{equation*}
    Classically, the Poincar\'{e} inequality can be extended to Lipschitz functions so that if $f$ is $L$-Lipschitz then
    \begin{equation}\label{eq:poincare_lipschitz}
        \Var \sbra{f(V)} \leq L^2 \sigma^2.
    \end{equation}

    Consider now $g \in L^2(\cV, \nu)$ and write 
    \begin{equation*}
        \phi_g(v) := \bE_W \cond{\nabla_V \nabla_W \bfU(x) g(W) }{V=v}.
    \end{equation*}
    Then the quantity we want to bound is exactly $\bE \sbra{g(V) \phi_g(V)}$.

    Suppose to start with that $\bE_V \sbra{g(V)} = 0$. As $g$ has zero mean, Cauchy-Schwarz and the Gaussian inequality Poincar\'{e} inequality give
    \begin{align}
        \abs{\bE \sbra{g(V) \phi_g(V)}} &\leq \bE \sbra{g(V)^2}^{1/2} \Var \sbra{\phi_g(V)}^{1/2} \nonumber \\
        &\leq \sigma \bE \sbra{\norm{\grad \phi_g(V)}^2}^{1/2} \norm{g}. \label{eq:gaussian_poincare_proof_ineq}
    \end{align}
    As $g \in L^2(\cV, \nu)$ and $\bfU$ is $L$-smooth, we can differentiate under the integral sign, so that
    \begin{equation*}
        \grad \phi_g(v) = \bE_W \sbra{ g(W) \grad_v \left(\nabla_v \nabla_W \bfU(x) \right)}
    \end{equation*}
    Expanding 
    \begin{equation*}
        \nabla_v \nabla_w \bfU(x) = \bfU(x+v+w) - \bfU(x+v) - \bfU(x+w) + \bfU(x)
    \end{equation*}
    we see that 
    \begin{equation*}
        \grad_v \left[\nabla_v \nabla_w \bfU(x)\right] = \grad \bfU(x+v+w) - \grad \bfU(x+v).
    \end{equation*}
    Since $\bE \sbra{g(W)} = 0$ we deduce 
    \begin{equation*}
        \grad \phi_g(v) = \bE_W \sbra{\grad \bfU(x+v+W) g(W)}.
    \end{equation*}
    We then bound this term using the same arguments. For any unit vector $e$, by Cauchy-Schwarz inequality
    \begin{align*}
        \abs{\bracket{\grad \phi_g(v), e}} &= \abs{\bE_W \sbra{\bracket{\grad \bfU(x+v+W), e} g(W)}} \\
        &\leq \bE_W \sbra{g(W)^2}^{1/2} \Var_W \sbra{\bracket{\grad \bfU(x+v+W), e}}^{1/2}.
    \end{align*}
    Since $\grad \bfU$ is L-Lipschitz \eqref{eq:grad_U_lipschitz} the function $w \mapsto \bracket{\grad \bfU(x+v+w), e}$ is also $L$-Lipschitz, therefore we can apply the Gaussian Poincar\'{e} inequality of \eqref{eq:poincare_lipschitz} to get 
    \begin{equation*}
         \Var_W \sbra{\bracket{\grad \bfU(x+v+W), e}} \leq L^2 \sigma^2.
    \end{equation*}
    Since this holds for all unit vector $e$, we deduce that
    \begin{equation*}
        \norm{\grad \phi_g(v)}^2 \leq L^2 \sigma^2 \norm{g}_{L^2(\nu)}^2
    \end{equation*}
    for all $v \in \cV$ and thus by \eqref{eq:gaussian_poincare_proof_ineq}
    \begin{equation*}
        \abs{\bE \sbra{g(V) \phi_g(V)}} \leq L \sigma^2 \norm{g}_{L^2(\nu)}^2.
    \end{equation*}
    This settles the case for centered $g$. For a general $g$, expand 
    \begin{align*}
        \bE \sbra{\nabla_V \nabla_W \bfU(x) g(V) g(W)} &= \bE \sbra{\nabla_V \nabla_W \bfU(x) (g(V) - \bE \sbra{g}) (g(W) - \bE \sbra{g})} \\
        &\qquad + 2 \bE \sbra{g} \bE \sbra{\nabla_V \nabla_W \bfU(x) (g(V) - \bE \sbra{g})} + \bE \sbra{g}^2 \bE \sbra{\nabla_V \nabla_W \bfU(x)}.
    \end{align*}
    This first term is bounded by $L \sigma^2 \Var \sbra{g}$ by the above. The cross term can be bounded by Cauchy-Schwarz inequality as 
    \begin{equation*}
        \abs{\bE \sbra{\nabla_V \nabla_W \bfU(x) (g(V) - \bE \sbra{g})}} \leq \Var \sbra{g}^{1/2} \Var_V \sbra{\bE_W \cond{\nabla_V \nabla_W \bfU(x)}{V}}^{1/2}.
    \end{equation*}
    We can again use the Gaussian Poincar\'{e} inequality to bound 
    \begin{equation*}
        \Var_V \sbra{\bE_W \cond{\nabla_V \nabla_W \bfU(x)}{V}} \leq \sigma^2 \bE_V \sbra{\norm{\grad_v \bE_W \sbra{\nabla_v \nabla_W \bfU(x)}}^2}.
    \end{equation*}
    The function involved in the right hand side is $\phi_{\II}$, where $\II$ stands for the constant function equal to $1$. Only for the last step above have we used that $g$ was centered hence from what precedes
    \begin{align*}
        \norm{\grad_v \bE_W \sbra{\nabla_v \nabla_W \bfU(x)}}^2 &= \norm{\bE_W \sbra{\grad \bfU(x+v+W) - \grad \bfU(x+v)}}^2 \\
        &\leq \bE_W \sbra{\norm{\grad \bfU(x+v+W) - \grad \bfU(x+v)}^2} \\
        &\leq L^2 \, \bE_W \sbra{\norm{W}^2} \\
        &= L^2 \sigma^2 d
    \end{align*}
    where for the second inequality we have used \eqref{eq:grad_U_lipschitz}. Thus in total cross-terms are bounded as:
    \begin{equation*}
        2 L \sigma^2 \sqrt{d} \, \abs{\bE \sbra{g}} \Var \sbra{g}^{1/2} \leq L \sigma^2 \left( d \, \bE \sbra{g}^2 + \Var \sbra{g} \right).
    \end{equation*}
    Finally for the last term, \eqref{eq:grad_U_lipschitz} implies 
    \begin{align*}
        \abs{\bE \sbra{\nabla_V \nabla_W \bfU(x)}} \leq L \, \bE \sbra{\norm{V} \norm{W}} \leq L \, \bE \sbra{\norm{V}^2}^{1/2} \bE \sbra{\norm{W}^2}^{1/2} = L \sigma^2 d.
    \end{align*}
    Combining all three terms give:
    \begin{align*}
        \abs{\bE \sbra{\nabla_V \nabla_W \bfU(x) g(V) g(W)}} &\leq L \sigma^2 \Var \sbra{g} + L \sigma^2 \left( d \bE \sbra{g}^2 + \Var{g} \right) + L \sigma^2 d \bE \sbra{g}^2 \\
        &= 2 L \sigma^2 \Var \sbra{g} + 2 L \sigma^2 d \, \bE \sbra{g}^2.
    \end{align*}
\end{proof}

We can apply the previous lemma to bound $R_{\bfU}(f)$ \eqref{eq:def_RUf}. For fixed $x \in \cX$, consider the function $g_x$ given by $g_x(v) := \alpha(x,v) \nabla_v f(x)$. Then we exactly have
\begin{equation*}
    R_{\bfU}(f) = \frac{1}{4} \int \bE_{V,W} \sbra{\nabla_V \nabla_W \bfU(x) g_x(V) g_x(W)} \, \bmu(dx).
\end{equation*}
On the other hand
\begin{equation*}
    \bE_V \sbra{g_x(V)} = \cL f(x), \qquad \Var_V \sbra{g_x(V)} \leq \bE_V \sbra{g_x(V)^2} \leq 2 \Gamma(f,f)
\end{equation*}
thus Lemma \ref{lem:RU_bound} yields the bound:
\begin{equation}\label{eq:RU_bound}
    \abs{R_{\bfU}(f)} \leq  L \sigma^2 \, \cE_{\bar{P}}(f,f) + \frac{1}{2} L \sigma^2 d \, \norm{\cL f}^2.
\end{equation}

All we have to do now is bounding $J(f)$. This will be done thanks to Lemma \ref{lem:gaussian_tail} as well as the following.

\begin{lemma}\label{lem:heat_kernel_bound}
    Let $\phi: \bR^d \rightarrow \bR$ be a continuously differentiable, $L$-Lipschitz function. Then for all $h \in L^2(d x)$:
    \begin{equation*}
        \abs{\int \abs{\phi(x) - \phi(x+v)}^2 e^{5 \abs{\phi(x) - \phi(x+v)}} h(x) h(x+v) \, \nu(dv) \, dx } \leq \frac{8}{e} \sigma^2 L^2 e^{25 L^2 \sigma^2} \norm{h}_{L^2(dx)}^2.
    \end{equation*}
\end{lemma}

\begin{proof}
    The result is trivial for $L =0$, so suppose $L > 0$. First use the inequality $t^2 \leq \frac{4}{e^2} e^t$ to bound:
    \begin{align*}
        \abs{\phi(x) - \phi(x+v)}^2 e^{5 \abs{\phi(x) - \phi(x+v)}} &\leq \frac{4 \sigma^2 L^2}{e^2} \, e^{(5 + 1 / (\sigma L))\abs{\phi(x) - \phi(x+v)}} \\
        &\leq \frac{4 \sigma^2 L^2}{e^2} \left( e^{(5 + 1 / (\sigma L)) (\phi(x) - \phi(x+v))} + e^{- (5 + 1 / \sigma L) (\phi(x) - \phi(x+v))}\right).
    \end{align*}
    Let $H_t$ denote the heat semi-group, and given $s \in \bR, t \geq 0$, consider the linear operator 
    \begin{equation*}
        T_{s,t}: h \mapsto e^{s \phi} H_t \left(e^{-s \phi} h \right)
    \end{equation*}
    defined for all smooth $h$ with compact support in $\bR^d$. For such functions we have by construction
    \begin{equation*}
        \int e^{s (\phi(x) - \phi(x+v))} \abs{h(x) h(x+v)} \, \nu(dv) \, dx = \int \abs{h(x)} T_{s,t}(\abs{h})(x) \, dx
    \end{equation*}
    for $t = \sigma^2 / 2$. Thus what precedes and Cauchy-Schwarz inequality imply 
    \begin{equation}
        \begin{split}
        \abs{\int \abs{\phi(x) - \phi(x+v)}^2 e^{5 \abs{\phi(x) - \phi(x+v)}} h(x) h(x+v) \, \nu(dv) \, dx } \\ 
        \leq \frac{4 \sigma^2 L^2}{e^2} \left( \norm{T_{s,t}h}_{L^2(dx)} + \norm{T_{-s,t}h}_{L^2(dx)} \right) \norm{h}_{L^2(dx)}.
        \end{split}
    \end{equation}
    Thus it suffices to bound $\norm{T_{s,t}h}_{L^2(dx)} \leq e^{s^2 L^2 t} \norm{h}_{L^2(dx)}^2$ for all $s \in \bR$, $t \geq 0$, and all compactly supported smooth function $h$. If this holds, then the operators $T_{s,t}$ extend uniquely to bounded operators on $L^2(dx)$ by density and we get the previous bound for any $h \in L^2(dx)$. The choice of $t = \sigma^2 /2$ and $s = 5 + 1/(L \sigma)$ gives the stated bound:
    \begin{equation*}
        s^2 L^2 t = \frac{(5 L \sigma + 1)^2}{2} \leq 25 L^2 \sigma^2 + 1.
    \end{equation*}
    
    Thus let $h$ be smooth and compactly supported and let $u(t) := H_t \left(e^{-s \phi} h \right)$. Then $\partial_t u = \Delta u$, where $\Delta$ denotes the usual Laplacian, so by integrating by parts 
    \begin{align*}
        \frac{d}{dt} \norm{e^{s \phi} u(t)}_{L^2(dx)}^2 &= 2 \int e^{2 s \phi} u(t) \Delta u(t) \, dx \\
        &= - 2 \int \grad \left[ e^{2 s \phi} u(t) \right] \cdot \grad u(t) \, dx.
    \end{align*}
    Now compute 
    \begin{align*}
        \grad \left[ e^{2 s \phi} u(t) \right] \cdot \grad u(t) &= 2 s e^{2 s \phi} u(t) \grad \phi \cdot \grad u(t) + e^{2 s \phi} \norm{\grad u(t)}^2 \\
        &= \norm{e^{s \phi} \grad u(t) + s e^{s \phi} \grad \phi \, u(t) }^2 - s^2 e^{2 s \phi} \norm{\grad \phi}^2 u(t)^2 \\
        &=\norm{\grad \left[e^{s \phi} u(t) \right]}^2 - s^2 e^{2 s \phi}\norm{\grad \phi}^2 u(t)^2 .
    \end{align*}
    Therefore
    \begin{align*}
        \frac{d}{dt} \norm{e^{s \phi} u(t)}_{L^2(dx)}^2 &= -2 \int \norm{\grad \left[e^{s \phi} u(t)\right]}^2 \, dx + 2 s^2 \int \norm{\grad \phi}^2 e^{2s \phi} u(t)^2 \, dx \\
        &\leq 2 s^2 L^2 \norm{e^{s \phi} u(t)}_{L^2(dx)}^2
    \end{align*}
    using that $\phi$ is $L$-Lipschitz. Thus Gronwall's lemma gives 
    \begin{equation*}
        \norm{T_{s,t}h}_{L^2(dx)}^2 = \norm{e^{s \phi} u(t)}_{L^2(dx)}^2 \leq e^{2 s^2 L^2 t} \norm{h}_{L^2(dx)}^2.
    \end{equation*}
\end{proof}

\begin{lemma}\label{lem:Jf_bound}
    Recall the definition of $J(f)$ \eqref{eq:def_Jf}. For all $f \in L^2(\cX, \bmu)$ 
    \begin{equation*}
        J(f) \lesssim (L \sigma^2 d)^2 H(f) + L \sigma^2 (L\sigma^2 d) \, \cE_{\bar{P}}(f,f)
    \end{equation*}
    provided $L \sigma^2 d$ is smaller than a certain universal constant.
\end{lemma}

\begin{proof}
    The identity $\nabla_w f(x+v) = \nabla_w f(x) + \nabla_v \nabla_w f(x)$ shows 
    \begin{equation*}
        \left[\nabla_w f(x)\right]^2 + \left[\nabla_w f(x+v)\right]^2 = 2 \nabla_w f(x) \nabla_w  f(x+v) + \left[\nabla_v \nabla_w f(x) \right]^2
    \end{equation*}
    and thus 
    \begin{equation*}
        \left[\nabla_w f(x) \right]^2 \leq 2 \abs{\nabla_w f(x) \nabla_w f(x+v)} + \left[\nabla_v \nabla_w f(x)\right]^2.
    \end{equation*}
    Plug this bound into $J(f)$ \eqref{eq:def_Jf} to obtain 
    \begin{equation*}
        J(f) \leq 2 \left(J_1(f) + J_2(f) \right)
    \end{equation*}
    where 
    \begin{equation*}
        \begin{gathered}
            J_1(f) = \int \alpha(x,v) \alpha(x,w) \abs{\nabla_v \nabla_w \bfU(x)}^2 e^{4 \abs{\nabla_v \nabla_w \bfU(x)}} \abs{\nabla_w f(x) \nabla_w f(x+v)} \, (\nu \otimes \nu) (dv dw) \, \bmu(dx). \\
            J_2(f) = \int \alpha(x,v) \alpha(x,w) \abs{\nabla_v \nabla_w \bfU(x)}^2 e^{4 \abs{\nabla_v \nabla_w \bfU(x)}} \left[\nabla_v \nabla_w f(x)\right]^2 \, (\nu \otimes \nu) (dv dw) \, \bmu(dx).
        \end{gathered}
    \end{equation*}

    To bound $J_1$, the goal is to apply Lemma \ref{lem:heat_kernel_bound}. Using $\alpha(x,v) \leq 1$, detailed balance equation and \eqref{eq:ineq_nabla_alpha}, we can bound 
    \begin{align*}
        \sqrt{\rho(x)} \alpha(x,v) &\leq \sqrt{\rho(x)  \alpha(x,v)} \\
        &= \sqrt{\rho(x+v) \alpha(x+v,-v)} \\
        &\leq \sqrt{\rho(x+v)}.
    \end{align*}
    and 
    \begin{equation*}
        \alpha(x,w) \leq \alpha(x+v,w) e^{\abs{\nabla_v \nabla_w \bfU(x)}}.
    \end{equation*}
    Plugging this $J_1(f)$, we obtain
    \begin{multline*}
        J_1(f) \leq \int \sqrt{\rho(x) \alpha(x,w) \rho(x+v) \alpha(x+v,w)} \abs{\nabla_v \nabla_w \bfU(x)}^2 \\
        \times e^{5 \abs{\nabla_v \nabla_w \bfU(x)}} \abs{\nabla_w f(x) \nabla_w f(x+v)} \, (\nu \otimes \nu) (dv dw) \, dx.
    \end{multline*}
    which has the right form to apply Lemma \ref{lem:heat_kernel_bound}. Namely we apply the lemma for fixed $w$ with $\phi(x) = \nabla_w \bfU(x)$ and $h(x) = \sqrt{\rho(x) \alpha(x,w)} \abs{\nabla_w f(x)}$. As $\grad \bfU(x)$ is $L$-Lipschitz by \eqref{eq:grad_U_lipschitz}, $\nabla_w \bfU$ is $L \norm{w}$ - Lipschitz, therefore the lemma gives:
    \begin{equation*}
        J_1(f) \lesssim L^2 \sigma^2 \int \norm{w}^2 e^{25 L^2 \sigma^2 \norm{w}^2} \alpha(x,w) \left[\nabla_w f(x)\right]^2 \, \nu(dw) \, \bmu(dx).
    \end{equation*}
    We are now in position to apply Lemma \ref{lem:gaussian_tail} and Lemma \ref{lem:doubling_condition}, which imply
    \begin{equation*}
        J_1(f) \lesssim L^2 \sigma^4 d \int \alpha(x,w) \left[\nabla_w f(x)\right]^2 \, \nu(dw) \, \bmu(dx) = 2 L \sigma^2 (L \sigma^2 d) \, \cE_{\bar{P}}(f,f).
    \end{equation*}

    We then bound $J_2$. By \eqref{eq:ineq_nabla2_U},
    \begin{equation*}
        \abs{\nabla_v \nabla_w \bfU(x)} \leq L \norm{v} \norm{w} \leq L \frac{\norm{v}^2 + \norm{w}^2}{2}.
    \end{equation*}
    so that we can bound 
    \begin{equation*}
        J_2(f) \leq L^2 \int \alpha(x,v) \alpha(x,w) \norm{v}^2 \norm{w}^2 e^{2 L \norm{v}^2} e^{2 L \norm{w}^2} \left[\nabla_v \nabla_w f(x)\right]^2 \, (\nu \otimes \nu) (dv dw) \, \bmu(dx)
    \end{equation*}
    We now apply Lemma \ref{lem:gaussian_tail_2variables} and part (ii) of Lemma \ref{lem:doubling_condition}, which yield 
    \begin{align*}
        J_2(f) \lesssim L^2 \sigma^4 d^2 \int \alpha(x,v) \alpha(x,w) \left[\nabla_v \nabla_w f(x)\right]^2 \, (\nu \otimes \nu) (dv dw) \, \bmu(dx) = 4 (L \sigma^2 d)^2 H(f).
    \end{align*}
    
\end{proof}

\begin{proof}[Proof of Proposition \ref{prop:Hf_bound}]
    The inequalities for $R_{\Diag}(f)$ have been established in \eqref{eq:bound_Rdiag}, so we only bound $H(f)$.

    By Lemma \ref{lem:R_RU_diff} and the inequality
    \begin{equation*}
        \abs{xy} \leq \frac{x^2}{4} + y^2
    \end{equation*}
    valid for any $x,y \in \bR$ we have:
    \begin{align*}
        \abs{R(f)} &\leq \abs{R_{\bfU}(f)} + J(f) + \sqrt{H(f) J(f)} \\
        &\leq \abs{R_{\bfU}(f)} + 2 J(f) + \frac{1}{4} H(f).
    \end{align*}
    Thus by Proposition \ref{prop:bochner_MH}:
    \begin{align*}
        H(f) &= \norm{\cL f}^2 - R(f) \\
        &\leq \frac{4}{3} \left( \norm{\cL f}^2 + \abs{R_{\bfU}(f)} + 2 J(f) \right).
    \end{align*} 
    Now bound $R_{\bfU}(f)$ using \eqref{eq:RU_bound} and $J(f)$ with Lemma \ref{lem:Jf_bound} to get:   
    \begin{align*}
        H(f) &\lesssim \norm{\cL f}^2 + L \sigma^2 \, \cE_{\bar{P}}(f,f) + L \sigma^2 d \, \norm{\cL f}^2 + (L \sigma^2 d)^2 H(f) + L \sigma^2 (L\sigma^2 d) \, \cE_{\bar{P}}(f,f) \\
        &\lesssim (1 + L \sigma^2 d) \norm{\cL f}^2 + L \sigma^2 \left(1 + L \sigma^2 d \right) \cE_{\bar{P}}(f,f) +  (L \sigma^2 d)^2 H(f).
    \end{align*}
    Supposing $L \sigma^2 d$ small enough, we can then rearrange the inequality to:
    \begin{equation*}
        H(f) \lesssim (1 + L \sigma^2 d) \norm{\cL f}^2 + L \sigma^2 \left(1 + L \sigma^2 d \right) \cE_{\bar{P}}(f,f).
    \end{equation*}
    Since $\cL = \bar{P} - I$, $\varsigma^2 = L \sigma^2 d$, this proves the result for isotropic velocities.

\end{proof}

\subsection{Comparison of Hessians}\label{subsec:hessian_bounds}

\begin{proof}[Proof of Proposition \ref{prop:Hv_to_H}]
    
    We find it more convenient to work with the following expression for $H_v(f)$:
    \begin{equation*}
        H_v(f) = \frac{1}{4} \int \alpha(x,v) \alpha(x+v,v) \left[ \nabla_v \nabla_v f(x) \right]^2 \, \bmu(dx).
    \end{equation*}
    which is obtained using the change of variable $x \mapsto x+v$ and detailed balance equation.
    
    Let $x \in \cX, v \in \cV$. Let $k := \lceil \norm{v} / \sigma \rceil$ and consider i.i.d. random variables $(Z_i)_{i=1}^k$ in $\cV$ whose distribution will be specified later. Consider the sequence of points $(x_i)_{i=0}^{2k}$ defined by:
    \begin{equation*}
        x_{2i} := x+\frac{2i}{2k} v, \qquad x_{2i+1} = x + \frac{2i+1}{2k} v + Z_{i+1}.
    \end{equation*}
    In particular $x_0 = x$ and $x_{2k} = x+v$. We thus have the telescoping identity:
    \begin{align*}
        \nabla_v \nabla_v f(x) &= \nabla_v f(x+v) - \nabla_v f(x) \\
        &= \sum_{i=1}^{k} \nabla_v f(x_{2i-1}) - \nabla_v f(x_{2i-2}) + \nabla_v f(x_{2i}) - \nabla_v f(x_{2i-1})\\
        &= \sum_{i=1}^{k} \nabla_{x_{2i-1} - x_{2i-2}} \nabla_v f(x_{2i-2}) + \nabla_{x_{2i} - x_{2i-1}} \nabla_v f(x_{2i-1}) \\
        &= \sum_{i=1}^{k} \nabla_{\frac{v}{2k} + Z_i} \nabla_v f(x_{2i-2}) - \nabla_{-\frac{v}{2k} + Z_i} \nabla_v f(x_{2i}).
    \end{align*}
    
    Then by Cauchy-Schwarz inequality
    \begin{equation}\label{eq:diag_diff_CS}
        \abs{\nabla_v \nabla_v f(x)}^2 \leq 2 k \sum_{i=1}^{k} \abs{\nabla_{\frac{v}{2k} + Z_i} \nabla_v f(x_{2i-2})}^2 + \abs{\nabla_{-\frac{v}{2k} + Z_i} \nabla_v f(x_{2i})}^2.
    \end{equation}
    Given $i \in [1,k]$, we then compare the weights. Note that by convexity of $\bfU$, it is straightforward to bound
    \begin{equation*}
        \rho(x) \alpha(x,v) \alpha(x+v,v) \leq \rho(y) \alpha(y,v) \alpha(y,w)
    \end{equation*}
    if $y, y+w$ are contained in the segment $[x,x+v]$. Here we have to take into account a slight offset introduced by the $Z_i$. Consider the first terms of the sum: the points $x_{2i-2}, x_{2i-2} + v / 2k$ are in the segment $[x,x+v]$ so we can easily bound 
    \begin{equation*}
        \rho(x) \alpha(x,v) \alpha(x+v,v) \leq \rho(x_{2i-2}) \alpha(x_{2i-2},v) \alpha(x_{2i-2}, v/2k).
    \end{equation*}
    Now we would like to replace the acceptance probability $\alpha(x_{2i-2}, v/2k)$ by $\alpha(x_{2i-2}, v/2k + Z_i)$ Using the convexity - smoothness assumption \eqref{eq:assumption_smooth_convex_potential} we can express
    \begin{equation*}
        \bfU \left(x_{2i-2} + \frac{v}{2k} + Z_i \right)- \bfU \left(x_{2i-2} + \frac{v}{2k} \right) = \bracket{\grad \bfU \left(x_{2i-2} + \frac{v}{2k} \right), Z_{i}} + \xi_{Z_i}
    \end{equation*}
    where $\xi_{z}$ can be bounded as $\abs{\xi_{z}} \leq \frac{L}{2} \norm{z}^2$ for all $z \in \cV$. The gradient term can be arbitrarily large but is benign if it contributes negatively: namely if $\bracket{\grad \bfU \left(x_{2i-2} + \frac{v}{2k} \right), Z_{i}} \leq 0$, then
    \begin{equation*}
        \nabla_{v/2k + Z_i} \bfU(x_{2i-2}) - \nabla_{v/2k} \bfU(x_{2i-2}) \leq \xi_{Z_i} \leq \frac{L}{2} \norm{Z_i}^2
    \end{equation*}
    and consequently
    \begin{equation*}
        \alpha(x_{2i-2}, v/2k) \leq e^{\frac{L}{2} \norm{Z_i}^2} \alpha(x_{2i-2}, v/2k + Z_i),
    \end{equation*}    
    as $\alpha(x,v) = e^{-\left[\nabla_v \bfU(x)\right]_+}$. All in all we thus obtained:
    \begin{equation*}
        \rho(x) \alpha(x,v) \alpha(x+v,v) \leq e^{\frac{L}{2} \norm{Z_i}^2} \rho(x_{2i-2}) \alpha(x_{2i-2},v) \alpha(x_{2i-2}, v/2k+Z_i)
    \end{equation*}
    provided $\bracket{\grad \bfU \left(x_{2i-2} + \frac{v}{2k} \right), Z_{i}} \leq 0$.
    The same argument can be used to bound the other terms of the sum:
    \begin{equation*}
        \rho(x) \alpha(x,v) \alpha(x+v,v) \leq e^{\frac{L}{2} \norm{Z_i}^2} \rho(x_{2i}) \alpha(x_{2i},v) \alpha(x_{2i}, -v/2k+Z_i)
    \end{equation*} 
    provided $\bracket{\grad \bfU \left(x_{2i} - \frac{v}{2k} \right), Z_{i}} \leq 0$. Note that this applied for arbitrary $Z_i$. In particular if for a given $i$ we had $\bracket{\grad \bfU \left(x_{2i-2} + \frac{v}{2k} \right), Z_{i}} > 0$ then we could apply the above bound with $-Z_i$ instead. Thus let 
    \begin{equation*}
        \tZ_i := \left\{ \begin{array}{l l}
            Z_i & \text{if $\bracket{\grad \bfU(x_{2i-2}+v/2k), Z_i} \leq 0$} \\
            -Z_i & \text{otherwise}
        \end{array}\right.
    \end{equation*}
    Note that the $Z_i$ affect the definition of the $x_i$ however, so we also need to consider the sequence $(\tx_i)_{i=1}^{2k}$ obtained from the definition of the $x_i$ with $\tZ_i$ replacing $Z_i$. What precedes then shows that a.s.
    \begin{align*}
        &\rho(x) \alpha(x,v) \alpha(x+v, v) \abs{\nabla_v \nabla_v f(x)}^2 \\
        &\qquad \leq 2 k \sum_{i=1}^{k} e^{\frac{L}{2} \tZ_i^2} \left( \rho(\tx_{2i-2}) \alpha(\tx_{2i-2},v) \alpha(\tx_{2i-2}, v/2k+\tZ_i) \abs{\nabla_{\frac{v}{2k} + \tZ_i} \nabla_v f(\tx_{2i-2})}^2 \right. \\
        & \qquad \left.  + \rho(\tx_{2i})\alpha(\tx_{2i},v) \alpha(\tx_{2i}, -v/2k+\tZ_i) \abs{\nabla_{-\frac{v}{2k} + \tZ_i} \nabla_v f(\tx_{2i})}^2 \right). 
    \end{align*}
    Now use the following: since $Z_i$ has symmetric distribution, then for all non negative function $F$
    \begin{equation*}
        \bE \sbra{F(\tZ_i)} = \bE \sbra{\II_{\bracket{\grad \bfU(x_{2i-2}+v/2k), Z_i} \leq 0} F(Z_i)} + \bE \sbra{F(-Z_i) \II_{\bracket{\grad \bfU(x_{2i-2}+v/2k), Z_i} > 0}} \leq 2 \bE \sbra{F(Z)}.
    \end{equation*}
    Thus if we take the expectation in the above bound, we can replace $\tZ_i$ by the original variable $Z_i$ only paying a factor $2$. Thus we have obtained
    \begin{equation}\label{eq:Hdiag_bound_expec}
            \rho(x) \alpha(x,v) \alpha(x+v, v) \abs{\nabla_v \nabla_v f(x)}^2 \leq 4k \sum_{i=1}^{k} \bE_{Z_i} \sbra{e^{\frac{L}{2} \norm{Z_i}^2} \left(j(x_{2i-2}, v, v/2k + Z_i) + j(x_{2i}, v, -v/2k + Z_i)\right)}
    \end{equation}
    where we write
    \begin{equation*}
        j(x,v,w) := \rho(x) \alpha(x,v) \alpha(x,w) \abs{\nabla_v \nabla_w f(x)}^2.
    \end{equation*}

    We now specify the distributions of the $Z_i$. We will take $Z_i \sim \cN(0, \Sigma_v)$ for a certain covariance matrix depending on $v$, making the symmetry requirement automatically satisfied. Let $\phi_{\sigma}, \phi_{\Sigma_v}$ denote the densities of $\cN(0,\sigma^2 I)$ and $\cN(0, \Sigma_v)$. We claim it suffices to prove the following: for all $v,z \in \cV$,
    \begin{equation}\label{eq:diagonal_claim_density_ratio}
        e^{\frac{L}{2} \norm{z}^2} \frac{\phi_{\Sigma_v}(z)}{\phi_{\sigma}(v/2k + z)} \lesssim e^{2 d L \sigma^2}.
    \end{equation}
    Indeed, consider the first summand in the right hand side of \eqref{eq:Hdiag_bound_expec}. As $x_{2i-2}$ does not actually depend on the $Z_j$, we can make the following change of measures: 
    \begin{align*}
        \bE_{Z_i \sim \cN(0,\Sigma_v)} \sbra{e^{\frac{L}{2} \norm{Z_i}^2} j(x_{2i-2}, v, v/2k + Z_i)} &=  \bE_{Z_i \sim \cN(v/2k,\Sigma_v)} \sbra{e^{\frac{L}{2} \norm{Z_i - v / 2k}^2} j(x_{2i-2}, v, Z_i)}\\
        &= \bE_{Z_i \sim \cN(0,\sigma^2 I)} \sbra{e^{\frac{L}{2} \norm{Z_i - v / 2k}^2} j(x_{2i-2}, v, Z_i) \frac{\phi_{\Sigma_v}(Z_i-v/2k)}{\phi_{\sigma}(Z_i)}} \\
        &\lesssim e^{2 d L \sigma^2} \bE_{Z \sim \cN(0,\sigma^2 I)} \sbra{j(x_{2i-2}, v, Z)}
    \end{align*}
    using the claim for the last inequality.
    Now integrate over $x$: as $x_{2i-2} = x + \frac{2i-2}{2k} v$ is only a translation of $x$ and the integral is w.r.t. Lebesgue, we can replace $x_{2i-2}$ by $x$ directly, so that we get
    \begin{equation*}
        \int \bE_{Z \sim \cN(0,\sigma^2 I)} \sbra{j(x_{2i-2}, v, Z)} \, dx = \int j(x,v,z) \nu(dz) \, dx.
    \end{equation*}
    We can proceed similarly for the second summands.
    Combining with \eqref{eq:Hdiag_bound_expec} thus leads to
    \begin{equation*}
        \int \alpha(x,v) \alpha(x+v, v) \abs{\nabla_v \nabla_v f(x)}^2 \bmu(dx) \leq  8 k^2 e^{2 d L \sigma^2} \int j(x,v,z) \nu(dz) \, dx.
    \end{equation*}
    Now recall that $k := \lceil \norm{v} / \sigma \rceil$, so that we can bound $k^2 \leq 2(1+ \frac{\norm{v}^2}{\sigma^2})$. Thus averaging over $v$ in the above inequality yields
    \begin{equation*}
        H_{\Diag}(f) \leq 16 e^{2 d L \sigma^2} \int \left(1+ \frac{\norm{v}^2}{\sigma^2}\right) j(x,v,z) \nu(dz) \nu(dv) \, dx.
    \end{equation*}
    The integral $\int e^{- L \norm{v} \norm{w}} j(x,v,w) \, (dx)$ coincides with the quantity $\psi(v,w)$ of  Lemma \ref{lem:doubling_condition}. Applying the lemma twice shows that $\psi(2v,2w) \leq 16 \psi(v,w)$ for all $v,w \in \cV$. Seeing $(v,w)$ as a $2d$-dimensional vector we can thus apply Lemma \ref{lem:gaussian_tail} to get
    \begin{equation*}
        H_{\Diag}(f) \lesssim d e^{2 d L \sigma^2} \int  j(x,v,z) \nu(dz) \nu(dv) \, dx =  4 d e^{2 d L \sigma^2} H(f).
    \end{equation*}

    So all we have left to prove the claim \eqref{eq:diagonal_claim_density_ratio} holds for a covariance matrix $\Sigma_v$. We show the claim holds with
    \begin{equation*}
        \Sigma_v = \frac{\sigma^2}{2} e e^{\top} + \frac{\sigma^2}{1+4 L \sigma^2}(I - e e^{\top}),
    \end{equation*}
    where $e := v / \norm{v}$. Expressing $z = \eta e + \xi$, with $\xi \perp e$, the density ratio is:
    \begin{align*}
        \frac{\phi_{\Sigma_v}(z)}{\phi_{\sigma}(v/2k + z)} &= \sqrt{2} (1+4L \sigma^2)^{(d-1)/2} \exp \left( - \frac{\eta^2}{\sigma^2} - \frac{(1+4 L \sigma^2)\norm{\xi}^2}{2 \sigma^2} + \frac{(\norm{v}/2k + \eta)^2 + \norm{\xi}^2}{2 \sigma^2}\right) \\
        &= \sqrt{2} (1+4L \sigma^2)^{(d-1)/2} \exp \left( \frac{1}{2 \sigma^2} \left(- \eta^2 + \frac{\norm{v}\eta}{k} + \frac{\norm{v}^2}{4 k^2}\right) - 2 L \norm{\xi}^2 \right)
    \end{align*}
    As $\norm{z}^2 = \eta^2 + \norm{\xi}^2$, multiplying by $e^{L \norm{z}^2 /2}$ gives
    \begin{align*}
        e^{L \norm{z}^2 /2} \frac{\phi_{\Sigma_v}(z)}{\phi_{\sigma}(v/2k + z)} &= \sqrt{2} (1+4L \sigma^2)^{(d-1)/2} \exp \left( \frac{1}{2 \sigma^2} \left(-(1 - L \sigma^2) \eta^2 + \frac{\norm{v}\eta}{k} + \frac{\norm{v}^2}{4 k^2}\right) - \frac{3}{2} L \norm{\xi}^2 \right)
    \end{align*}
    Using the inequality $\frac{\norm{v} \eta}{k} \leq \frac{1}{2}\left( \norm{v}^2 / k^2 + \eta^2 \right)$, the exponent can be bounded above by
    \begin{align*}
       \frac{1}{2 \sigma^2} \left(-\left(\frac{1}{2} - L \sigma^2\right) \eta^2 + \frac{3 \norm{v}^2}{4 k^2}\right) - \frac{3}{2} L \norm{\xi}^2 \leq \frac{3 \norm{v}^2}{8 \sigma^2 k^2}
    \end{align*}
    if $L \sigma^2 \leq 1/2$. However by the definition of $k$, $\frac{\norm{v}}{k \sigma} \leq 1$, leaving us with 
    \begin{align*}
        e^{L \norm{z}^2 /2} \frac{\phi_{\Sigma_v}(z)}{\phi_{\sigma}(v/2k + z)} &\lesssim (1+4L \sigma^2)^{(d-1)/2} \\
        &\lesssim e^{2 d L \sigma^2}
    \end{align*}
    which proves \eqref{eq:diagonal_claim_density_ratio}.
\end{proof}

%% file: proof_FPI.tex
\section{Proof of the flow Poincar\'{e} inequality (Theorems \ref{thm:FPI} and \ref{thm:FPI_anisotropic})}\label{sec:proof_FPI}

We first give a sketch of proof of Theorem \ref{thm:FPI}, then prove the theorem rigorously, only postponing the proof of the divergence lemma to Section \ref{sec:divergence_lemma}. Finally we also prove Theorem \ref{thm:FPI_anisotropic}.


\subsection{The flow Poincar\'{e} approach}

We first give a brief outline of the proof. The argument for the flow Poincar\'{e} inequality follows the same structure as in \cite{eberleRelaxationTimesNonreversible2026,eberleSpacetimeDivergenceLemmas2026,eberleConvergenceNonreversibleMarkov2025}. At the core, the method is based on the technique of proving (classical) Poincar\'{e} inequalities via solutions of the Poisson equation. Suppose that for all $f \in L_0^2(\cS, \mu)$, we can construct a solution to the Poisson equation:
\begin{equation*}
    f = (I- P^{\ast} P)g.
\end{equation*}
Then we can bound 
\begin{align*}
    \norm{f}_{\mu}^2 &= \bracket{f,f}_{\mu} \\
    &= \bracket{f,(I-P^{\ast} P)g}_{\mu} \\
    &\leq \cE_{P^{\ast} P}(f,f)^{1/2} \cE_{P^{\ast} P}(g,g)^{1/2}
\end{align*}
using Cauchy-Schwarz inequality. Thus if we can prove the estimate $\cE_{P^{\ast} P}(g,g) \leq \cC \norm{f}_{\mu}^2$, we get after simplifying and rearranging
\begin{equation*}
    \norm{f}_{\mu}^2 \leq \cC \, \cE_{P^{\ast} P}(f,f)
\end{equation*}
i.e. a Poincar\'{e} inequality with constant $\cC$.

\bigskip

The first conceptual idea behind the proof of the flow Poincar\'{e} inequality is to reinterpret it as a classical Poincar\'{e} inequality in space-time domain, or space-time Poincar\'{e} inequality, of the form 
\begin{equation}\label{eq:space_time_poincare}
    \norm{F}_{\mu, [1,T]}^2 \leq \cC \, \cE_{P^{\ast} P,[0,T-1]}(F,F).
\end{equation}
for $T \geq 1$. Here $F \in L^2(\cS \times [0,T])$ is a function of space and time, and the indices $[0,T-1]$ refer to summing over the time component. A flow Poincar\'{e} inequality \eqref{eq:shifted_FPI} appears then as a specific kind of space-time inequality that restricts to functions of the form $F(t) := P^t F_0$. With this point of view, we can thus try to implement a space-time version of the above Poisson strategy, tailored to these specific type of functions: we solve a Poisson-like equation for $F$, with the goal of reducing to the Dirichlet form of $P^{\ast} P$. Two crucial observations will be used:
\begin{itemize}
    \item by the factorization $P = P_{\rev} P_{\mathrm{tr}} $, we have $P^{\ast} P = P_{\mathrm{tr}}^{\ast} P_{\mathrm{rev}}^2 P_{\mathrm{tr}}$, so that the Dirichlet $\cE_{P^{\ast} P}$ can be reduced to that of $P_{\mathrm{rev}}^2$ (see Lemma \ref{lem:dirichlet_forms_comparison_Prev_P*P});
    \item for the particular functions $F(t) := P^t F_0$ considered here, we have the following space-time identity:
\begin{equation}\label{eq:space_time_identity_sketch}
    (P_{\mathrm{tr}} - K)F = (I-P_{\rev}) P_{\mathrm{tr}} F.
\end{equation}
\end{itemize}  
The space-time identity \eqref{eq:space_time_identity_sketch} thus shows how the transport operator $P_{\mathrm{tr}}$ and the time operator $K$ can be combined into $P_{\rev}$, and eventually $P^{\ast} P$ by the first point.  

By Assumption \ref{hyp:Prev_PI}, $P_{\mathrm{rev}}^2$ satisfies a Poincar\'{e} inequality for functions in $\Ran(I-\Pi)$ therefore the inequality \eqref{eq:space_time_poincare} follows by tensorization for functions $F \in \Ran(I-\Pi)$ and Lemma \ref{lem:dirichlet_forms_comparison_Prev_P*P}. The Poisson equation argument is thus only applied for the orthogonal projection of $F$ onto $\Ran(\Pi)$, which we write as $\Pi F =: f \circ \pi$ for some $f \in L_0^2(\cX \times [0,T-1])$. Now, because we also suppose $P_{\mathrm{rev}} \Pi = \Pi$, we have that 
\begin{equation*}
    P (f \circ \pi) = P_{\mathrm{rev}} P_{\mathrm{tr}} (f \circ \pi) = (\bar{P} f ) \circ \pi + P_{\mathrm{rev}} D_+ f
\end{equation*}
by definition of $D_+$ \eqref{eq:def_defect}. Therefore the action of $P$ on such functions balances between a contribution of $\bar{P}$, which satisfies a Poincar\'{e} inequality by Assumption \ref{hyp:barP_sym_PI}, and $D_+$ which maps $f$ back precisely into the space $\Ran(I-\Pi)$ for which we already have \eqref{eq:space_time_poincare}. This shows that two sources of coercivity are available to handle the dissipation of $\Pi F$, which eventually motivates the introduction of a space-time Poisson-like equation for the projected chain, in the \emph{divergence lemma} (Lemma \ref{lem:divergence}) involving two terms:
\begin{equation}\label{eq:divergence_equation_intro}
    f = (I - \bar{P}^2) g + (\bar{P} - K^{\flat}) h
\end{equation}
where here $K^{\flat} F(t) := F(t-1)$ is the backward time-shift operator. The functions $g$ and $h$ can be traced back to the two sources of coercivity, which reflects in the proof of the divergence lemma. The constructions of $g,h$ differ according to the spectral values of $\bar{P}$, in order to obtain the best possible bounds. This matches the intuition of a trade-off between exploiting the instantaneous dissipation properties of $\bar{P}$ and "waiting" to use that of $P_{\rev}$ instead. 

Once the divergence lemma is proved, the proof proceeds by a relatively simple calculation, summarized in the "space-time" property lemma (Lemma \ref{lem:space_time_property}), that implements the above Poisson strategy: use the divergence equation to replace one factor of $\norm{\Pi F}_{\mu,[1,T]}^2 = \bracket{f,f}_{\bmu,[1,T]}$, then lift the equation to $\cS$  and move the operators back to the original factor $\Pi F$ to recompose them as $P_{\mathrm{tr}} - K$ and use the identity \eqref{eq:space_time_identity_sketch}. This computation relies crucially on a \emph{second-order lift property} as formalized in \cite{eberleNonreversibleLiftsReversible2026}. It is a simple but striking observation that we make in this work that the defect operator $D_+$ gives us a similar property for free! As a consequence of the isometry property of $P_{\mathrm{tr}}$, $D_+$ is indeed similar to a second-order lift of $I-\bar{P}^2$, see Lemma \ref{lem:defect_second_order_lift}. 

\subsection{Lifts and defect operators}

We now give the give the proof in details. We start with a few elementary lemmas about lifts and defect operators. In particular we prove the crucial second-order lift property. 

For the analysis, it will be more convenient to work with the following alternative definition of lifts, directly expressed in terms of operators, given in \cite{eberleNonreversibleLiftsReversible2026,eberleConvergenceNonreversibleMarkov2025} as the definition of \emph{first-order lifts}. We restrict here to bounded operators.

\begin{definition}\label{def:operator_lift}
    Let $\pi: \cS \rightarrow \cX$ be a measurable map. Let $L, \bar{L}$ be two bounded linear operators on $L^2(\cS, \mu), L^2(\cX, \bmu)$ respectively. Then we say that $L$ is a lift of $\bar{L}$ if for all $f,g \in L^2(\cX, \bmu)$
    \begin{equation}\label{eq:1st_order_lift}
            \bracket{L (f \circ \pi), g \circ \pi}_{\mu} = \bracket{\bar{L}f, g}_{\bmu}.
    \end{equation}
\end{definition}
As we can check, the identification of a Markov chain with its linear operator is consistent with this definition: a Markov chain is a lift of another if and only if its Markov operator (or its generator) is a lift in the sense of the previous definition. 

In \cite{eberleNonreversibleLiftsReversible2026}, Eberle and L\"{o}rler introduced the notion of \emph{second-order lifts}, which they identified it as key to establish improved exponential decay rates for lifts of reversible Markov chains \cite{eberleNonreversibleLiftsReversible2026,eberleConvergenceNonreversibleMarkov2025}. With the same setup as in Definition \ref{def:operator_lift}, the second-order lift property replaces \eqref{eq:1st_order_lift} by 
\begin{align*}
    \bracket{L (f \circ \pi), g \circ \pi}_{\mu} &= 0, \\
    \frac{1}{2} \bracket{L (f \circ \pi), L (g \circ \pi)}_{\mu}  &= \bracket{- \bar{L}f,g}_{\bmu}.
\end{align*}
It is designed to be applied with $L$ the generator of the Markov process, so $-L$ is a positive semi-definite operator. The following lemma shows, without any other assumption than the isometry property of $P_{\mathrm{tr}}$, that $D_{+}$ satisfies properties analogous to that of a second-order lifts.

Recall the definition of the defect operator \eqref{eq:def_defect}. Our proof will distinguish the role of $P_{\mathrm{tr}}^{\ast}$ so we also define its defect operator $D_{-}: L^2(\cX, \bmu) \rightarrow L^2(\cS, \mu)$. Thus for all $f \in L^2(\cX, \bmu)$
\begin{equation}\label{eq:decomposition_Ptr_defect_forward_backward}
    \begin{aligned}
        P_{\mathrm{tr}}(f \circ \pi) = (\bar{P}f) \circ \pi + D_{+} f\\
        P_{\mathrm{tr}}^{\ast}(f \circ \pi) = (\bar{P}^*f) \circ \pi + D_{-}f.
    \end{aligned}
\end{equation}

\begin{lemma}[Defect as a second-order lift]\label{lem:defect_second_order_lift}
    Suppose $P_{\mathrm{tr}}$ is an isometry, i.e. $P_{\mathrm{tr}}^{\ast} P_{\mathrm{tr}} = I$. Then for all $f,g \in L^2(\cX, \bmu)$ we have:
    \begin{equation}
        \begin{aligned}
            &\bracket{D_{+} f, g \circ \pi}_{\mu} = 0, \\
            &\bracket{D_{+} f, D_{+} g}_{\mu} = \bracket{(I-\bar{P}^{\ast} \bar{P}) f, g}_{\bmu}.
        \end{aligned}
    \end{equation}
    Therefore 
    \begin{equation}\label{eq:defect_as_square_root}
    \begin{aligned}
        D_{+}^{\ast} D_{+} &= I - \bar{P}^{\ast} \bar{P}, \\
        D_{-}^{\ast} D_{-} &\preceq I - \bar{P} \bar{P}^{\ast}.
    \end{aligned}
\end{equation}
\end{lemma}

\begin{proof}
    The first equality is a simple consequence of the definition of $D_{+}$: it takes values in $\Ran(I-\Pi) = \ker(\Pi)$. For the second property, we observe that by the isometry property of $P_{\mathrm{tr}}$ and \eqref{eq:decomposition_Ptr_defect}:
    \begin{align*}
       \bracket{f, g}_{\bmu} &= \bracket{f \circ \pi, g \circ \pi}_{\mu} = \bracket{P_{\mathrm{tr}}(f \circ \pi), P_{\mathrm{tr}} (g \circ \pi)}_{\mu} \\
        &=\bracket{(\bar{P} f) \circ \pi + D_{+} f, (\bar{P} g) \circ \pi + D_{+} g}_{\mu} \\
        &= \bracket{(\bar{P} f) \circ \pi, (\bar{P} g) \circ \pi}_{\mu} + \bracket{D_{+}f, D_{+}g}_{\mu} \\
        &= \bracket{\bar{P}^{\ast} \bar{P} f, g}_{\bmu} + \bracket{D_{+}f, D_{+}g}_{\mu}
    \end{align*}
    This equality can be rewritten as the fact that $D_{+}^{\ast} D_{+} = I - \bar{P}^{\ast} \bar{P},$. For $D_{-}$, we only have a p.s.d. inequality as $P_{\mathrm{tr}} P_{\mathrm{tr}}^{\ast}$ is not the identity in general but an orthogonal projection. 
\end{proof}

Now let
\begin{equation}\label{eq:symmetric_antisymmetric_defects}
    D_{\rms} := \frac{D_+ + D_-}{2}, \qquad D_{\rma} := \frac{D_+ - D_-}{2}.
\end{equation}
It is easy to see that $D_{\rms}$ coincides with the symmetric defect operator already introduced:
\begin{equation*}
    D_{\rms}f := \frac{1}{2} (I-\Pi)(P_{\mathrm{tr}} + P_{\mathrm{tr}}^{\ast})(f \circ \pi), \qquad D_{\rma}f := \frac{1}{2}  (I-\Pi)(P_{\mathrm{tr}}- P_{\mathrm{tr}}^{\ast})(f \circ \pi).
\end{equation*}

\begin{lemma}\label{lem:D*D_decomposition}
    If $\bar{P}^{\ast} = \bar{P}$ then
    \begin{equation*}
        D_{\rms}^{\ast} D_{\rms} + D_{\rma}^{\ast} D_{\rma} = \frac{1}{2} \left(D_{+}^{\ast} D_{+} + D_{-}^{\ast} D_{-} \right) \preceq I - \bar{P}^2
    \end{equation*}
\end{lemma}

\begin{proof}
    The equality follows from expanding \eqref{eq:symmetric_antisymmetric_defects}. Then apply Lemma \ref{lem:defect_second_order_lift} and $\bar{P}^{\ast} = \bar{P}$ for the inequality.
\end{proof}

\subsection{Space-time Poincar\'{e} inequalities}

Integer intervals are equipped with the counting measure, which we keep implicit. Thus for all $T \geq 0$, we write $L_0^2(\cS \times [0, T], \mu)$ for the Hilbert space of space-time, square integrable functions with zero spatial average, equipped with the scalar products
\begin{equation*}
    \bracket{f, g}_{\mu, [k, T]} := \sum_{t=k}^{T} \bracket{f(t, \cdot), g(t, \cdot)}_{\mu}
\end{equation*}
The corresponding Euclidean norm is written $\norm{f}_{\mu, [k,T]}^2$. given a space-time function $f$, we may write $f(t, \cdot)$, $f(t) $ or $f_t$ for the induced spatial-only function on $\cS$. We identify spatial operators on $L^2(\cS)$ with their point-wise extension as space-time operators. Thus we set
\begin{equation*}
    \cE_{P,[k,T]}(f,g) := \bracket{(I - P) f, g }_{\mu , [k,T]}
\end{equation*}
We thus define a space-time Poincar\'{e} inequality as a classical Poincar\'{e} inequality for space-time functions:
\begin{equation*}
    \norm{f}_{\mu, [0,T-1]}^2 \leq \cC \cE_{P^{\ast} P,[0,T-1]}(f,f).
\end{equation*}
flow Poincar\'{e} inequalities \eqref{eq:flow_PI}, thus appear as a particular kind of space-time Poincar\'{e} inequalities that restrict to functions of the form $f(t) := P^t f_0$.
While earlier works \cite{eberleNonreversibleLiftsReversible2026} considered most general forms of space-time inequalities, Eberle et al. \cite{eberleConvergenceNonreversibleMarkov2025} made the important observation that flow Poincar\'{e} inequalities suffice to establish exponential decay rates for the Markov semi-group. 


\begin{lemma}\label{lem:dirichlet_forms_comparison_Prev_P*P}
    Let $P = P_{\rev} P_{\mathrm{tr}}$ with $P_{\rev}$ self-adjoint and $P_{\mathrm{tr}}$ an isometry. Let $T \geq 1$, $f_0 \in L^2(\cS, \mu)$ and set $f(t, \cdot) := P^t f_0$. Then we have
    \begin{equation*}
        \cE_{P_{\rev}^2, [1,T]}(f, f) \leq \cE_{P^{\ast} P, [0,T-1]}(f,f).
    \end{equation*}
\end{lemma}

\begin{proof}
   The self-adjointness of $P_{\rev}$ and the isometry property of $P_{\mathrm{tr}}$ we have for all $g \in L^2(\cS, \mu)$
\begin{align*}
     \cE_{P^{\ast} P}(g,g) &= \bracket{(I - P_{\mathrm{tr}}^{\ast} P_{\rev}^2 P_{\mathrm{tr}})g, g}_{\mu} \\
     &= \bracket{P_{\mathrm{tr}}^{\ast}(I - P_{\rev}^2) P_{\mathrm{tr}} g, g}_{\mu} \\
    &= \bracket{(I - P_{\rev}^2) P_{\mathrm{tr}} g, P_{\mathrm{tr}} g}_{\mu}
\end{align*}
that is
\begin{equation*}
        \cE_{P^{\ast} P}(g,g) = \cE_{P_{\rev}^2}(P_{\mathrm{tr}} g, P_{\mathrm{tr}} g).
\end{equation*}
Applying this with $g=f(t)$ and summing over $t \in [0,T-1]$ we obtain
\begin{equation*}
    \cE_{P^{\ast} P, [0,T-1]}(f,f) = \cE_{P_{\rev}^2, [0,T-1]}(P_{\mathrm{tr}} f, P_{\mathrm{tr}} f).
\end{equation*}
On the other hand $f(t) = P f(t-1) = P_{\rev} P_{\mathrm{tr}} f(t-1)$ for all $t \geq 1$ and since $P_{\rev}$ is a contraction on $L^2(\cS, \mu)$, we can thus bound
\begin{align*}
    \cE_{P_{\rev}^2, [1,T]}(f,f) &= \cE_{P_{\rev}^2, [0,T-1]}(P_{\rev} P_{\mathrm{tr}} f, P_{\rev} P_{\mathrm{tr}} f) \\
    &\leq \cE_{P_{\rev}^2, [0,T-1]}(P_{\mathrm{tr}} f, P_{\mathrm{tr}} f) \\
    &= \cE_{P^{\ast} P, [0,T-1]}(f,f)
\end{align*}
by the above. 
\end{proof}

\subsection{Divergence lemma and space-time property}

We now dive into the heart of the proof of Theorem \ref{thm:FPI}. 
Let $T \geq 2$, $F_0 \in L_0^2(\cS, \mu)$ and set $F(t, \cdot) := P^t F_0$.
From Lemma \ref{lem:dirichlet_forms_comparison_Prev_P*P}, our goal is to bound $\norm{F}_{\mu, [1, T]}^2$ by $\cE_{P_{\rev}^2, [1,T]}(F, F)$ up to a multiplicative factor. 
Decompose $F$ as
\begin{equation*}
    \norm{F}_{\mu, [1, T]}^2 = \norm{\Pi F}_{\mu, [1, T]}^2 + \norm{(I - \Pi)F}_{\mu, [1, T]}^2.
\end{equation*}
The second term is easily dealt with using Assumption \ref{hyp:Prev_PI}:
\begin{equation}\label{eq:bound_complement_Pi}
    \norm{(I-\Pi) f}_{\mu, [1,T]}^2 \leq \gamma_{\rev}^{-1} \cE_{P^{\ast} P, [0,T-1]}(f, f)
\end{equation}
Indeed applying the assumption pointwise in $t$ with $F(t)$ and summing over $t \in [1,T]$ gives
\begin{equation*}
    \norm{(I-\Pi) F}_{\mu, [1,T]}^2 \leq \gamma_{\rev}^{-1} \cE_{P_{\rev}^2, [1,T]}(F, F)
\end{equation*}
Then applying Lemma \ref{lem:dirichlet_forms_comparison_Prev_P*P} gives \eqref{eq:bound_complement_Pi}.

\medskip 
Most of the proof is thus devoted to bounding the term $\norm{\Pi F}_{\mu, [1,T]}^2$. 
Let us introduce the forward and backward time-shift operators $K$, $K^{\flat}$, defined by:
\begin{equation*}
    K f(t) := f(t+1), \qquad  K^{\flat} f(t) := f(t-1).
\end{equation*}
With a slight abuse of notation, $K, K^{\flat}$ are applied indifferently to any function that has a time-dependency. The key observation that will allow us to eventually fall back on the Dirichlet form of $P_{\rev}$ is as follows. The function $F$, for all $t \geq 0$, satisfies the space-time identity:
\begin{equation}\label{eq:space_time_identity}
    (P_{\mathrm{tr}} - K)F(t) = (I-P_{\rev}) P_{\mathrm{tr}} F(t)
\end{equation}
which follows from the definition of $F$, as $K F (t) = F(t+1) = P_{\rev} P_{\mathrm{tr}} F(t)$. 

\begin{lemma}[Divergence lemma]\label{lem:divergence}
    Let $T \geq 2$. Suppose Assumption \ref{hyp:barP_sym_PI} holds. For every $f \in L_0^2(\cX \times[1,T])$, there exist $g, h \in L_0^2(\cX \times [0,T])$ such that, on $[1,T],$
\begin{equation}
\label{eq:divergence_equation}
    f = (I-\bar{P}^{2}) g + (\bar{P} - K^{\flat}) h,
\end{equation}
with $g,h$ satisfying the Dirichlet boundary condition
\begin{equation}
\label{eq:divergence_equation_boundary}
    g(0) = g(T) = h(0) = h(T) \equiv 0 .
\end{equation}
Furthermore there exists $C_{\mathrm{div}} = C_{\mathrm{div}}(\bgamma,T) \geq 1$ such that
\begin{enumerate}[label=(\roman*)]
    \item $\norm{(I - \bar{P}^2) g}_{\bmu,[1,T]} \leq C_{\mathrm{div}} \norm{f}_{\bmu,[1,T]}$, \label{eq:divergence_norm_barL2}
    \item $\cE_{\bar{P}^2,[1,T]}
        \left((\bar{P} - K^{\flat})g, (\bar{P} - K^{\flat})g \right)^{1/2} \leq C_{\mathrm{div}} \norm{f}_{\bmu,[1,T]}$; \label{eq:divergence_bound_Dg}
    \item $\cE_{\bar{P}^2,[1,T]}(h,h)^{1/2} \leq C_{\mathrm{div}} \norm{f}_{\bmu,[1,T]}$. \label{eq:divergence_bound_h}
\end{enumerate}
and
\begin{equation*}
    C_{\mathrm{div}} \lesssim 1 + \frac{1}{T \sqrt{\bar{\gamma}}}.
\end{equation*}
\end{lemma}

Lemma \ref{lem:divergence} is proved in Section \ref{sec:divergence_lemma}. Writing $\Pi F =: f \circ \pi$, the strategy is now to apply the divergence lemma to $f$, replace one factor of $\norm{\Pi F}_{\mu,[1,T]}^2 = \bracket{f,f}_{\bmu,[1,T]}$ by the right hand side of \eqref{eq:divergence_equation}, lift the equation and move the operators back to the original factor $\Pi F$, to eventually recompose them as $P_{\mathrm{tr}} - K$ applied to the whole function $F$, allowing to use the identity \eqref{eq:space_time_identity}. This computation is summarized in the following.

\begin{lemma}[Space-time property]\label{lem:space_time_property}
    Let $T \geq 2$ and $F \in L_0^2(\cS \times [1, T+1])$ satisfy \eqref{eq:space_time_identity}. There exists $f \in L_0^2(\cX \times [1,T])$ such that $\Pi F = f \circ \pi$. For this $f$, consider the functions $g,h$ constructed in Lemma \ref{lem:divergence}. Then we have
    \begin{equation}\label{eq:space_time_property}
    \norm{\Pi F}_{\mu, [1,T]}^2 = \bracket{(P_{\mathrm{tr}} - K) \Pi F, D_{+} g + h \circ \pi}_{\mu, [1,T]}.
\end{equation}
  This implies the bound
    \begin{equation}\label{eq:space_time_bound}
        \begin{split}
            \norm{\Pi F}_{\mu, [1,T]}^2 &\leq \abs{\bracket{(I-P_{\rev}) P_{\mathrm{tr}} F, D_{+} g + h \circ \pi}_{\mu, [1,T]}} \\
            &\quad + \abs{\bracket{F-\Pi F, D_{-} h - \left(K^{\flat} D_{+} + D_{-} \bar{P} \right) g}_{\mu, [1,T]}}.
        \end{split}
    \end{equation}
\end{lemma}

The proof will use summation by parts. By classical summation by parts, for any sequences $(u_k)_{k=0}^T, (v_k)_{k=0}^T$ in a Hilbert space, we have
 \begin{equation*}
    \sum_{k=1}^{T} \bracket{u_k, v_{k} - v_{k-1}} = - \sum_{k=0}
^{T-1} \bracket{u_{k+1} - u_k, v_k} + \bracket{u_T, v_T} - \bracket{u_0, v_0}.
\end{equation*}
or equivalently with our notation
\begin{equation}\label{eq:SBP}
    \bracket{u, (I - K^{\flat}) v}_{[1,T]} = \bracket{(I-K)u, v}_{[0,T-1]} + \bracket{u_T, v_T} - \bracket{u_0, v_0}.
\end{equation}
If $v$ satisfies the Dirichlet boundary condition, we get
\begin{equation}\label{eq:SBP_dirichlet}
    \bracket{u, (I - K^{\flat}) v}_{[1,T]} = \bracket{(I-K)u, v}_{[1,T]}.
\end{equation}

\begin{proof}[Proof of Lemma \ref{lem:space_time_property}]
    Let $f \in L^2(\cX \times [1,T])$ satisfy $\Pi F = f \circ \pi$. Then $\norm{\Pi F}_{\mu,[1,T]}^2 = \norm{f}_{\bmu,[1,T]}^2$.
Consider then $g,h$ as given by Lemma \ref{lem:divergence}. Thanks to the Dirichlet boundary conditions of $h$, the summation by parts formula \eqref{eq:SBP_dirichlet} and Lemma \ref{lem:defect_second_order_lift} give
\begin{align*}
    \norm{\Pi F}_{\mu, [1,T]}^2 &=\bracket{ f, (I- \bar{P}^2) g }_{\bmu, [1,T]} + \bracket{ f, (\bar{P}-K^{\flat})h }_{\bmu, [1,T]} \\
    &= \bracket{ (I-\bar{P}^2)f, g}_{\bmu, [1,T]} + \bracket{ \left(\bar{P} - K \right) f, h}_{\bmu, [1,T]} \\
    &= \bracket{D_{+} f, D_{+} g}_{\mu, [1,T]} + \bracket{ \left[ (\bar{P} - K ) f \right] \circ \pi, h \circ \pi}_{\mu, [1,T]}.
\end{align*}
Now by definition $D_{+} f = P_{\mathrm{tr}} (f \circ \pi) - (\bar{P} f ) \circ \pi$ hence
\begin{align*}
    \norm{\Pi F}_{\mu, [1,T]}^2 &= \bracket{(P_{\mathrm{tr}} - K)(f \circ \pi), D_{+} g + h \circ \pi}_{\mu, [1,T]} \\
    &\qquad + \bracket{(K - \bar{P}) (f \circ \pi), D_{+}g}_{\mu, [1,T]}\\
    &=\bracket{(P_{\mathrm{tr}} - K)\Pi F, D_{+} g + h \circ \pi}_{\mu, [1,T]}
\end{align*}
as $\Ran(D_{+}) \subset \Ran(\Pi)^{\perp}$. This proves \eqref{eq:space_time_property}.

\bigskip

To deduce the bound, we split
\begin{align}
    \norm{\Pi F}_{\mu, [1,T]}^2 &= \bracket{(P_{\mathrm{tr}} - K) F, D_{+} g + h \circ \pi}_{\mu, [1,T]} \nonumber \\
    &\qquad - \bracket{(P_{\mathrm{tr}} - K) (F-\Pi F), D_{+} g + h \circ \pi}_{\mu, [1,T]}. \label{eq:decomposition_norm_Pi}
\end{align}
We bound these two terms separately and combine them using triangle inequality.
By the space-time identity \eqref{eq:space_time_identity} the first term in \eqref{eq:decomposition_norm_Pi} is exactly the first term in the bound \eqref{eq:space_time_bound}.

For the second term of \eqref{eq:decomposition_norm_Pi}, we treat separately the $g$ and $h$ factors. Since $\Ran(I - \Pi) = \Ran(\Pi)^{\perp}$ is stable under $K$, we have that
\begin{align*}
    \bracket{(P_{\mathrm{tr}} - K) (F-\Pi F), h \circ \pi}_{\mu, [1,T]} &= \bracket{P_{\mathrm{tr}}(F-\Pi F), h \circ \pi}_{\mu, [1,T]} \\
    &= \bracket{F-\Pi F, P_{\mathrm{tr}}^{\ast}(h \circ \pi)}_{\mu, [1,T]}.
\end{align*}
By \eqref{eq:decomposition_Ptr_defect_forward_backward}, $P_{\mathrm{tr}}^{\ast}(h \circ \pi) = (\bar{P} h)\circ \pi + D_{-} h$, and $(\bar{P} h)\circ \pi$ is orthogonal to $F - \Pi F$ hence
\begin{equation*}
    \bracket{F-\Pi F, P_{\mathrm{tr}}^{\ast}(h \circ \pi)}_{\mu, [1,T]} = \bracket{F-\Pi F, D_{-} h}_{\mu, [1,T]}.
\end{equation*}
For the remaining $g$ factor, using \eqref{eq:decomposition_Ptr_defect_forward_backward} twice gives
\begin{align*}
    P_{\mathrm{tr}}^{\ast} D_{+} g &= P_{\mathrm{tr}}^{\ast} \left( P_{\mathrm{tr}}(g \circ \pi) - (\bar{P} g) \circ \pi \right) \\
     &= g \circ \pi - \left( \bar{P}^2 g \right) \circ \pi - D_{-}\bar{P}g \\
     &= \left[(I- \bar{P}^2) g \right] \circ \pi - D_{-}\bar{P}g.
\end{align*}
Since $\left[(I- \bar{P}^2) g \right] \circ \pi$ is orthogonal to $F - \Pi F$ we deduce
\begin{equation*}
    \bracket{P_{\mathrm{tr}} (F-\Pi F), D_{+} g}_{\mu, [1,T]} = \bracket{F - \Pi F, - D_{-} \bar{P} g}_{\mu, [1,T]}.
\end{equation*}
On the other hand summation by parts \eqref{eq:SBP_dirichlet} and the Dirichlet boundary conditions imply
\begin{equation*}
    \bracket{K (F-\Pi F), D_{+} g}_{\mu, [1,T]} = \bracket{F-\Pi F, K^{\flat} D_{+} g}_{\mu, [1,T]}
\end{equation*}
so in total
\begin{align*}
    \bracket{(P_{\mathrm{tr}} - K) (F-\Pi F), D_{+} g}_{\mu, [1,T]} = - \bracket{F-\Pi F, \left(K^{\flat} D_{+} + D_{-} \bar{P} \right) g}_{\mu, [1,T]}.
\end{align*}
Combining all the above terms finishes the proof of the lemma.
\end{proof}

\begin{proof}[Proof of Theorem \ref{thm:FPI}]
    We bound further the terms of \eqref{eq:space_time_bound}. For the first term, Assumption \ref{hyp:Prev_PI} implies that
    \begin{equation*}
        \bracket{(I-P_{\rev}) P_{\mathrm{tr}} F,  h \circ \pi }_{\mu, [1,T]} = 0,
    \end{equation*}
while the condition $g(T) = 0$ and Assumption \eqref{hyp:bracket_Lv_Ltr} allow to bound
    \begin{align}
        \abs{\bracket{(I-P_{\rev}) P_{\mathrm{tr}} F,  D_{+} g }_{\mu, [1,T]}} &= \abs{\bracket{(I-P_{\rev}) P_{\mathrm{tr}} F,  D_{+} g }_{\mu, [1,T-1]}}\\
        &\leq K_{+} \cE_{P_{\rev}^2, [1,T-1]} \left(P_{\mathrm{tr}} F, P_{\mathrm{tr}} F \right)^{1/2} \norm{(I-\bar{P}^2) g}_{\bmu, [1,T]} \nonumber \\
        &\leq K_{+} \cE_{P^{\ast} P, [0,T-1]}(F,F)^{1/2} \norm{(I-\bar{P}^2) g}_{\bmu, [1,T]} \label{eq:bound_F_term1}
    \end{align}
    by \eqref{eq:bound_complement_Pi}.

For the second term of \eqref{eq:space_time_bound}, we use triangle inequality to bound the $g$ and $h$ terms separately:
\begin{multline*}
    \abs{\bracket{F-\Pi F, D_{-} h - \left(K^{\flat} D_{+} + D_{-} \bar{P} \right) g}_{\mu, [1,T]}} \leq \abs{\bracket{F-\Pi F, D_{-} h}_{\mu, [1,T]}} \\
    + \abs{\bracket{F-\Pi F, \left(K^{\flat} D_{+} + D_{-} \bar{P} \right) g}_{\mu, [1,T]}}.
\end{multline*}
By \eqref{eq:defect_as_square_root} we have
\begin{equation*}
    \norm{D_{-} h}_{\mu, [1,T]} \leq \cE_{\bar{P}^2}(h,h)^{1/2}.
\end{equation*}
so that using \eqref{eq:bound_complement_Pi} and Cauchy-Schwarz inequality gives:
\begin{align}
    \abs{\bracket{F-\Pi F, D_{-} h}_{\mu, [1,T]}} &\leq \norm{F - \Pi F}_{\mu, [1,T]} \norm{D_{-} h}_{\mu, [1,T]} \nonumber \\
    &\leq \gamma_{\rev}^{-1/2} \cE_{P^{\ast} P, [0,T-1]}(F,F)^{1/2} \cE_{\bar{P}^2, [1,T]}(h,h)^{1/2}. \label{eq:bound_F_term2}
\end{align}
On the other hand, we do not apply Cauchy-Schwarz inequality for the $g$ term but rewrite it using the symmetric and anti-symmetric defect operators \eqref{eq:symmetric_antisymmetric_defects}:
\begin{equation*}
    \left(K^{\flat} D_{+} + D_{-} \bar{P} \right) g = D_{\rms} \left(\bar{P} + K^{\flat} \right) g - D_{\rma} \left(\bar{P} - K^{\flat} \right) g,
\end{equation*}
where we also used that $K^{\flat}$ and $D_{+}$ commute.
Then using Assumption \ref{hyp:stability_Str} and \eqref{eq:bound_complement_Pi}, we can bound
\begin{align}
    \abs{\bracket{F- \Pi F, D_{\rms} (\bar{P} + K^{\flat}) g}_{\mu, [1,T]}} &\leq K_{\rms} \cE_{P_{\mathrm{rev}}^2, [1,T]}(F,F)^{1/2} \norm{(I-\bar{P}^2) (\bar{P} + K^{\flat})g}_{\bmu, [1,T]} \nonumber \\
    &\leq 2 K_{\rms} \cE_{P^{\ast} P, [0,T-1]}(F,F)^{1/2} \norm{(I-\bar{P}^2)g}_{\bmu, [1,T]}. \label{eq:bound_F_term3}
\end{align}
For the anti-symmetric defect term, Lemma \ref{lem:D*D_decomposition} and \eqref{eq:defect_as_square_root} imply
\begin{align*}
    \norm{D_{\rma} \left(\bar{P} - K^{\flat} \right) g}_{\mu, [1,T]} &\leq \norm{D_+ \left(\bar{P} - K^{\flat} \right)g}_{\mu, [1,T]} \\
    &= \cE_{\bar{P} \bar{P}, [1,T]}((\bar{P} - K^{\flat})g,(\bar{P} - K^{\flat})g)^{1/2}
\end{align*}
so that by Cauchy-Schwarz inequality and \eqref{eq:bound_complement_Pi} we can bound
\begin{align}
    \abs{\bracket{F-\Pi F, D_{\rma} (\bar{P} - K^{\flat}) g}_{\mu, [1,T]}} &\leq \norm{F - \Pi F}_{\mu, [1,T]} \norm{D_{\rma} (\bar{P} - K^{\flat}) g}_{\mu, [1,T]} \nonumber \\
    &\leq \gamma_{\rev}^{-1/2} \cE_{P^{\ast} P, [0,T-1]}(F,F)^{1/2} \cE_{\bar{P} \bar{P}, [1,T]}((\bar{P} - K^{\flat})g,(\bar{P} - K^{\flat})g)^{1/2} \label{eq:bound_F_term4}.
\end{align}
In total adding all terms from \eqref{eq:bound_F_term1}, \eqref{eq:bound_F_term2}, \eqref{eq:bound_F_term3} and \eqref{eq:bound_F_term4} we get
\begin{equation}
    \begin{split}
        \norm{\Pi F}^2_{\mu, [1,T]} &\leq \cE_{P^{\ast} P, [0,T-1]}(F,F)^{1/2} \Big[ (K_{+} + 2 K_{\rms}) \norm{(I-\bar{P}^2) g}_{\bmu, [1,T]} \\
        &\qquad + \gamma_{\rev}^{-1/2} \left( \cE_{\bar{P} \bar{P}}(h,h)^{1/2} + \cE_{\bar{P} \bar{P}, [1,T]}((\bar{P} - K^{\flat})g,(\bar{P} - K^{\flat})g)^{1/2} \right) \Big].
    \end{split}
\end{equation}
The norms inside the parenthesis are exactly those bounded by Lemma \ref{lem:divergence}, namely they are all bounded by $C_{\mathrm{div}} \norm{f}_{\bmu}$. Recalling that $f \circ \pi = \Pi F$ we deduce
\begin{equation*}
    \norm{\Pi F}^2_{\mu, [1,T]} \leq C_{\mathrm{div}} \left(K_{+} + 2 K_{\rms} + 2 \gamma_{\rev}^{-1/2} \right) \cE_{P^{\ast} P, [0,T-1]}(F,F)^{1/2} \norm{\Pi F}_{\mu,[1,T]}.
\end{equation*}
Simplifying and rearranging yields
\begin{equation*}
    \norm{\Pi F}^2_{\mu, [1,T]} \leq 9 C_{\mathrm{div}}^2 \left(K_{+}^2 + K_{\rms}^2 + \gamma_{\rev}^{-1} \right) \cE_{P^{\ast} P, [0,T-1]}(F,F)
\end{equation*}
and thus combining with \eqref{eq:bound_complement_Pi}
\begin{equation*}
    \norm{F}_{\mu, [1, T]}^2 \leq 10 C_{\mathrm{div}}^2 \left(K_{+}^2 + K_{\rms}^2 + \gamma_{\rev}^{-1} \right) \cE_{P^{\ast} P, [0,T-1]}(F,F).
\end{equation*}
Since $ C_{\mathrm{div}} \lesssim 1 + \frac{1}{\sqrt{\bgamma} T}$ by Lemma \ref{lem:divergence}, this proves the result.
\end{proof}

\subsection{Proof for anisotropic refreshments}

\begin{proof}[Proof of Theorem \ref{thm:FPI_anisotropic}]
    We check the different assumptions of Theorem \ref{thm:FPI}:
    \begin{itemize}
        \item Assumption 1: $P_{\rev}$ is a convex combination of orthogonal projections whose product is $\Pi$, so clearly $P_{\rev} \Pi = \Pi$. Then decompose
        \begin{equation*}
            \Ran(I-\Pi) = \Ran((I-\Pi_{\rmu})\Pi_{\rmv}) \otimes^{\perp} \Ran((I-\Pi_{\rmv})\Pi_{\rmu}) \otimes^{\perp} \Ran((I-\Pi_{\rmu})(I-\Pi_{\rmv}))
        \end{equation*}
        $P_{\rev}$ induces a diagonal operator on each of these subspaces, with eigenvalues being respectively $p_0 + p_{\rmv}$, $p_0 + p_{\rmu}$ and $p_0$. In turn, $I-P_{\rev}^2$ has eigenvalues $1-(p_0 + p_{\rmv})^2, 1 - (p_0 + p_{\rmu})^2$ and $1-p_0^2$. Using $p_0 + p_{\rmu} + p_{\rmv} + p_{\rmu \rmv} = 1$ these are
        \begin{align*}
            \gamma_u &:= \tp_{\rmu}(2-\tp_{\rmu}) \\
            \gamma_v &:= \tp_{\rmv}(2-\tp_{\rmv}) \\
            \gamma_{uv} &:= (p_{\rmu} + p_{\rmv}+ p_{\rmu \rmv})(2-p_{\rmu} - p_{\rmv} - p_{\rmu \rmv}) = 1-p_0^2.
        \end{align*}
        To summarise, on $\Ran(I-\Pi)$ we have
        \begin{equation}\label{eq:persistent_metropolis_I-P_rev2}
            \begin{aligned}
                (I-P_{\rev}^2)_{| \Ran((I-\Pi_{\rmu})\Pi_{\rmv})} &= \gamma_u I, \\
                (I-P_{\rev}^2)_{| \Ran((I-\Pi_{\rmv})\Pi_{\rmu})} &= \gamma_v I \\
                (I-P_{\rev}^2)_{| \Ran((I-\Pi_{\rmu})(I-\Pi_{\rmv}))} &= \gamma_{uv} I.
            \end{aligned}
        \end{equation}
        Consequently a Poincar\'{e} inequality on $\Ran(I-\Pi)$ holds with $\gamma_{\rev}$ equal to the smallest of these eigenvalues, i.e.
        \begin{equation*}
            \gamma_{\rev} = \min(\gamma_u, \gamma_v) \geq \min(\tp_{\rmu}, \tp_{\rmv}).
        \end{equation*}
        \item Assumption 2 is part of the proposition.
        
        \item Assumption 3: we decompose
        \begin{equation*}
            \bracket{(I-P_{\rev}) F, D_{+}g }_{\mu} = \bracket{(I-P_{\rev}) F, D_{+,\rmu}g }_{\mu} + \bracket{(I-P_{\rev}) F, D_{+,\rmv}g }_{\mu}.
        \end{equation*}
        By Cauchy-Schwarz inequality
    \begin{equation*}
        \abs{\bracket{(I-P_{\rev}) F, D_{+,\rmu}g }_{\mu}} \leq \norm{(I-P_{\rev}) F}_{\mu} \norm{D_{+,\rmu}g }_{\mu}.
    \end{equation*}
    and $\norm{D_{+,\rmu}g }_{\mu}$ can be bounded using the assumptions.
    On the other hand, the eigenvalues of $P_{\mathrm{rev}}$ are included in $[p_0, 1]$, which implies the p.s.d. inequality
        \begin{equation*}
            (I-P_{\rev})^2_{| \Ran(I-\Pi_{\rmu})} \preceq \frac{1-p_0}{1+p_0}(I-P_{\rev}^2)_{| \Ran(I-\Pi_{\rmu})}
        \end{equation*}
        which gives the bound
        \begin{equation*}
             \norm{(I-P_{\rev}) F}_{\mu}^2 \leq (1-p_0) \cE_{P_{\rev}^2}(F,F).
        \end{equation*}
        Thus we get
        \begin{equation*}
             \abs{\bracket{(I-P_{\rev}) F, D_{+,\rmu}g }_{\mu}}^2 \leq \kappa_{+,\rmu}^2 (1-p_0) \cE_{P_{\rev}^2}(F,F) \norm{(I-\bar{P}^2)g}_{\mu}^2.
        \end{equation*}
        For the complementary $v$ term, \eqref{eq:persistent_metropolis_I-P_rev2} shows
        \begin{equation*}
            (I-P_{\rev})^2_{| \Ran(I-\Pi_{\rmv}) \Pi_{\rmu}} \preceq \frac{\tp_v}{2-\tp_v}(I-P_{\rev}^2)_{| \Ran(I-\Pi_{\rmv}) \Pi_{\rmu}}
        \end{equation*}
        so we arrive at
        \begin{equation*}
            \abs{\bracket{(I-P_{\rev}) F, D_{+,\rmv}g }_{\mu}}^2 \leq \frac{\kappa_{+,\rmv}^2 \tp_{\rmv}}{2-\tp_{\rmv}} \cE_{P_{\rev}^2}(F,F) \norm{(I-\bar{P}^2)g}_{\bmu}^2.
        \end{equation*}
        Thus Assumption 3 holds with
        \begin{equation*}
            K_{+} = \sqrt{2} \left(\kappa_{+,\rmu}^2 (1-p_0) + \frac{\kappa_{+,\rmv}^2 \tp_{\rmv}}{2-\tp_{\rmv}}\right)^{1/2} \lesssim \left( \kappa_{+,\rmu}^2 (1-p_0) + \kappa_{+,\rmv}^2 \tp_{\rmv}\right)^{1/2}.
        \end{equation*}

        \item Assumption 4: we use the decomposition $I-\Pi = (I-\Pi_{\rmu}) + \Pi_{\rmu} (I-\Pi_{\rmv})$ and the defect operators of \eqref{eq:notation_defect_uv} to split
        \begin{equation*}
            \bracket{(I - \Pi) F, D_{\rms} g}_{\mu} = \bracket{(I - \Pi_{\rmu}) F, D_{\rms,\rmu} g}_{\mu} + \bracket{\Pi_{\rmu}(I - \Pi_{\rmv}) F, D_{\rms,\rmv} g}_{\mu}.
        \end{equation*}
        Then we use Cauchy-Schwarz inequality to bound
        \begin{equation*}
            \abs{\bracket{(I - \Pi_{\rmu}) F, D_{\rms,\rmu} g}_{\mu}} \leq \norm{(I-\Pi_{\rmu})F}_{\mu} \norm{D_{\rms,\rmu} g}_{\mu}.
        \end{equation*}
        Now since $\gamma_{uv} \geq \gamma_u$, \eqref{eq:persistent_metropolis_I-P_rev2} shows
        \begin{equation}\label{eq:ineq_I-Piu}
            \norm{(I-\Pi_{\rmu})F}_{\mu}^2 \leq \gamma_u^{-1} \cE_{P_{\rev}^2}(F,F)
        \end{equation}
        so the assumption gives
        \begin{equation}\label{eq:persistent_metropolis_A3_u}
            \abs{\bracket{(I - \Pi_{\rmu}) F, D_{\rms,\rmu} g}_{\mu}} \leq \kappa_{\rms,\rmu} \gamma_u^{-1/2} \cE_{P_{\rev}^2}(F,F)^{1/2} \norm{(I-\bar{P}^2)g}.
        \end{equation}

        For the $v$ term, we can reiterate the arguments above using this time
        \begin{equation*}
            \norm{(I-\Pi_{\rmv})\Pi_{\rmu} F}_{\mu}^2 \leq \gamma_v^{-1} \cE_{P_{\rev}^2}(F,F)
        \end{equation*}
        to arrive at
        \begin{equation*}
            \abs{\bracket{\Pi_{\rmu}(I - \Pi_{\rmv}) F, D_{\rms,\rmv} g}_{\mu}} \leq \kappa_{\rms,\rmv} \gamma_v^{-1/2} \cE_{P_{\rev}^2}(F,F)^{1/2} \norm{(I-\bar{P}^2)g}.
        \end{equation*}
        This proves Assumption 4 with
        \begin{equation*}
            K_{\rms} := \kappa_{\rms,\rmu} \gamma_u^{-1/2} + \kappa_{\rms,\rmv} \gamma_v ^{-1/2}.
        \end{equation*}
    \end{itemize}

    Having checked all the assumptions, Theorem \ref{thm:FPI} gives the flow Poincar\'{e} inequality
    \begin{align*}
        \cC_{\mathrm{FPI}} &\lesssim \left( 1 + \frac{1}{\bgamma T^2} \right) \left(K_{\rms}^2 + K_{+}^2 + \gamma_{\rev}^{-1} \right) \\
        &\lesssim \left( 1 + \frac{1}{\bgamma T^2} \right) \left[ \kappa_{\rms,\rmu}^2 \tp_{\rmu}^{-1} + \kappa_{\rms,\rmv}^2 \tp_{\rmv}^{-1} + \kappa_{+,\rmu}^2 (1-p_0) + \kappa_{+,\rmv}^2 \tp_{\rmv} + \min(\tp_{\rmu}, \tp_{\rmv})^{-1}\right] \\
        &\lesssim \left( 1 + \frac{1}{\bgamma T^2} \right) \left[ (1 + \kappa_{\rms,\rmu}^2) \tp_{\rmu}^{-1} + \kappa_{+,\rmu}^2 (1-p_0) + (1 + \kappa_{\rms,\rmv}^2) \tp_{\rmv}^{-1} + \kappa_{+,\rmv}^2 \tp_{\rmv} \right].
    \end{align*}
\end{proof}

%% file: divergence_lemma.tex
\section{Proof of the divergence lemma}\label{sec:divergence_lemma}

In this section we prove Lemma \ref{lem:divergence}, following the approach of \cite{eberleSpacetimeDivergenceLemmas2026,eberleConvergenceNonreversibleMarkov2025}. Let us briefly outline the main arguments. The space $L_0^2(\cX \times [0,T])$ will be decomposed into orthogonal blocks and the divergence equation solved separately on each block. We do not assume a discrete spectrum so we rely on the spectral theorem and functional calculus, see \cite[Chapter 12]{rudinFunctionalAnalysis1991} for a reference.

We consider first a "non-harmonic" case, for which the divergence equation is solved by direct inversion of a self-adjoint space-time operator. In the continuous case of \cite{eberleSpacetimeDivergenceLemmas2026}, the divergence equation is $f= \partial_t h - \cL g$, with $\cL$ the generator of a Markov process. The idea is to impose $h = \partial_t g$, leading to the equation $f =( \partial_{tt} - \cL )g$, and invert the self-adjoint operator $(\partial_{tt} - \cL )g$ with Neumann boundary conditions to directly obtain $h(0) = \partial_t g(0) =0$ and $h(T) = \partial_t g(T) =0$. The Dirichlet boundary conditions for $g$ follow from imposing $f$ to be orthogonal to a certain harmonic subspace. We will use here similar ideas, with one little twist, in that the time operator $\partial_t$ acting on $h$ is in our case replaced by $\bar{P} - K^{\flat}$, which also involves a spatial component.

For the remaining cases, observe that $g$ is obtained from $f$ and $h$ by inversion of the operator $I-\bar{P}^2$, which can be costly. The main idea is thus to have $h$ compensate for this inversion. As a simple attempt, we could try imposing $g \equiv 0$ and set $h = (\bar{P} - K^{\flat})^{-1}f$. Lemma \ref{lem:primitive} below will show this inversion typically costs a factor $T$. This motivates the consideration of two subcases, based on the spectral decomposition of $\bar{P}$. Replacing formally $\bar{P}$ by a spectral value $\alpha \in \Spec(\bar{P})$, the bound on $h$ required by Lemma \ref{lem:divergence} becomes of constant order if $\sqrt{1-\alpha^2} \, T = O(1)$. We thus distinguish the "low-mode" case, where $\sqrt{1-\alpha^2} \leq \beta / T$ and for which we can use the previous arguments, and the high-mode case, where $\sqrt{1-\alpha^2} > \beta /T$, for which inversion of $I-\bar{P}^2$ becomes more affordable and more weight can be given to $g$. This is the high-level picture of the proof. 

\subsection{Restricting to non-negative spectrum}\label{subsec:periodicity}
    The discrete-time setting brings additional difficulties arising from periodicity and negative values in the spectrum of $\bar{P}$. 
    We start with a simple observation that will allow us to reduce to considering only the non-negative part of the spectrum. Given a space-time function $f \in L_0^2(\cX \times [0,T])$, define
    \begin{equation*}
        \bar{f}(t,x) := \II_{(- \infty, 0)}(\bar{P}) (-1)^t f(t,x) + \II_{[0,+\infty)}(\bar{P}) f(t,x).
    \end{equation*}
    where the orthogonal projections $\II_{(- \infty, 0)}(\bar{P}), \II_{[0,+\infty)}(\bar{P})$ are defined by functional calculus.    
    Since $K^{\flat}$ commute with $\bar{P}$, it also commutes with these projections. Therefore $f \mapsto \bar{f}$ defines a linear involution, and for all $f \in \Ran(\II_{(-\infty,0)}(\bar{P}))$ we have the identity:
    \begin{equation*}
        \overline{K^{\flat} f} = - K^{\flat} \bar{f},
    \end{equation*}
    For such $f$ we also have $\bar{P} f = - \abs{\bar{P}}f$. Thus by applying this involution to the divergence equation \eqref{eq:divergence_equation}, if $f,g,h \in \Ran(\II_{(-\infty,0)}(\bar{P}))$ the latter is equivalent to
    \begin{equation*}
        \bar{f} = (I-\bar{P}^2) \bar{g} +(\abs{\bar{P}} - K^{\flat}) (-\bar{h}),
    \end{equation*}
    i.e. $\bar{f}, \bar{g}, - \bar{h}$ satisfy a divergence equation similar to \eqref{eq:divergence_equation} where $\bar{P}$ has been replaced with its absolute value.  Clearly, $g,h$ satisfy the Dirichlet boundary conditions if and only if $\bar{g}, - \bar{h}$ satisfy the Dirichlet boundary conditions. Finally, we can check that the quantities we need to bound in Lemma \ref{lem:divergence} are preserved by the involution: since $\norm{(I-\bar{P}^2) g}$, $\cE_{\bar{P}^2(h,h)}$ are timewise spatial norms summed over time, they are not affected by a multiplication by $-(1)^t$. For the third quantity notice that for all $g \in \Ran(\II_{(-\infty,0)}(\bar{P}))$, $(\bar{P} - K^{\flat}) \overline{g}= - \overline{(\abs{\bar{P}} - K^{\flat}) g}$ by what precedes. Now since time-integrated norms are not affected by the involution as we just argued, this implies that
    \begin{align*}
        \cE_{\bar{P}^2}((\bar{P} - K^{\flat}) \bar{g}, (\bar{P}-K^{\flat}) \bar{g}) &= \cE_{\bar{P}^2}(\overline{(\abs{\bar{P}} - K^{\flat}) g}, \overline{(\abs{\bar{P}}-K^{\flat}) g}) = \cE_{\bar{P}_2}((\abs{\bar{P}} - K^{\flat}) g, (\abs{\bar{P}}-K^{\flat}) g).
    \end{align*}
    As a result, the conclusion of Lemma \ref{lem:divergence} is left invariant by the change of variable $(f,g,h, \bar{P}) \mapsto (\bar{f}, \bar{g}, \sgn(\bar{P}) \bar{h}, \abs{\bar{P}})$, taking by convention that here $\sgn(0) =1$. Up to this transform, we can thus without loss of generality restrict to the non-negative part of the spectrum. In the sequel, we thus suppose that
    \begin{equation}\label{eq:non_periodic_assumption}
        f \in \Ran(\II_{[0, +\infty)}(\bar{P})).
    \end{equation}

\subsection{Non-harmonic case}

For the first case we try solving the divergence equation by the direct inversion of a space-time operator. The boundary conditions will impose $f$ to be orthogonal to a subspace of space-time harmonic functions, hence the "non-harmonic" case. 

Consider the change of variable:
\begin{equation*}
    u : = (I+\bar{P})g - h.
\end{equation*}
As $I- \bar{P}^2 = (I - \bar{P})(I+\bar{P})$, the divergence equation \eqref{eq:divergence_equation} rewrites in terms of $u$ as
\begin{equation}\label{eq:simplified_divergence}
    f = (I- \bar{P}) u + (I - K^{\flat}) h
\end{equation}
We thus solve $\eqref{eq:simplified_divergence}$ in $u,h$ and set $g := (I+\bar{P})^{-1}(u+h)$. This inversion will be without consequence as a result of the positive spectrum assumption \eqref{eq:non_periodic_assumption}. Then following \cite{eberleSpacetimeDivergenceLemmas2026} we can aim to solve \eqref{eq:simplified_divergence} by setting $h := (I - K) u$ and obtain $u$ by inversion of a space-time operator. We now identify the subspace of space-time harmonic functions that will give the right boundary conditions. Let
\begin{equation}
    \bH := \{  u \in L_0^2(\cX \times [0,T+1], \bmu \otimes \lambda) \, | \, \left[ I-\bar{P} + (I-K^{\flat})(I-K) \right] u = 0 \text{ on } [1,T] \}.
\end{equation}
and write $\bH_{| \, [1,T]}$ for the subset of $L^2(\cX \times [1,T], \bmu \otimes \lambda)$ induced by restriction to $[1,T]$. Let us justify this will cover all cases. For $u \in \bH$, the harmonicity gives that
\begin{equation*}
    u(0) = (3 I - \bar{P})u(1) - u(2), \quad \text{and} \quad u(T+1) = (3 I - \bar{P})u(T) - u(T-1).
\end{equation*}
Therefore the boundary values of $u$ on $\{0,T+1\}$ are completely determined by the interior values on $\{1, \ldots, T\}$, and since $\bar{P}$ is bounded by $1$ we have
\begin{equation}\label{eq:harmonic_restriction_bound}
    \norm{u}_{\bmu, [0,T+1]} \leq 6 \norm{u}_{\bmu, [1,T]}.
\end{equation}
This implies in particular that the restriction map $u \mapsto u_{| \, [1,T]}$ from $\bH$ to $L^2(\cX \times [1,T])$ is bounded below, thus has closed range, which implies the orthogonal decomposition
\begin{equation}\label{eq:divergence_orthogonal_decomposition}
    L_0^2(\cX \times [1,T], \bmu \otimes \lambda) = \bH_{| \, [1,T]} \oplus (\bH_{| \, [1,T]})^{\perp}.
\end{equation}

\begin{lemma}\label{lem:non_harmonic_divergence}
    Suppose $f \in (\bH_{| \, [1,T]})^{\perp} \cap \Ran(\II_{[0, +\infty)}(\bar{P}))$. Then the conclusion of Lemma \ref{lem:divergence} holds with constant
    \begin{equation*}
        C_{\mathrm{div}} = C_{\bH^{\perp}} := 10.
    \end{equation*}
\end{lemma}

\begin{proof}
    The set $L^2(\cX \times [1,T])$ identifies with the set of functions satisfying Neumann boundary conditions:
    \begin{equation}\label{eq:neumann_boundary}
        \cD := \{u \in L_0^2(\cX \times [0,T+1], \bmu \otimes \lambda) \, | \, (I - K) u(0) = (I - K) u(T) \equiv 0\}.
    \end{equation}
    Note that the boundary conditions simply require $u(0) \equiv u(1)$ and $u(T) \equiv u(T+1)$, so the boundary values on $\{0,T+1\}$ are completely determined by the interior values and $\bracket{\cdot, \cdot}_{[1,T]}$ is a genuine inner product on $\cD$. Consider the operator $-\cL$ on $\cD$ given by
    \begin{equation}
        -\cL := I - \bar{P} + (I-K^{\flat})(I-K)
    \end{equation}
    The summation by parts formula \eqref{eq:SBP_dirichlet} shows that for all $u \in \cD$ we have
    \begin{equation*}
        \bracket{(I-K^{\flat})(I-K) u, u}_{\bmu, [1,T]} = \norm{(I - K) u}_{\bmu, [1,T]}^2.
    \end{equation*}
    Thus we see that $-\cL$ is a self-adjoint, non-negative operator. Assumption \ref{hyp:barP_sym_PI} implies it has a spectral gap
\begin{equation*}
    \bracket{-\cL u, u}_{\bmu, [1,T]} \geq \frac{\bgamma}{2} \norm{u}_{\bmu, [1,T]}^2
\end{equation*}
(since $\bgamma$ is the spectral gap of $\bar{P}^2$, and $I - \bar{P} \succeq \frac{1}{2}(I- \bar{P}^2)$).
Thus $\cL$ is invertible and we can set
\begin{equation*}
    u = (-\cL)^{-1}f, \quad h := (I-K) u \quad \text{and} \quad g = (I+\bar{P})^{-1}(u+h).
\end{equation*}
Then \eqref{eq:simplified_divergence}, \eqref{eq:divergence_equation} are satisfied by construction and the Dirichlet boundary conditions for $h$ are an immediate consequence of \eqref{eq:neumann_boundary}. Since $(I+\bar{P})^{-1}$ applies pointwise in $t$, $g$ satisfies the Dirichlet boundary conditions if and only if $u$ does. We show this thanks to the following computation: for any $v \in \bH$, since $f \in (\bH_{| \, [1,T]})^{\perp}$ we have
\begin{align*}
    \bracket{f, v}_{\bmu, [1,T]} = 0 &= \bracket{(I-\bar{P})u + (I-K^{\flat})(I-K) u, v}_{\bmu, [1,T]} \\
    &= \bracket{u, (I-\bar{P}) v}_{\bmu, [1,T]} + \bracket{(I-K)u, (I-K)v}_{\bmu, [1,T]} \\
    &= \bracket{u, -\cL v}_{\bmu, [1,T]} - \bracket{u(T), (I-K)v(T)}_{\bmu} + \bracket{u(0), (I-K)v(0)} \\
    &= - \bracket{u(T), (I-K)v(T)}_{\bmu} + \bracket{u(0), (I-K)v(0)}.
\end{align*}
Here the second line used the summation by parts formula \eqref{eq:SBP} with the Neumann boundary conditions, the third line used the summation by parts again, and the last line the fact that $\cL v = 0$ as $v \in \bH$. Thus the boundary conditions are established for $u$ and $g$ if we can show that the linear map $v \mapsto \left((I-K)v(0), (I-K)v(T)\right)$ is surjective from $\bH$ to $L_0^2(\cX)^2$. This amounts to proving that for all $a,b \in L_0^2(\cX)$, the linear equation
\begin{equation*}
   \left( \begin{smallmatrix}
        2 I - \bar{P}  & -I & 0 & & \\
        -I & 3 I - \bar{P} & -I & & \\
        & \ddots & \ddots & \ddots & \\
        & & -I & 3 I - \bar{P} & -I \\
        & & & -I & 2 I - \bar{P}
    \end{smallmatrix} \right) v = \left( \begin{smallmatrix}
        a \\ 0 \\ \vdots \\ \\ -b
    \end{smallmatrix}\right)
\end{equation*}
admits a solution $v \in L_0^2(\cX \times [1,T])$. Letting $A$ denote the operator-valued matrix on the left hand side, one checks that for all $v \in L_0^2(\cX \times [1,T])$,
\begin{equation*}
    \bracket{A v, v}_{[1,T]} = \sum_{t=1}^{T} \bracket{(I-\bar{P})v_t,v_t} + \sum_{t=1}^{T-1} \norm{v_{t+1} - v_{t}}_{\bmu}^2
\end{equation*}
From the Poincar\'{e} inequality for $\bar{P}$, this shows that the self-adjoint operator $A$ is coercive and thus invertible, proving the boundary conditions for $u$ and $g$. 

\medskip

Let us now establish the bounds on operator norms. We start with bounding $\norm{(I-\bar{P}^2) g}_{\bmu, [1,T]}$. By the definition of $g$ and $h$ we have
\begin{align*}
    \norm{(I-\bar{P}^2) g}_{\bmu, [1,T]} &= \norm{(I-\bar{P}^2) (I+\bar{P})^{-1} (u+h)}_{\bmu, [1,T]} \\
    &= \norm{(I-\bar{P})(u+h)}_{\bmu, [1,T]} .
\end{align*}
Since the operators $(I-\bar{P})$ and $I - K$ commute, we can bound
\begin{equation*}
    \norm{(I-\bar{P}) (u+h)}_{\bmu, [1,T]} = \norm{(2I-K) (I-\bar{P}) u}_{\bmu, [1,T]} \leq 3 \norm{(I-\bar{P})u}_{\bmu, [1,T]}.
\end{equation*}
Now $u = (-\cL)^{-1} f$ and $(I-\bar{P}) \preceq - \cL$, so $\norm{(I-\bar{P})u}_{\bmu, [1,T]} \leq \norm{f}_{\bmu, [1,T]}$ and in total
\begin{equation}\label{eq:non_harmonic_final_bound_g}
    \norm{(I-\bar{P}^2) g}_{\bmu, [1,T]} = \norm{(I-\bar{P})(u+h)}_{\bmu, [1,T]}  \leq 3 \norm{f}_{\bmu, [1,T]}.
\end{equation}
To bound $\cE_{\bar{P}^2, [1,T]}(h,h)^{1/2}$, we use that $(I-\bar{P}^2) = (I+\bar{P}) ((I-\bar{P})) \preceq  2 (I-\bar{P})$ and thus $\cE_{\bar{P}^2, [1,T]}(h,h) \leq 2 \cE_{\bar{P}, [1,T]}(h,h)$.  Then as a consequence that $I-K$ and $(I-\bar{P})$ commute we can bound $4 (I-\bar{P})(I-K)^{\dag}(I-K) \preceq (-\cL)^2$ hence
\begin{align*}
    \cE_{\bar{P}, [1,T]}(h,h)^{1/2} &= \bracket{(I-\bar{P}) (I-K)u, (I-K)u}^{1/2}_{\bmu, [1,T]} \\
    &= \bracket{(I-\bar{P}) (I-K)^{\dag} (I-K)u, u}^{1/2}_{\bmu, [1,T]}\\
    &\leq \frac{1}{2} \norm{- \cL u}_{\bmu, [1,T]} \\
    &= \frac{1}{2} \norm{f}_{\bmu, [1,T]}
\end{align*}
and thus
\begin{equation}\label{eq:non_harmonic_final_bound_h}
    \cE_{\bar{P}^2, [1,T]}(h,h)^{1/2} \leq \frac{1}{\sqrt{2}} \norm{f}_{\bmu, [1,T]}.
\end{equation}
Finally to bound $\cE_{\bar{P}^2, [1,T]}((\bar{P}-K^{\flat})g,(\bar{P}-K^{\flat})g)^{1/2}$, since $(I-\bar{P}^2) (I+\bar{P})^{-1} = (I-\bar{P})$ and $(I+\bar{P})^{-1} \preceq I$ on \eqref{eq:non_periodic_assumption}, this is
\begin{align*}
    &\bracket{(I+\bar{P})^{-1/2}(I-\bar{P})(\bar{P}-K^{\flat})(u+h), (I+\bar{P})^{-1/2}(\bar{P}-K^{\flat})(u+h)}^{1/2}_{\bmu, [1,T]} \\
    &\qquad \leq \norm{(I-\bar{P})^{1/2} (\bar{P}-K^{\flat})(u+h)}.
\end{align*}
Then by triangle inequality, decomposing $\bar{P}-K^{\flat} = I - K^{\flat} - (I- \bar{P})$ we can bound
\begin{align*}
    \norm{(I-\bar{P})^{1/2} (\bar{P}-K^{\flat})(u+h)} &\leq \sqrt{2} \norm{(I-\bar{P})(u+h)}_{\bmu, [1,T]} + \norm{(I-K^{\flat})(I-\bar{P})^{1/2}h}_{\bmu, [1,T]} \\
    &\qquad + \norm{(I-\bar{P})^{1/2}(I-K^{\flat})u}_{\bmu, [1,T]}
\end{align*}
The first term $\norm{(I-\bar{P})(u+h)}_{\bmu, [1,T]}$ was bounded above by \eqref{eq:non_harmonic_final_bound_g}. On the other hand,
\begin{align*}
    \norm{(I-K^{\flat})(I-\bar{P})^{1/2}h}_{\bmu, [1,T]} &\leq 2 \norm{(I-\bar{P})^{1/2}h}_{\bmu, [1,T]} \\
    &= 2 \cE_{\bar{P}, [1,T]}(h,h)^{1/2} \\
    &\leq \sqrt{2} \norm{f}_{\bmu, [1,T]}
\end{align*}
by \eqref{eq:non_harmonic_final_bound_h}. Finally, since $u$ and $h$ satisfy Dirichlet boundary conditions, reindexing the time indices gives
    \begin{align*}
    \norm{(I-\bar{P})^{1/2}(I-K^{\flat})u}_{\bmu, [1,T]} &= \norm{(I-\bar{P})^{1/2}(I-K)u}_{\bmu, [0,T-1]} \\
    &= \cE_{\bar{P}, [0,T-1]}(h,h)^{1/2} \\
    &= \cE_{\bar{P}, [1,T]}(h,h)^{1/2} \\
    &\leq \frac{1}{\sqrt{2}} \norm{f}_{\bmu, [1,T]}.
\end{align*}
All in all we obtain
\begin{equation*}
    \cE_{\bar{P}^2, [1,T]}(\bar{P}-K^{\flat})g,((\bar{P}-K^{\flat})g)^{1/2} \leq 10 \norm{f}_{\bmu, [1,T]}.
\end{equation*}
\end{proof}

\subsection{Functional calculus for the harmonic case}

By the orthogonal decomposition \eqref{eq:divergence_orthogonal_decomposition}, it remains to solve the divergence equation on the subspace $\bH_{| \, [1,T]}$. That case will rely the spectral decomposition of $\bar{P}$. If $e$ was an eigenvector of $\bar{P}$ with eigenvalue $\alpha$, the divergence equation restricted to $\Span(e)$ would amount to solving the finite dimensional linear equation 
\begin{equation*}
    f_{\alpha} = (1 - \alpha^2) g_{\alpha} + (\alpha - K^{\flat}) h_{\alpha}.
\end{equation*}
where here $f_{\alpha} \in \bR^{[1,T]}$, $g_{\alpha}, h_{\alpha} \in \bR^{[0,T]}$ are finite-dimensional vectors. Since we do not assume a discrete spectrum, we use functional calculus in place of an eigendecomposition, but the idea remains to reduce to a family of finite dimensional equations as above. We will solve these equations in the two next sections, distinguishing between the low mode and high mode case, giving the following lemma. 

\begin{lemma}\label{lem:modal_divergence}
    There exist $0 < C_{\bH} \lesssim 1 + \frac{1}{T \sqrt{\bar{\gamma}}}$ and bounded Borel matrix-valued maps $A,B: \Spec(\bar{P}) \rightarrow \bR^{[0,T] \times [0,T+1]}$ such that the following holds. 
    For all $\alpha \in \Spec(\bar{P}) \cap [0,1)$, for all $f \in \bR^{[0,T+1]}$ such that 
    \begin{equation*}
        \left[ (1-\alpha)I + (I-K^{\flat})(I-K) \right] f = 0 \text{ on } [1,T]
    \end{equation*}
    the sequences $g_{\alpha,f}:= A(\alpha) f$, $h_{\alpha,f} := B(\alpha)f$ satisfy:
    \begin{equation}\label{eq:modal_divergence_equation}
    f = (1 - \alpha^2) g_{\alpha,f} + (\alpha - K^{\flat}) h_{\alpha,f} \qquad \text{on $[1,T]$}
    \end{equation}
    with boundary conditions $g_{\alpha,f}(0) = g_{\alpha,f}(T) = 0$, $h_{\alpha,f}(0) = h_{\alpha,f}(T) = 0$, and
\begin{enumerate}[label=(\roman*)]
    \item $(1-\alpha^2) \norm{g_{\alpha,f}}_{[1,T]} \leq C_{\bH} \norm{f}_{[1,T]}$, 
    \item $\sqrt{1 - \alpha^2} \norm{(\alpha - K^{\flat}) g_{\alpha,f}}_{[1,T]} \leq C_{\bH} \norm{f}_{[1,T]}$; 
    \item $\sqrt{1-\alpha^2} \norm{h_{\alpha,f}}_{[1,T]} \leq C_{\bH} \norm{f}_{[1,T]}$. 
\end{enumerate}
\end{lemma}

Let us now show how these solutions can be combined to give solutions to the original divergence equation.

\begin{proof}[Proof of the divergence lemma (Lemma \ref{lem:divergence})]
    The proof is mostly about showing that Lemma \ref{lem:modal_divergence} provides solutions to the divergence lemma in the case $f \in \bH_{| \, [1,T]} \cap \Ran(\II_{[0, +\infty)}(\bar{P}))$ with the constant $C_{div}$ given by the constant $C_{\bH}$ of the lemma. If we can show this, the divergence lemma follows. Indeed Lemma \ref{lem:non_harmonic_divergence} gives a solution to the divergence lemma for $f \in (\bH_{| \, [1,T]})^{\perp} \cap \Ran(\II_{[0, +\infty)}(\bar{P}))$ with constant $C_{\bH^{\perp}}$. Thus by the orthogonal decomposition \eqref{eq:divergence_orthogonal_decomposition}, we obtain global solutions for all $f \in \Ran(\II_{[0, +\infty)}(\bar{P}))$, with constant 
    \begin{equation*}
        C_{\mathrm{div}} = \sqrt{C_{\bH}^2 + C_{\bH^{\perp}}^2}.
    \end{equation*}
    Finally we argued in Section \ref{subsec:periodicity} how solutions for the negative part of the spectrum could be obtained from solutions on the positive part, with the same constant $C_{\mathrm{div}}$. Thus we obtain global solutions to the divergence equation.

    Let us now show how to obtain solutions for the harmonic case. We will identify finite dimensional linear operators with matrices. We start by extending functional calculus to vector and matrix valued maps. If the entries of a vector-valued map are all bounded Borel, then we can define vector-valued functional calculus by applying standard functional calculus to every entry. Given a matrix valued map $M: \Spec(\bar{P}) \rightarrow \bR^{m \times n}$ with bounded Borel entries, it in that sense that we define $M(\bar{P})$. For all $u \in L_0^2(\cX \times [1,n])$ we then have 
    \begin{equation}\label{eq:matrix_functional_calculus_bound}
        \norm{M(\bar{P}) u}_{\bmu, [m]} \leq \sup_{\alpha \in \Spec(\bar{P})} \norm{M(\alpha)} \norm{u}_{\bmu, [n]}.
    \end{equation} 
    Indeed writing $C := \sup_{\alpha \in \Spec(\bar{P})} \norm{M(\alpha)}$ we then have the p.s.d. inequality $M(\alpha)^{\top} M(\alpha) \preceq C^2 I$. The entries of the matrix $\left(C^2 I - M(\alpha)^{\top} M(\alpha)\right)^{1/2}$ being bounded Borel, we can thus apply functional calculus to this matrix and get the corresponding p.s.d. inequality with $\bar{P}$ in place of $\alpha$, which gives \eqref{eq:matrix_functional_calculus_bound}. 

    Let us move back to the divergence equation. Given $\alpha \in \Spec(\bar{P})$, let $H_{\alpha}: \bR^{[1,T] \times [0,T+1]}$ be the matrix defined by
    \begin{equation*}
        H_{\alpha}u(t) := (1-\alpha)u(t) + (I-K^{\flat})(I-K)u(t)
    \end{equation*}
    for all $t \in [1,T]$ and $u \in \bR^{[0,T+1]}$.
    Let $\Pi_{\alpha}$ be the orthogonal projection onto $\ker(H_\alpha)$ and $R \in \bR^{[1,T] \times [0,T+1]}$ be the restriction map. In what follows, we also suppose implicitly that operators in the right hand side of the equations are restricted to $[1,T]$. Equation \eqref{eq:modal_divergence_equation} can then be rewritten as: 
     \begin{equation*}
        R \Pi_{\alpha} f = (1 - \alpha^2) A(\alpha) \Pi_{\alpha} f + (\alpha - K^{\flat}) B(\alpha) \Pi_{\alpha} f.
    \end{equation*}
    Since this is valid for all $f \in \bR^{[0,T+1]}$, this gives the equality between matrices:
    \begin{equation*}
        R \Pi_{\alpha} = (1 - \alpha^2) A(\alpha) \Pi_{\alpha} + (\alpha - K^{\flat}) B(\alpha) \Pi_{\alpha}.
    \end{equation*}
    Write $\tA(\alpha) := A(\alpha) \Pi_{\alpha}$ and $\tB(\alpha) := B(\alpha) \Pi_{\alpha}$. We claim that the mapping $\alpha \mapsto \Pi_{\alpha}$ has bounded Borel entries, and that $\Pi_{\bar{P}}$ is exactly the orthogonal projection on the harmonic subspace $\bH$. Provided this claim holds, we can thus apply matrix valued function calculus and get the operator equality 
    \begin{equation*}
        R \Pi_{\bar{P}} = (I - \bar{P}^2) \tA(\bar{P}) + (\bar{P} - K^{\flat}) \tB(\bar{P}).
    \end{equation*}
    Now a function $f \in \bH_{| \, [1,T]}$ is by definition the restriction to $[1,T]$ of a function $\tf$ defined for times in $[0,T+1]$ and the claim gives $f = R \Pi_{\bar{P}} \tf$. Therefore applying the operator equality to $\tf$ gives:
    \begin{equation*}
       f = (I - \bar{P}^2) \tA(\bar{P}) \tf + (\bar{P} - K^{\flat}) \tB(\bar{P}) \tf.
    \end{equation*}
    Thus 
    \begin{equation*}
        g := \tA(\bar{P}) \tf, \qquad h := \tB(\bar{P}) \tf.
    \end{equation*}
    give a solution to the divergence equation \eqref{eq:divergence_equation}. We then check that $g,h$ satisfy Dirichlet boundary conditions. For the functions $g_{\alpha,u}= A(\alpha)u, h_{\alpha,u} = B(\alpha) u$ of Lemma \ref{lem:modal_divergence} this is equivalent to the fact that the rows of the matrices $A(\alpha), B(\alpha)$ corresponding to time indices $0,T$ are zero. The same holds for $\tA(\alpha), \tB(\alpha)$ hence by functional calculus the same also holds for $\tA(\bar{P}), \tB(\bar{P})$, and thus $g,h$ satisfy Dirichlet boundary conditions. Finally \eqref{eq:matrix_functional_calculus_bound} shows that the bounds for $g_{\alpha,u}, h_{\alpha,u}$ transfer to $g,h$. 
        
    It remains to prove the claim. Note that the map $\alpha \mapsto H_{\alpha}$ is bounded Borel, so we can apply functional calculus to $H_{\alpha}$. Its definition then shows that $\bH = \ker(H_{\bar{P}})$. 
    Furthermore as $H_{\alpha} u = 0$ defines a second-order recurrence equation, $\ker(H_\alpha)$ has dimension $2$ and $H_{\alpha}$ is surjective. Thus the orthogonal projection $\Pi_{\alpha}$ onto $\ker(H_\alpha)$ is explicitly given by 
    \begin{equation}\label{eq:projection_functional_calculus}  
        \Pi_{\alpha} = I - H_{\alpha}^{\top} (H_{\alpha} H_{\alpha}^{\top})^{-1} H_{\alpha}.
    \end{equation}
    This shows that the map $\alpha \mapsto \Pi_{\alpha}$ is bounded Borel. Then the relation
    \begin{equation*}
        H_{\alpha} \Pi_{\alpha} = 0 
    \end{equation*}
    and functional calculus imply that $H_{\bar P} \Pi_{\bar{P}} = 0$, showing in turn that $\Ran(\Pi_{\bar{P}}) \subset \ker H_{\bar P} = \bH$. Conversely applying functional calculus to \eqref{eq:projection_functional_calculus} shows that $\bH \subset \Ran(\Pi_{\bar{P}})$.
\end{proof}

We are thus left with proving the finite dimensional divergence equation of Lemma \ref{lem:modal_divergence}. The following lemma shows how to invert the operator $\alpha - K^{\flat}$. 

\begin{lemma}\label{lem:primitive}
Let $\alpha \in [0,1]$ and $f=(f(t))_{t=1}^{T}$. The unique sequence $u=(u(t))_{t=0}^{T}$ satisfying
        \begin{equation*}
            (\alpha - K^{\flat})u=f \qquad\text{on } \{1,\ldots,T\},
        \end{equation*}
        with right Dirichlet boundary condition $u(T) = 0$ is
        \begin{equation*}
            u(t) = - \sum_{s=t+1}^{T} \alpha^{s-t-1} f(s), \quad t=0,\ldots,T.
        \end{equation*}
        For all $m \in [0,T]$, we have
        \begin{equation*}
            \norm{u}_{[T-m,T]} \leq m \norm{f}_{[1,T]}
        \end{equation*}
        in particular 
        \begin{equation*}
            \norm{u}_{[0,T]} \leq T \norm{f}_{[1,T]}.
        \end{equation*}
\end{lemma}

\begin{proof}
    One easily checks that $u$ is a solution. Let us prove the bound, for $m \in [0,T]$. By Cauchy-Schwarz inequality and the fact that $\alpha \leq 1$:
    \begin{align*}
        \norm{u}_{[T-m,T]}^2 &= \sum_{t=T-m}^T \left( \sum_{s=t+1}^T \alpha_{s-t-1} f(s) \right)^2 \\
        &\leq \sum_{t=T-m}^T \left( \sum_{s=t+1}^T \alpha_{s-t-1} \right) \left( \sum_{s=t+1}^T \alpha_{s-t-1} f(s)^2 \right) \\
        &\leq \sum_{t=T-m}^T (T-t) \norm{f}_{[1,T]}^2 \\
        &= \frac{m(m+1)}{2} \norm{f}_{[1,T]}^2 \leq m^2 \norm{f}_{[1,T]}^2.
    \end{align*}
\end{proof}

\subsection{Low modes: $\sqrt{1-\alpha^2} \leq \frac{\beta}{T}$}

In this section we construct solutions to Lemma \ref{lem:modal_divergence} in the case $\sqrt{1-\alpha^2} \leq \frac{\beta}{T}$, for $\beta$ to be chosen later on, which we summarize in the following lemma. We won't need the harmonicity of $f$ \eqref{eq:harmonicity_f} here. 

\begin{lemma}\label{lem:harmonic_low}
    Let $f \in \bR^{[1,T]}$, $1 \leq \beta < T$ and $\alpha \in [0,1]$ such that $1-\alpha^2 \geq \bgamma > 0$ and $\sqrt{1-\alpha^2} \leq \frac{\beta}{T}$. Then the conclusion of Lemma \ref{lem:modal_divergence} holds with bound
    \begin{equation*}
        C_{\bH} = C_{\mathrm{low}} := \max \left\{ \beta \left(1 + \frac{\pi}{2} \exp \left(\frac{\beta^2 T}{2(T^2 - \beta^2)}\right) \right), \frac{\pi^2 }{2 T \sqrt{\bgamma}} \exp \left(\frac{\beta^2 T}{2(T^2 - \beta^2)}\right)\right\}.
    \end{equation*}
\end{lemma}

\begin{proof}
    Let  $f \in \bR^{[1,T]}$, $1 \leq \beta < T$ and $\alpha \in [0,1]$ such that $\sqrt{1-\alpha^2} \leq \frac{\beta}{T}$. 
    Consider first the case where $f$ satisfies
    \begin{equation}\label{eq:compatibility_condition}
    \sum_{s=1}^T \alpha^{s} f(s) = 0.
    \end{equation}
    Then Lemma \ref{lem:primitive} gives a sequence $u_{\alpha, f}$ satisfying $(\alpha - K^{\flat})u_{\alpha, f} = f$ with both Dirichlet boundary conditions $u_{\alpha, f}(0) = u_{\alpha, f}(T) = 0$. In that case we can simply set
    \begin{equation*}
        g_{\alpha,f} := 0, \qquad \text{and} \qquad h_{\alpha,f} := u_{\alpha, f}.
    \end{equation*}
    By construction $h_{\alpha,f} = B(\alpha) f$ with $B(\alpha) := (\alpha - K^{\flat})^{-1}$ and Lemma \ref{lem:primitive} shows this matrix is bounded Borel as a function of $\alpha$, since $\alpha \leq 1$. Combined with the low-mode assumption the lemma also gives the bound
    \begin{align*}
        \sqrt{1-\alpha^2} \norm{h_{\alpha,f}}_{[1,T]} &\leq T \sqrt{1-\alpha^2} \norm{f}_{[1,T]} \\
        &\leq \beta \norm{f}_{[1,T]}.
    \end{align*}

    Consider now the more general case where \eqref{eq:compatibility_condition} does not necessarily hold. Consider the sequence given by $\phi_\alpha(t) := \alpha^{-t} \sin \left( \frac{\pi t}{T}\right)$ for $t \in [0,T]$. It is well defined and bounded as by the low-mode assumption $\alpha \geq \sqrt{1 - \beta^2 / T^2} > 0$ is bounded away from $0$. Let
\begin{equation*}
    c_{\alpha} := \frac{\sum_{s=1}^{T} \alpha^{s} f(s)}{\sum_{s=1}^{T} \alpha^{s} \phi_{\alpha}(s)}.
\end{equation*}
Then $f$ can be split into $f - c_{\alpha} \phi_{\alpha}$ which satisfies \eqref{eq:compatibility_condition} and can thus be applied the results of the previous section, while $c_{\alpha} \phi_{\alpha}$ satisfies Dirichlet boundary conditions. We thus set
\begin{equation*}
    g_{\alpha,f}:= \frac{c_{\alpha} \phi_{\alpha}}{1-\alpha^2}, \qquad h_{\alpha,f} := (\alpha - K^{\flat})^{-1}(f - c_{\alpha} \phi_{\alpha}).
\end{equation*}
Since $c_{\alpha}$ is linear in $f$ the functions $g_{\alpha,f}, h_{\alpha,f}$ can be written respectively as $A(\alpha) f$ and $B(\alpha)f$. From the expressions of $c_{\alpha}, \phi_{\alpha}$ we see that $A({\alpha}), B(\alpha)$ are clearly continuous and bounded as functions of $\alpha$, thanks to $\alpha$ being bounded away from $0$. 

We now prove the bounds. For $h_{\alpha,f}$, Lemma \ref{lem:primitive} and the low-mode assumption give as above
\begin{equation*}
    \sqrt{1-\alpha^2} \norm{h_{\alpha,f}}_{[1,T]} \leq \beta \norm{f - c_{\alpha} \phi_{\alpha}}_{[1,T]}.
\end{equation*}
We thus bound $\phi_{\alpha}$ and $c_{\alpha}$. We have
\begin{align*}
    \norm{\phi_{\alpha}}_{[1,T]}^2 &= \sum_{s=1}^{T} \alpha^{-2s} \sin^2 \left( \frac{\pi s}{T}\right) \\
    &\leq \alpha^{-2T} \sum_{s=1}^{T} \sin^2 \left( \frac{\pi s}{T}\right) \\
    &= \frac{T \alpha^{-2T}}{2}.
\end{align*}
Using the low-mode assumption, we can bound
\begin{equation*}
    \alpha^{-2T} \leq (1-\beta^2/T^2)^{-T} \leq \exp \left(\frac{\beta^2 T}{T^2 - \beta^2}\right)
\end{equation*}
using the inequality $-\log (1-x) \leq x/(1-x)$ for $x \in [0,1)$. This gives all in all
\begin{equation*}
    \norm{\phi_{\alpha}}_{[1,T]} \leq \sqrt{\frac{T}{2}} \exp \left(\frac{\beta^2 T}{2(T^2 - \beta^2)}\right).
\end{equation*}
On the other hand, by Cauchy-Schwarz inequality the numerator of $c_{\alpha}$ is bounded by
\begin{equation*}
    \abs{\sum_{s=1}^{T} \alpha^{s} f(s)} \leq \norm{\alpha^{s}}_{[1,T]} \norm{f}_{[1,T]} \leq \sqrt{T} \norm{f}_{[1,T]}.
\end{equation*}
while the denominator is
\begin{align*}
    \sum_{s=1}^{T} \sin \left( \frac{\pi s}{T}\right) = \cot \left( \frac{\pi}{2T} \right) \geq \frac{\sqrt{2} T}{\pi}
\end{align*}
if $T \geq 2$, hence
\begin{equation*}
    \abs{c_{\alpha}} \leq \frac{\pi}{\sqrt{2 T}} \norm{f}_{[1,T]}.
\end{equation*}
We deduce the $h_{\alpha,f}$-estimate
\begin{align*}
    \sqrt{1-\alpha^2} \norm{h_{\alpha,f}}_{[1,T]} &\leq \beta \left(\norm{f}_{[1,T]} + \abs{c_{\alpha}} \norm{\phi_{\alpha}}_{[1,T]} \right) \\
    &\leq \beta \left(1 + \frac{\pi e^{\frac{\beta^2 T}{2(T^2 - \beta^2)}}}{2} \right) \norm{f}_{[1,T]}.
\end{align*}

For $g_{\alpha,f}$ we have
\begin{equation*}
    (1-\alpha^2) \norm{g_{\alpha,f}}_{[1,T]} = \norm{c_{\alpha} \phi_{\alpha}}_{[1,T]} \leq \frac{\pi e^{\frac{\beta^2 T}{2(T^2 - \beta^2)}}}{2} \norm{f}.
\end{equation*}
Finally we bound $\sqrt{1 - \alpha^2} \norm{(\alpha - K^{\flat}) g_{\alpha,f}}_{[1,T]} = \abs{c_{\alpha}} (1-\alpha^2)^{-1/2} \norm{(\alpha - K^{\flat})\phi_{\alpha}}_{[1,T]}$. We have
\begin{align*}
    (\alpha - K^{\flat})\phi_{\alpha} &= \alpha^{-(t-1)} \left( \sin \left( \frac{\pi t}{T}\right) - \sin \left( \frac{\pi (t-1)}{T}\right) \right) \\
    &= 2 \alpha^{-(t-1)} \sin \left( \frac{\pi}{2T} \right) \cos \left( \frac{\pi (2t-1)}{2T}\right)
\end{align*}
hence
\begin{align*}
    \norm{(\alpha - K^{\flat})\phi_{\alpha}}_{[1,T]}^2 &\leq 4 \alpha^{-2T} \sin^2 \left( \frac{\pi}{2T} \right) \sum_{t=1}^{T} \cos^2 \left( \frac{\pi (2t-1)}{2T}\right) \\
    &= 2 T \alpha^{-2T}\sin^2 \left( \frac{\pi}{2T} \right)
\end{align*}
after a little algebra. Therefore
\begin{equation*}
    \norm{(\alpha - K^{\flat})\phi_{\alpha}}_{[1,T]} \leq \frac{\pi e^{\frac{\beta^2 T}{2(T^2 - \beta^2)}}}{\sqrt{2 T}}.
\end{equation*}
and
\begin{align*}
    \sqrt{1 - \alpha^2} \norm{(\alpha - K^{\flat}) g_{\alpha,f}}_{[1,T]} \leq \frac{\pi^2 e^{\frac{\beta^2 T}{2(T^2 - \beta^2)}}}{2 T \sqrt{1-\alpha^2}} \norm{f} .
\end{align*}
Finally we use the spectral gap to lower bound $1-\alpha^2 \geq \bgamma$ independently of $\alpha$. 
\end{proof}

\subsection{High modes: $\sqrt{1-\alpha^2} > \frac{\beta}{T}$}\label{subsec:high_modes}

In this section we consider the complementary case $\sqrt{1-\alpha^2} > \frac{\beta}{T}$, summarized in the following lemma. 

\begin{lemma}\label{lem:harmonic_high}
    Let $f \in \bR^{[0,T+1]}$, $1 < \beta < 2$ and $\alpha \in [0,1]$ such that $\sqrt{1-\alpha^2} > \frac{\beta}{T}$. Suppose that 
    \begin{equation}\label{eq:harmonicity_f}
         \left[ (1-\alpha)I + (I-K^{\flat})(I-K) \right] f = 0 \text{ on } [1,T].
    \end{equation}
    Then the conclusion of Lemma \ref{lem:modal_divergence} holds with bound
    \begin{equation*}
        C_{\bH} = C_{\mathrm{high}} \lesssim  \frac{1}{\beta -1}.
    \end{equation*}
\end{lemma}

\begin{proof}[Proof of Lemma \ref{lem:modal_divergence}]
    Combining Lemmas \ref{lem:harmonic_low} and \ref{lem:harmonic_high} together gives the result, with 
    \begin{align*}
        C_{\bH} &= \max(C_{\mathrm{low}},C_{\mathrm{high}}) \\
         &\lesssim \max \left\{\beta \left(1 + \frac{\pi}{2} \exp \left(\frac{\beta^2 T}{2(T^2 - \beta^2)}\right) \right), \frac{\pi^2 }{2 T \sqrt{\bgamma}} \exp \left(\frac{\beta^2 T}{2(T^2 - \beta^2)}\right), \frac{1}{\beta -1}\right\}.
    \end{align*}
    Now take for instance $\beta := 3/2$, to obtain
    \begin{equation*}
       C_{\bH} \lesssim 1 + \frac{1}{T \sqrt{\bar{\gamma}}}.
    \end{equation*}
\end{proof}

We start with a technical lemma.

\begin{lemma}\label{lem:harmonic_derivative}
    Let $\alpha \in [0,1)$ and $u \in \bR^{[0,T+1]}$. Suppose that 
    \begin{equation*}
         \left[ (1-\alpha)I + (I-K^{\flat})(I-K) \right] u = 0 \text{ on } [1,T]
    \end{equation*}
    Then
    \begin{equation*}
        \norm{(I-K^{\flat}) u}_{[1,T+1]} \leq \left(3 \sqrt{1-\alpha} + \frac{9}{T} \right)\norm{u}_{[1,T]}.
    \end{equation*}
\end{lemma}

\begin{proof}
    Let $\alpha \in [0,1)$ and $u \in \bR^{[0,T+1]}$ as in the statement. The harmonicity equation reduces to the second-order finite difference equation
    \begin{equation}\label{eq:high_harmonic_equation}
     \forall t \in [1,T]; \qquad u(t+1) - (3 - \alpha) u(t) + u(t-1) = 0.
\end{equation}
    The roots of the characteristic polynomial $X^2 - (3-\alpha)X + 1$ are real inverses of each other and can thus be written as $e^{\lambda}$, $e^{-\lambda}$ for some $\lambda \in \bR_+$. More specifically we have that
    \begin{equation}
        2 \cosh(\lambda) = 3 - \alpha
    \end{equation}
    and using the inequalities $\frac{x^2}{2} \leq \cosh x - 1 \leq \frac{3 x^2}{4}$ if $\cosh x \leq 3$ we deduce that
    \begin{equation}\label{eq:bound_lambda_k}
        \sqrt{\frac{2(1-\alpha)}{3}} \leq \lambda \leq \sqrt{1-\alpha}.
    \end{equation}
    We can then write $u(t) = a \cosh \left( \lambda \left(t - \frac{T+1}{2} \right) \right) + b \sinh \left( \lambda \left(t - \frac{T+1}{2}\right) \right)$ for some constants $a, b$. Let $\mathrm{ch},\mathrm{sh}$ denote these $\cosh$ and $\sinh$ component. This parametrization is convenient as $\mathrm{ch}, \mathrm{sh}$ are respectively symmetric and antisymmetric with respect to the involution $t \mapsto T+1 - t$, which also preserves the interval $[1,T]$, so that $\mathrm{ch}, \mathrm{sh}$ are also orthogonal with respect to $\bracket{\cdot, \cdot}_{[1,T]}$. Then we also have that
    \begin{align*}
        (I - K^{\flat}) \mathrm{ch} (t) &= 2 \sinh \left( \frac{\lambda}{2} \right) \sinh \left( \lambda \left(t - 1 - \frac{T}{2}\right) \right) \\
         (I - K^{\flat}) \mathrm{sh} (t) &= 2 \sinh \left( \frac{\lambda}{2} \right) \cosh \left( \lambda \left(t - 1 - \frac{T}{2}\right) \right).
    \end{align*}
    These are respectively antisymmetric and symmetric with respect to the involution $t \mapsto T + 2 - t$, which preserves the interval $[1,T+1]$, and so are also orthogonal with respect to the inner product $\bracket{\cdot, \cdot}_{[1,T+1]}$. This shows that $\mathrm{ch}, \mathrm{sh}$ are also orthogonal with respect to $\bracket{(I-K^{\flat})\cdot, (I-K^{\flat})\cdot}_{[1,T+1]}$. Consequently if we can prove the result for both $\mathrm{ch} , \mathrm{sh}$ then it will extend to general combinations by orthogonality.
    Using the identities $\cosh^2(x) = \frac{1}{2}\left(\cosh(2x) + 1\right)$ $\sinh^2(x) = \frac{1}{2}\left(\cosh(2x) - 1\right)$, we can compute
    \begin{align*}
        \norm{\mathrm{ch}}_{[1,T]}^2 &= \frac{1}{2} \left( \frac{\sinh \left( \lambda T \right)}{\sinh(\lambda)} + T\right) \\
        \norm{\mathrm{sh}}_{[1,T]}^2 &= \frac{1}{2} \left( \frac{\sinh \left( \lambda T \right)}{\sinh(\lambda)} - T\right) \\
        \norm{(I-K^{\flat}) \mathrm{ch}}_{[1,T+1]}^2 &= 2 \sinh^2 \left( \frac{\lambda}{2} \right) \left(\frac{\sinh \left( \lambda (T+1) \right)}{\sinh(\lambda)} - T-1 \right) \\
        \norm{(I-K^{\flat}) \mathrm{sh}}_{[1,T+1]}^2 &= 2 \sinh^2 \left( \frac{\lambda}{2} \right) \left(\frac{\sinh \left( \lambda (T+1) \right)}{\sinh(\lambda)} + T+1 \right).
    \end{align*}
    We can then bound
    \begin{align*}
        \frac{\norm{(I-K^{\flat}) \mathrm{ch}}_{[1,T+1]}^2}{\norm{\mathrm{ch}}_{[1,T]}^2} &\leq 4 \sinh^2 \left( \frac{\lambda}{2} \right) \frac{\sinh \left( \lambda (T+1) \right)}{\sinh \left( \lambda T\right)} \\
        &\leq 8 \sinh^2 \left( \frac{\lambda}{2} \right) \cosh(\lambda) \\
        &= (3 - \alpha) (1-\alpha) \\
        &\leq 3 \left(1-\alpha\right).
    \end{align*}
    and similarly
    \begin{align*}
        \frac{\norm{(I-K^{\flat}) \mathrm{sh}}_{[1,T+1]}^2}{\norm{\mathrm{sh}}_{[1,T]}^2} &\leq 4 \sinh^2 \left( \frac{\lambda}{2} \right) \frac{\sinh \left( \lambda (T+1) \right)}{\sinh \left( \lambda T\right)} \frac{1 + \frac{(T+1) \sinh(\lambda)}{\sinh \left( \lambda (T+1) \right)}}{1 - \frac{T \sinh(\lambda)}{\sinh \left( \lambda T \right)}} \\
        &\leq 3 \left(1-\alpha\right) \frac{1 + \frac{(T+1) \sinh(\lambda)}{\sinh \left( \lambda (T+1) \right)}}{1 - \frac{T \sinh(\lambda)}{\sinh \left( \lambda T \right)}}.
    \end{align*}
    Let $\xi(t) := \frac{\sinh(\lambda t)}{\sinh(\lambda) t}$. Using that $x \mapsto \frac{\sinh x}{x}$ is increasing on $\bR_+$, we can bound $\xi(T+1) \geq \xi(T)$ and
    \begin{equation*}
        \xi(T) \geq \frac{\sinh(\lambda T)}{2 \sinh(\lambda T / 2)} = \cosh(\lambda T / 2).
    \end{equation*}
    Using that $x \mapsto \frac{x+1}{x-1}$ is decreasing on $(1,\infty)$, we deduce
    \begin{align*}
        \frac{1+\xi(T+1)^{-1}}{1-\xi(T)^{-1}} &\leq \frac{\xi(T)+1}{\xi(T)-1} \\
        &\leq \frac{\cosh(\lambda T / 2) + 1}{\cosh(\lambda T / 2) - 1} \\
        &=\coth \left(\frac{\lambda T}{4}\right)^2 \\
        &\leq 1 + \frac{16}{\lambda^2 T^2} \\
        &\leq 1 + \frac{24}{(1-\alpha) T^2}
    \end{align*}
    using \eqref{eq:bound_lambda_k}. Thus
    \begin{equation*}
        \frac{\norm{(I-K^{\flat}) \mathrm{sh}}_{[1,T+1]}^2}{\norm{\mathrm{sh}}_{[1,T]}^2} \leq 3(1-\alpha) + \frac{72}{T^2}.
    \end{equation*}
    This yields the result, bounding roughly $\sqrt{72}\leq 9$.
\end{proof}

\begin{proof}[Proof of Lemma \ref{lem:harmonic_high}]
    Let $1 < \beta < 2$, $\alpha \in [0,1)$ such that $\sqrt{1-\alpha^2} > \frac{\beta}{T}$ and let $f \in \bR^{[0,T+1]}$ satisfy \eqref{eq:harmonicity_f}. 
    Let
    \begin{equation*}
        \ell_{\alpha}:=\left\lceil (1-\alpha^2)^{-1/2}\right\rceil.
    \end{equation*}
    We choose a cutoff function $\chi_{\alpha}: [-1,\ldots,T] \to[0,1]$ as follows. Let
    \begin{equation*}
        m_{\alpha} := \min \left( \ell_{\alpha},  T-1 \right),
    \end{equation*}
    \begin{equation*}
        \phi(t) := \left\{ \begin{array}{l l}
            0 & \text{if $t \leq 0$} \\
            \frac{1}{2}(1-\cos(\pi t)) & \text{if $t \in (0,1)$} \\
            1 & \text{if $t \geq 1$}
        \end{array}\right.
    \end{equation*}
and consider $\chi_{\alpha}(t) := \phi \left(\frac{t-(T-1-m_{\alpha})}{m_{\alpha}}\right)$. The construction is made so that $1 \leq m_{\alpha} \leq T-1$, $\chi_{\alpha} \equiv 0$ on $[0, T-1-m_{\alpha}]$,
\begin{equation*}
    \chi_{\alpha}(T-1)=\chi_{\alpha}(T)=1,
\end{equation*}
and increases smoothly in between. By the mean value inequality, we have that
\begin{equation}\label{eq:mean_value_chi}
    \max_{t \in [0,T-1]} \abs{\chi_{\alpha}(t+1) - \chi_{\alpha}(t)} \leq \frac{2}{m_{\alpha}}
\end{equation}
as well as
\begin{equation}\label{eq:mean_value_chi_second_order}
    \max_{t \in [0,T-1]} \abs{(\chi_{\alpha}(t+1) - \chi_{\alpha}(t)) - (\chi_{\alpha}(t)- \chi_{\alpha}(t-1))} \leq \frac{5}{m_{\alpha}^2}.
\end{equation}
Note that by definition either $m_{\alpha}=\ell_{\alpha}$ and thus $m_{\alpha}^{-1} \leq \sqrt{1-\alpha^2}$, or $m_{\alpha}=T-1$, so by the high-mode assumption $\sqrt{1-\alpha^2} T > \beta$ we have in either case that
\begin{equation}\label{eq:bound_mk_inverse}
    m_{\alpha}^{-1} \leq \frac{\sqrt{1-\alpha^2}}{\beta - 1}
\end{equation}
for $\beta \leq 2$. Let $u_{\alpha} := (\alpha - K^{\flat})^{-1} f$ as given by Lemma \ref{lem:primitive}, with $u_{\alpha}(T) = 0$. Then define
\begin{equation*}
    h_{\alpha,f}(t) := \chi_{\alpha}(t) u_{\alpha}(t) + \chi_{\alpha}(T-1-t) \sum_{s=1}^t f(s),
\end{equation*}
for all $t \in [0,T]$,
\begin{equation*}
    \tf := f - (\alpha - K^{\flat})h_{\alpha,f} \quad \text{on $[1,T]$}, \quad \tf(0) := 0,
\end{equation*}
and
\begin{equation*}
    g_{\alpha,f}:= \frac{\tf}{1-\alpha^2}.
\end{equation*}
The divergence equation \eqref{eq:modal_divergence_equation} holds by construction. The functions $g_{\alpha,f}, h_{\alpha,f}$ are linear in $f$ and can again be written as $A(\alpha) f, B(\alpha) f$ for matrices $A(\alpha), B(\alpha)$. All the functions of $\alpha$ involved above are Borel measurable and bounded in the range $\alpha < \sqrt{1-\beta^2 / T^2} < 1$ given by the high mode assumption. We then check the boundary conditions.  Since $\chi_{\alpha}(-1) = \chi_{\alpha}(0)=u_{\alpha}(T) = 0$, the definition of $h_{\alpha,f}$ gives that $h_{\alpha,f}(0) = h_{\alpha,f}(T) =0$ and $h_{\alpha,f}(T-1) = u_{\alpha}(T-1) = - f(T)$. Thus we have
\begin{equation*}
    \left[(\alpha-K^{\flat}) h_{\alpha,f} \right](T) = - h_{\alpha,f}(T-1)  = f(T).
\end{equation*}
Therefore $\tf(0) = \tf(T) = 0$, and we deduce the boundary conditions for $g$.

It remains to prove the estimates.  Since the function $\chi_{\alpha}$ is bounded by $1$ and supported on $[T-1-m_{\alpha}, T]$, using Cauchy-Schwarz inequality as in Lemma \ref{lem:primitive} implies that
\begin{align*}
    \norm{h_{\alpha,f}}_{[1,T]} \leq (m_{\alpha}+1) \norm{f}_{[1,T]}
\end{align*}
and consequently
\begin{equation}\label{eq:high_h_bound} 
    \sqrt{1-\alpha^2} \norm{h_{\alpha,f}}_{[1,T]} \leq 3 \norm{f}_{[1,T]},
\end{equation}
using that \begin{equation*} 
    m_{\alpha} + 1 \leq \ell_{\alpha} + 1 \leq \frac{1}{\sqrt{1-\alpha^2}} + 2. 
\end{equation*}
We next estimate $\tf$. For any functions $\chi,u$ one has
\begin{equation}\label{eq:high_commutator_identity}
    (\alpha-K^{\flat})(\chi u)(t) = \chi(t)(\alpha-K^{\flat})u(t) + \left(\chi(t)-\chi(t-1)\right)u(t-1).
\end{equation}
Let us write
\begin{equation*}
    d_{\alpha}(t):=\chi_{\alpha}(t)-\chi_{\alpha}(t-1).
\end{equation*}
Applying the previous identity to $h_{\alpha,f}$ and using
\begin{equation*}
    (\alpha-K^{\flat})u_{\alpha}=f
\end{equation*}
thus gives
\begin{equation}\label{eq:tfk_expansion}
    \begin{aligned}
        \tf(t) &= \left(1-\chi_{\alpha}(t) - \chi_{\alpha}(T-1-t)\right)f(t)
    - d_{\alpha}(t) u_{\alpha}(t-1) \\
    &\qquad + (1-\alpha) \chi_{\alpha}(T-1-t) \sum_{s=1}^t f(s) + d_{\alpha}(T-t) \sum_{s=1}^{t-1} f(s).
    \end{aligned}
\end{equation}
Since $0\leq\chi_{\alpha}\leq1$, the first term is bounded by
$\norm{f}_{[1,T]}$. For the second and fourth terms, since $d_{\alpha}(t) = 0$ for $t < T - m_{\alpha}$, Cauchy-Schwarz inequality gives that for all $t \in [1,T]$
\begin{align*}
    \abs{-d_{\alpha}(t) u_{\alpha}(t-1) + d_{\alpha}(T-t) \sum_{s=1}^{t-1} f(s)}^2 &= \abs{d_{\alpha}(t)\sum_{s=t}^T \alpha^{s-t} f(s) + d_{\alpha}(T-t) \sum_{s=1}^{t-1} f(s)}^2 \\
    &\leq \left( d_{\alpha}(t)^2 (T-t+1) + d_{\alpha}(T-t)^2(t-1) \right) \norm{f}_{[1,T]}^2.
\end{align*}
Now $d_{\alpha}(t) = 0$ for $t < T-m_{\alpha}$ and $d_{\alpha}(T) =0$, hence by summing
\begin{align*}
    \norm{-d_{\alpha}(t) u_{\alpha}(t-1) + d_{\alpha}(T-t) \sum_{s=1}^{t-1} f(s)}_{[1,T]}^2 &\leq \left(\sum_{t=T-m_{\alpha}}^{T-1} d_{\alpha}(t)^2 (T-t+1) + \sum_{t=1}^{m_{\alpha}} d_{\alpha}(T-t)^2 (t-1) \right) \norm{f}_{[1,T]}^2 \\
    &=\left( \sum_{t=1}^{m_{\alpha}} 2 t d_{\alpha}(T-t)^2 \right)\norm{f}_{[1,T]}^2 \\
    &\leq 4 \left( \sum_{t=1}^{m_{\alpha}}  d_{\alpha}(T-t) \right)\norm{f}_{[1,T]}^2 \\
    &= 4 \norm{f}_{[1,T]}^2
\end{align*}
where the last inequality we have used \eqref{eq:mean_value_chi}. Finally the third term of \eqref{eq:tfk_expansion} is supported on $[1, m_{\alpha} -1]$, therefore by Cauchy-Schwarz inequality, 
\begin{align*}
    \norm{(1-\alpha) \chi_{\alpha}(T-1-t) \sum_{s=1}^t f(s)}_{[1,T]} &\leq (1-\alpha) (m_{\alpha} -1) \norm{f}_{[1,T]} \\
    &\leq \frac{1-\alpha}{\sqrt{1-\alpha^2}} \norm{f}_{[1,T]} \\
    &\leq \norm{f}_{[1,T]}.
\end{align*}
Consequently,
\begin{equation}\label{eq:high_residual_bound}
    \norm{\tf}_{[1,T]} \leq 4 \norm{f}_{[1,T]}.
\end{equation}
Since $(1-\alpha^2)g_{\alpha,f}=\tf$ this immediately gives
\begin{equation}\label{eq:high_L2g_bound}
    (1-\alpha^2) \norm{g_{\alpha,f}}_{[1,T]} \leq 4 \norm{f}_{[1,T]}.
\end{equation}
It remains to estimate
\begin{equation*}
    \sqrt{1-\alpha^2} \norm{(\alpha - K^{\flat}) g_{\alpha,f}}_{[1,T]}
    = \frac{1}{ \sqrt{1-\alpha^2}} \norm{(\alpha-K^{\flat})\tf}_{[1,T]}.
\end{equation*}
This is the only point where we will use the harmonicity of $f$ \eqref{eq:harmonicity_f}. By triangle inequality and Lemma \ref{lem:harmonic_derivative}
\begin{align}\label{eq:high_harmonic_first_order_bound}
    \norm{(\alpha-K^{\flat})f}_{[1,T]} &\leq (1-\alpha) \norm{f}_{[1,T]} + \norm{(I-K^{\flat})f}_{[1,T]} \nonumber \\
    &\leq \left(1-\alpha + 3 \sqrt{1-\alpha} + \frac{9}{T} \right) \norm{f}_{[1,T]} \nonumber \\
    &\leq \left(4 \sqrt{1-\alpha^2} + \frac{9}{T} \right) \norm{f}_{[1,T]},
\end{align}
where for the last inequality we used that $\alpha \geq 0$. However we need to apply this bound to $\tf$ instead of $f$. We estimate $(\alpha - K^{\flat})\tf(1)$ separately. As $\tf(0) = 0$ this is
\begin{align*}
    (\alpha - K^{\flat})\tf(1) = \alpha \tf(1) &=  \alpha \left( f(1) - \alpha \chi_{\alpha}(1) u_{\alpha}(1) - \alpha \chi_{\alpha}(T-2) f(1) \right) \\ 
    &= \alpha \left( (1 - \alpha \chi_{\alpha}(T-2)) f(1) - \alpha \chi_{\alpha}(1) u_{\alpha}(1) \right).
\end{align*}
We can check that $1 - \chi_{\alpha}(T-2) = \sin^2(\pi / (2 m_{\alpha}))$, while $\chi_{\alpha}(1) \neq 0$ only if $T - 1 = m_{\alpha}$, in which case it also equals $\sin^2(\pi / 2 m_{\alpha})$ and $\abs{u_{\alpha}(1)} \leq (T-1) \norm{f}_{[1,T]} = m_{\alpha}  \norm{f}_{[1,T]} = $ by Lemma \ref{lem:primitive}. Thus 
\begin{align}
    \abs{(\alpha - K^{\flat})\tf(1)} &\leq \left(1-\alpha + (m_{\alpha} +1) \sin^2 \left( \frac{\pi}{2 m_{\alpha}} \right)\right) \norm{f}_{[1,T]} \nonumber \\
    &\leq \left(1-\alpha + \frac{\pi^2}{2 m_{\alpha}} \right) \norm{f}_{[1,T]} \nonumber \\
    &\leq \left(1 + \frac{\pi^2}{2(\beta - 1)} \right)\sqrt{1-\alpha^2} \norm{f}_{[1,T]} \label{eq:high_zero_term_bound}
\end{align}
by \eqref{eq:bound_mk_inverse}.

For $t \geq 2$, we can use the decomposition \eqref{eq:tfk_expansion}. Applying the identity \eqref{eq:high_commutator_identity} to the first term with $\chi(t) = (1-\chi_{\alpha}(t) - \chi_{\alpha}(T-1-t))$ here gives
\begin{align*}
    (\alpha-K^{\flat}) \left( (1-\chi_{\alpha} - \chi_{\alpha}(T-1-\cdot))f \right)(t)
    &= (1-\chi_{\alpha}(t) - \chi_{\alpha}(T-1-t)) (\alpha-K^{\flat})f(t) \\
    &\qquad - \left( d_{\alpha}(t) - d_{\alpha}(T-t) \right)f(t-1).
\end{align*}
The first term is bounded by \eqref{eq:high_harmonic_first_order_bound}.
For the second term, we use \eqref{eq:mean_value_chi} to bound the $d_{\alpha}$ terms, to arrive at 
\begin{align}
    \norm{ (\alpha-K^{\flat}) \left( (1-\chi_{\alpha} -\chi_{\alpha}(T-1-\cdot))f \right) }_{[2,T]} &\leq \left(4 \sqrt{1-\alpha^2} + \frac{9}{T}  + \frac{4}{m_{\alpha}} \right) \norm{f}_{[1,T]} \nonumber \\
    &\leq \left(\left( 4 + \frac{4}{\beta - 1}\right) \sqrt{1-\alpha^2} + \frac{9}{T} \right) \norm{f}_{[1,T]}.\label{eq:high_first_term_bound}
\end{align}
The second term in \eqref{eq:tfk_expansion} is $-d_{\alpha} K^{\flat} u$. 
As
\begin{equation*}
    (\alpha-K^{\flat})K^{\flat}u = K^{\flat}(\alpha-K^{\flat})u = K^{\flat}f,
\end{equation*}
another application of \eqref{eq:high_commutator_identity} gives
\begin{align*}
    (\alpha-K^{\flat}) \left( d_{\alpha} K^{\flat}u \right)(t)
    &= d_{\alpha}(t)f(t-1) \\
    &\qquad + \left( d_{\alpha}(t)-d_{\alpha}(t-1) \right)u(t-2).
\end{align*}
Using the mean-value inequalities \eqref{eq:mean_value_chi}, \eqref{eq:mean_value_chi_second_order}, Lemma \ref{lem:primitive} and \eqref{eq:harmonic_restriction_bound}, we obtain
\begin{align}
    \norm{ (\alpha-K^{\flat}) \left( d_{\alpha} K^{\flat}u \right) }_{[2,T]}
    &\leq \frac{2}{m_{\alpha}} \norm{f}_{[1,T]} + \frac{5}{m_{\alpha}^2} \norm{u}_{[0 \vee (T-m_{\alpha}-2),T-2]} \nonumber
    \\
    &\leq \frac{1}{m_{\alpha}}\left( 2 + \frac{5(m_{\alpha}+2)}{m_{\alpha}} \right) \norm{f}_{[1,T]} \nonumber \\
    &\leq \frac{17}{m_{\alpha}} \norm{f}_{[1,T]} \nonumber \\
    &\leq \frac{17 \sqrt{1-\alpha^2} }{\beta-1} \norm{f}_{[1,T]}.
    \label{eq:high_second_term_bound}
\end{align}
The third term is $(1-\alpha) \chi_{\alpha}(T-1-t) \sum_{s=1}^t f(s)$. It is mapped under the operator $\alpha - K^{\flat}$ to
\begin{equation*}
    (1-\alpha) \left[\alpha \chi_{\alpha}(T-1-t)\sum_{s=1}^t f(s)- \chi_{\alpha}(T-t) \sum_{s=1}^{t-1} f(s) \right].
\end{equation*}
Now $\chi_{\alpha}(T-1-t) =\chi_{\alpha}(T-t) = 0$ for $t \geq m_{\alpha}+1$ so by Lemma \ref{lem:primitive} the sum over $t \in [2,T]$ of this term can be bounded by 
\begin{equation}\label{eq:high_third_term_bound}
    (1-\alpha)(1+\alpha) (m_{\alpha} - 1)\norm{f}_{[1,T]} \leq \frac{\sqrt{1-\alpha^2}}{\beta-1} \norm{f}_{[1,T]}.
\end{equation}
Finally the last term of \eqref{eq:tfk_expansion} is $d_{\alpha}(T-t) \sum_{s=1}^{t-1} f(s)$. It is mapped under the operator $\alpha - K^{\flat}$ to
\begin{align*}
    d_{\alpha}(T-t) f(t-1) - (1-\alpha) d_{\alpha}(T-t) \sum_{s=1}^{t-1} f(s) + \left( d_{\alpha}(T-t) - d_{\alpha}(T-t+1)\right) \sum_{s=1}^{t-2} f(s).
\end{align*}
Here $d_{\alpha}(T-t) = 0$ for $t > m_{\alpha}$, so by the mean value bounds \eqref{eq:mean_value_chi}, \eqref{eq:mean_value_chi_second_order} and Lemma \ref{lem:primitive} the sum over $t \in [2,T]$ of this term is bounded by
\begin{align}
    &\left(\frac{2}{m_{\alpha}} + \frac{2(1-\alpha)(m_{\alpha}-1)}{m_{\alpha}} + \frac{5 (m_{\alpha} -1)}{m_{\alpha}^2} \right) \norm{f}_{[1,T]} \nonumber \\
    &\leq \left(\frac{8}{m_{\alpha}}  + 2(1-\alpha)\right)  \norm{f}_{[1,T]} \nonumber \\
    &\leq \left(\frac{8}{\beta -1 } + 2\right) \sqrt{1-\alpha^2} \norm{f}_{[1,T]}  \label{eq:high_fourth_term_bound}
\end{align}

Combining \eqref{eq:high_zero_term_bound}, \eqref{eq:tfk_expansion}, \eqref{eq:high_first_term_bound},
\eqref{eq:high_second_term_bound}, \eqref{eq:high_third_term_bound} and \eqref{eq:high_fourth_term_bound} we obtain in total 
\begin{equation*}
    \frac{ \norm{(\alpha-K^{\flat})\tf}_{[1,T]} }{ \sqrt{1-\alpha^2} } \lesssim \frac{1}{\beta -1} \norm{f}_{[1,T]}.
\end{equation*}
\end{proof}